\documentclass[11pt,a4paper]{article}
\usepackage[a4paper,margin=20mm]{geometry}
\usepackage[T1]{fontenc}
\usepackage{mathpazo, courier,microtype}
\usepackage{amsmath,amssymb,amsthm,mathtools,mathrsfs}
\usepackage[numbers,square,sort&compress]{natbib}
\usepackage{enumitem,xcolor,hyperref}
\usepackage{array,tabularx,booktabs, float,etoolbox,needspace}
\usepackage{tikz}
\usetikzlibrary{arrows.meta}
\allowdisplaybreaks[4]
\hypersetup{
	hypertexnames=false,
	colorlinks,
	citecolor=blue,
	filecolor=blue,
	linkcolor=blue,
	urlcolor=black
}

\numberwithin{equation}{section}
\newtheorem{thm}{Theorem}[section]
\newtheorem{prop}{Proposition}[section]
\newtheorem{lem}{Lemma}[section]
\newtheorem{cor}{Corollary}[section]
\newtheorem{rem}{Remark}[section]

\newcommand{\R}{\mathbb R}
\newcommand{\N}{\mathbb N}
\newcommand{\Om}{\Omega}
\newcommand{\dd}{\,\mathrm d}

\newcommand{\Id}{\operatorname{Id}}
\newcommand{\be}{\begin{equation}}
	\newcommand{\ee}{\end{equation}}

\newcommand{\cQ}{\mathcal{Q}}

\newcommand{\cH}{\mathcal{H}}

\newcommand{\intS }{{\mathring{\Sigma}}}
\newcommand{\oH}{\mathring{\mathrm{H}}^1}
\renewcommand{\deg}{\operatorname{deg}}

\newcommand{\si}{\sigma}
\newcommand{\Si}{\Sigma}
\newcommand{\pa}{\partial}
\newcommand{\Ga}{\Gamma}
\newcommand{\ga}{\gamma}
\newcommand{\var}{\varepsilon}
\newcommand{\lam}{\lambda}

\title{\bfseries Degree formulas for singular Toda systems of Keller--Segel type on Riemann surfaces with boundary}
\author{
	Zhengni Hu\thanks{School of Mathematical Sciences, Shanghai Jiao Tong University,
		800 Dongchuan Road, Minhang District, Shanghai 200240, China.
		E-mail: \href{mailto:zhengni_hu@sjtu.edu.cn}{zhengni\_hu@sjtu.edu.cn}.},\quad 
	Heming Wang\thanks{State Key Laboratory of Mathematical Sciences, Academy of Mathematics and Systems Science,
		Chinese Academy of Sciences, Beijing 100190, China.
		E-mail: \href{mailto:hmwang@amss.ac.cn}{hmwang@amss.ac.cn}.},
	\quad 
	Lei Zhang\thanks{Department of Mathematics, University of Florida,
		Gainesville, FL 32611, USA.
		E-mail: \href{mailto:leizhang@ufl.edu}{leizhang@ufl.edu}.}
}

\date{}

\begin{document}
	\maketitle
	
	\begin{abstract}
		
		We compute the Leray--Schauder degree of singular $SU(3)$ Toda systems with a linear term on compact Riemann surfaces with boundary, allowing interior and boundary singularities with arbitrary orders greater than $-1$. For nonresonant mass parameters, the degree is independent of the linear parameter whenever the shifted Laplacian is invertible on the subspace of functions with zero average. Interpolation between Green operators
		reduces the calculation to the case without a linear term.
		Localization then gives a product formula for the generating
		series of degree differences. The local series are explicit at
		interior singularities. A finite recursion determines the local
		series at boundary singularities. Summing the coefficients of the product yields the
		degree-counting formula and corresponding existence criteria.
		
		
	\end{abstract}
	
	\noindent\textbf{Keywords.} Toda system, Neumann problem,
	singularities, blow-up phenomena, Leray--Schauder degree.
	
	\noindent\textbf{2020 Mathematics Subject Classification.}
	Primary 35J57. Secondary 35B44, 35J50, 35J75, 47H11.
	
	\tableofcontents

	\section{Introduction}
	
	\subsection{Background and motivation}
	
	In this paper, we consider the following singular $SU(3)$ Toda system on a 
	connected compact Riemann surface $(\Si ,g)$ with smooth boundary $\pa \Si $:
	\be \label{maineq0}
	\left\{\begin{aligned}
		&-\Delta_g v_1+\beta v_1
		=\sum_{j=1}^2 a_{1j}\rho_j
		\Big(\frac{h_je^{v_j}}{\int_\Si  h_je^{v_j}\dd v_g}
		-\frac1{|\Si |_g}\Big)-\sum_{\ell=1}^{\iota}\varrho(p_\ell)\ga _{1\ell}
		\Big(\delta_{p_\ell}-\frac1{|\Si |_g}\Big)
		&&\text{ in }\, \Si,\\&-\Delta_g v_2+\beta v_2
		=\sum_{j=1}^2 a_{2j}\rho_j
		\Big(\frac{h_je^{v_j}}{\int_\Si  h_je^{v_j}\dd v_g}
		-\frac1{|\Si |_g}\Big)-\sum_{\ell=1}^{\iota}\varrho(p_\ell)\ga _{2\ell}
		\Big(\delta_{p_\ell}-\frac1{|\Si |_g}\Big)
		&&\text{ in }\, \Si ,\\
		&\pa _{\nu_g}v_1=\pa _{\nu_g}v_2=0
		&&\text{ on }\, \pa \Si .
	\end{aligned}\right.
	\ee
	Here $\Delta_g$ is the Laplace--Beltrami operator with homogeneous
	Neumann boundary conditions, $\dd v_g$ is the area element, $|\Si |_g=\int_\Si \dd v_g$, $\nu_g$ is the outward unit normal and $\delta_p$ is the Dirac measure at $p\in\Si $. The matrix
	\[
	A=(a_{ij})=
	\begin{pmatrix}2&-1\\-1&2\end{pmatrix}
	\]
	is the Cartan matrix. The mass parameters are $\rho_1,\rho_2>0$,
	$\beta\in\R$ is the linear parameter, and $h_1,h_2$ are
	smooth positive functions. 
	The set $\cQ=\{p_\ell\}_{\ell=1}^\iota\subset\Si$ consists
	of distinct prescribed singular points with orders $\ga _{i\ell}>-1$. Denoting $\intS $ as the interior of $\Si $, we set
	\[
	\varrho(p)=
	\left\{\begin{aligned}
		&4\pi&&\text{ if }\, p\in\intS ,\\
		&2\pi&&\text{ if }\, p\in\pa \Si .
	\end{aligned}\right.
	\]
	

	Let $0<\lam_1\le\lam_2\le\cdots$ be the eigenvalues of
	$-\Delta_g$ on the space of average $0$:
	\[\oH(\Si )=
	\Big\{u\in H^1(\Si ):
	\int_\Si  u\dd v_g=0 \Big\},
	\]
	with the Neumann
	condition when $\pa \Si \ne\varnothing$. For the Green
	operator used below, we assume
	\be \label{eq:sing-beta-spectrum}
	\beta\in\R,\quad
	-\beta\notin\{\lam_j:j\ge1\}.
	\ee
	For each $p\in\Si $, let $G^g_{\beta}(\cdot,p)$ be the Green function satisfying
	\[
	\left\{\begin{aligned}
		&(-\Delta_g+\beta)G^g_{\beta}(\cdot,p)
		=\delta_p-\frac1{|\Si |_g}
		&&\text{ in }\, \Si,\\
		&\pa _{\nu_g}G^g_{\beta}(\cdot,p)=0
		&&\text{ on }\, \pa \Si ,\\
		&\int_\Si  G^g_{\beta}(x,p)\dd v_g(x)=0.&&
	\end{aligned}\right.
	\]
	For an interior pole, the Green equation is understood in the
	distributional sense. If $p\in\pa\Si$, the symbol $\delta_p$
	denotes the unit point measure on $\Si$, and the Green
	equation is understood in the weak Neumann sense: for any
	$\phi\in C^\infty(\Si)$,
	\[
	\int_\Si (\langle\nabla_gG^g_\beta(\cdot,p),\nabla_g\phi\rangle_g
	+\beta G^g_\beta(\cdot,p)\phi  )\dd v_g
	=\phi(p)-\frac1{|\Si|_g}\int_\Si\phi\dd v_g.
	\]
	The weak identity fixes the normalization at a boundary pole.
	The Green estimates for $\beta=0$, including the case $p\in \pa  \Si$, appear in
	\cite[Lemma 6]{YZ2021}; a related construction
	for $\beta\ne0$ is discussed in \cite{ABH2026,HJM2026}.
	We also write
	$G^g_\beta f(x)=\int_\Si G^g_\beta(x,p)f(p)\dd v_g(p)$.
	Thus
	\[
	(-\Delta_g+\beta)G^g_{\beta} f
	=f-\frac1{|\Si |_g}\int_\Si f(p)\dd v_g(p)
	\]
	for integrable $f$ for which the right-hand side is well-defined.

	Define
	\be \label{eq:weights-and-orders}
	u_i=v_i+\sum_{\ell=1}^{\iota}
	\varrho(p_\ell)\ga _{i\ell}G^g_{\beta}(\cdot,p_\ell),\quad 
	V_{i,\beta}
	=h_i\exp\Big(-\sum_{\ell=1}^{\iota}
	\varrho(p_\ell)\ga _{i\ell}G^g_{\beta}(\cdot,p_\ell)\Big),
	\ee
	Integrating \eqref{maineq0} shows that the mean is zero for each $v_i$
	when $\beta\ne0$. When $\beta=0$ we choose the mean-zero
	representative using invariance under additive constants.
	The Green functions have zero mean, and their logarithmic
	terms in \eqref{eq:weights-and-orders} remove the prescribed
	singularities. For bounded regular parts, the weighted
	densities lie in $L^p$ for some $p>1$, so elliptic regularity
	yields $u_i\in W^{2,p}(\Si )\subset H^1(\Si )$. The
	regularized equation is
	\be \label{maineq1}
	\left\{\begin{aligned}
		&-\Delta_g u_1+\beta u_1
		=\sum_{j=1}^2a_{1j}\rho_j
		\Big(\frac{V_{j,\beta}e^{u_j}}
		{\int_\Si  V_{j,\beta}e^{u_j}\dd v_g}
		-\frac1{|\Si |_g}\Big)
		&&\text{ in }\, \Si ,\\&-\Delta_g u_2+\beta u_2
		=\sum_{j=1}^2a_{2j}\rho_j
		\Big(\frac{V_{j,\beta}e^{u_j}}
		{\int_\Si  V_{j,\beta}e^{u_j}\dd v_g}
		-\frac1{|\Si |_g}\Big)
		&&\text{ in }\, \Si ,\\
		&\pa _{\nu_g}u_1=\pa _{\nu_g}u_2=0
		&&\text{ on }\, \pa \Si .
	\end{aligned}\right.
	\ee
	In a local isothermal coordinate centered at $p_\ell$, the
	weight $V_{i,\beta}$ is the prescribed power
	$|z|^{2\ga _{i\ell}}$ times a positive $C^{1,\alpha}$ function
	for any $\alpha\in(0,1)$. When $\beta=0$, the regular part is
	smooth. We write $V_i=V_{i,0}$ in the local degree calculations if there is no confusion.
	
	The system \eqref{maineq1} has a variational structure. On the space
	\[
	\cH=\oH(\Si )\times\oH(\Si ),
	\]
	the associated functional is
	\begin{align*}
		J_{\beta,\rho}(u_1,u_2)
		=&\,\frac13\int_\Si 
		\Big(|\nabla u_1|_g^2+|\nabla u_2|_g^2
		+\langle\nabla u_1,\nabla u_2\rangle_g\Big)\dd v_g\\
		&\,+\frac{\beta}{3}\int_\Si 
		(u_1^2+u_2^2+u_1u_2)\dd v_g
		-\sum_{i=1}^2\rho_i
		\ln \int_\Si  V_{i,\beta}e^{u_i}\dd v_g .
	\end{align*}
	The quadratic terms use $A^{-1}$ and are positive definite on
	$\cH$ when $\beta=0$. For $\beta\ne0$, the Euler--Lagrange equation of this functional
	is still \eqref{maineq1}, although its quadratic part need not be
	positive definite.

	The scalar equation with a linear term arises in stationary
	Keller--Segel systems \cite{WW2002,B2019}. In this paper, we
	study the corresponding perturbation of the singular $SU(3)$
	Toda system \eqref{maineq0}, or equivalently \eqref{maineq1},
	and compute its Leray--Schauder degree.

	Variational schemes to the scalar equation were developed by
	Ding, Jost, Li and Wang \cite{DJLW1999}, Djadli \cite{D2008}, and
	Malchiodi \cite{M2008}. Malchiodi \cite{M2008} related the degree to the
	topology of very low energy sublevels, which Carlotto and Malchiodi
	\cite{CM2012} studied using weighted barycenters for negative
	singular orders. 
	On a closed surface,
	Li \cite{Li1999} showed that the Leray--Schauder degree on each
	nonresonant interval depends only on the Euler characteristic
	and proposed a degree calculation from the jumps at $8\pi\N$.
	Chen and Lin \cite{CL2002} proved sharp estimates for solutions with multi-bubbles  and derived explicit nonresonant degree
	formulas on closed surfaces and for planar Dirichlet problems in 
	\cite{CL2003}. Their later formulas in \cite{CL2015} for both settings allow
	arbitrary singular orders greater than $-1$. At resonance, Ahmedou, Ben Ayed
	and Lucia \cite{ABL2017} used Bahri's theory of critical points
	at infinity \cite{Bahri1989} to compute the degree in the regular
	case. Ahmedou and Ben Ayed \cite{ABA2017} studied positive
	noninteger singular orders. Both degree calculations use suitable
	nondegeneracy and nonvanishing assumptions.

	On compact surfaces with boundary, Li, Sun and Yang \cite{LSY2023}
	proved nonresonant existence results both for Dirichlet and Neumann
	mean field equations. For the regular Neumann problem, Ahmedou,
	Hu and Wang \cite{AHW2026} computed the degree for
	$\rho\notin 4\pi\N $ using blow-up estimates and Morse
	indices. At resonance $4\pi \N $,
	Ahmedou, Hu, Wang and Zhang \cite{AHWZ2026}
	developed a resonant degree theory under Morse assumptions on
	the reduced functionals and a nonvanishing condition on the
	leading scale terms.
	Malchiodi \cite{M2026} studies degree formulas for equations
	with exponential nonlinearities more broadly.


	For coupled systems, interactions between components change the
	possible concentration phenomena, so scalar degree formulas do not
	apply directly. The structure of the coupling matrix is central. We first review
	degree results for Liouville systems whose 
	coupling matrix is  indefinite, then turn to Toda systems, whose coupling
	matrix is a Cartan matrix.
	Existence and multiplicity have been studied widely through
	variational methods and degree theory. 
	
	For regular
	Liouville systems, Lin and Zhang
	\cite{LZ2011} derived a degree formula under nonnegative matrix assumptions.
	Gu and Zhang \cite{GZ2020} studied singular Liouville
	systems on closed surfaces and planar Dirichlet domains.
	Their assumptions include an irreducible, symmetric,
	nonnegative, invertible matrix, conditions on its inverse,
	and equal singular orders across components at each singular
	point. 
	
	
	On closed surfaces,
	the sharp Toda Moser--Trudinger inequality of Jost and Wang
	\cite{JW2001} implies coercivity when
	$\rho_1,\rho_2<4\pi$. Critical values were studied by
	Jost, Lin and Wang \cite{JLW2006} and Li and Li
	\cite{LL2005}, under further assumptions on the geometry
	and the weights. Above the coercive range, concentration changes
	the topology of the low sublevels of the energy. This idea was
	used in min--max constructions by Malchiodi and Ndiaye
	\cite{MN2007} and Malchiodi and Ruiz \cite{MR2013}.
	Battaglia, Jevnikar, Malchiodi and Ruiz \cite{BJMR2015} obtained broad
	existence results on surfaces of positive genus. Jevnikar, Kallel
	and Malchiodi \cite{JKM2015} studied further parameter ranges on
	surfaces of arbitrary genus by a join construction. For singular
	systems, Battaglia and Malchiodi \cite{BM2014} proved a singular
	Moser--Trudinger inequality, while Battaglia
	\cite{B2015} studied existence and multiplicity
	for both positive and negative singular orders. From the perspective of degree counting, for a scalar equation with two exponential terms, Jevnikar, Wei and Yang \cite{JWY2018} used a shadow system to
	compute the degree on $\rho_1\in (0, 4\pi)\cup (4\pi, 8\pi)$ and $\rho_2\notin 4\pi \N $.
	For rank-two Toda systems, Lee, Lin, Wei and Yang
	\cite{LLWY2018} found the degree when one component crosses
	its first concentration value and the remaining component and the
	concentration points form a shadow system. Lee, Lin, Yang and
	Zhang \cite{LLYZ2020} extended this method to simple singularities
	and analyzed collisions of singular points. More recently, Lee, Li, Wei, Yang and Zhang
	\cite{LLWYZ2026} determined the degree of the regular
	$SU(3)$ Toda system on closed surfaces in every
	nonresonant  parameter rectangle $(\rho_1, \rho_2)\in (4\pi m, 4\pi (m+1)) \times (4\pi k, 4\pi(k+1))$,  where $m,k\geq 0,$ by   shadow degrees,
	Morse indices, and estimates that rule out collisions and
	splitting at mixed concentration points.

	On surfaces with boundary, a regular boundary concentration has
	half the mass of an interior concentration. Thus the coercive
	range for smooth positive weights is
	$\rho_1,\rho_2<2\pi$. Zhu \cite{Z2011} studied the
	critical pair $(2\pi,2\pi)$ under geometric assumptions. Recently, 
	Hu, Jevnikar and Moon \cite{HJM2026} proved nonresonant compactness
	for singular Toda systems with Neumann boundary conditions,
	including boundary singularities and a linear term, where the
	existence result  assumes nonnegative singular orders, interior
	singular points, and at least two boundary components. The proof in  \cite{HJM2026}
	uses retractions onto disjoint boundary curves and a min--max
	argument.

	
	The relation between concentration and topology also appears
	in the Dirichlet $N$-mean field equation with $N\geq 2$. Esposito and Morlando
	\cite{EM2015} obtained quantization, nonresonant compactness,
	and existence results through barycenter spaces, while Chen,
	Lu and Wang \cite{CLW2025} studied quantization and sharp
	Moser--Onofri inequalities. Ahmedou, Tang and Wang
	\cite{ATW2026} computed the nonresonant degree for singular
	orders $\alpha_\ell\in(-1,0]$ using the topology of low energy
	sublevels. Their formula involves the Euler characteristic
	of the domain and the quantities $(1+\alpha_\ell)^{N-1}$.
	
	For convenience, we compute the degree using the regularized
	system \eqref{maineq1}. Corollary \ref{cor:original-degree} proves
	that the degree of \eqref{maineq0} is the same. We first reduce
	the calculation to $\beta=0$ by comparing the Green operators,
	then combine the disk and half-disk degrees by localization.

	\subsection{Main results}\label{sec:main-results}

	Proposition \ref{prop:local-mass} classifies the local masses
	for Lipschitz weights and converging orders. The same mass
	set therefore applies throughout the Green operator homotopy
	and under perturbations of the orders.
	
	Let $d_\beta(\rho_1,\rho_2)$ be the Leray--Schauder degree
	of \eqref{maineq1}, written as a
	fixed point equation using the Green operator $G_\beta^g$. The degree is taken on a sufficiently large ball in the
	space of continuous, mean-zero pairs. Elliptic regularity relates
	this formulation to the weak solutions considered above.
	The compactness result recalled in Section \ref{sec:2}
	implies that the degree is well defined away from the resonant mass parameters.
	
	We first state a sufficient mass condition to exclude concentration.
	For $a,b>0$,  we define a finite
	set $\mathcal L(a,b)$ of mass pairs, starting with $(0,0)$ and the five
	nonzero pairs
	\[
	(a,0),\quad(0,b),\quad(a,a+b),\quad(a+b,b),\quad(a+b,a+b).
	\]
	Any pair in $\mathcal L(a,b)$ lies on the ellipse
	$x^2+y^2-xy=ax+by$.  Starting from
	the six pairs, intersect this ellipse with lines whose first or
	second coordinate is a previous coordinate plus a nonnegative
	integer, retaining points with neither coordinate smaller.
	Repeat until the set stops changing. Section \ref{sec:2}
	explains finiteness and the local mass theorem. Set 
	$a_\ell=1+\ga_{1\ell}$ and $b_\ell=1+\ga_{2\ell}$.
	A sufficient nonresonance condition on the mass parameters is
	\be\label{eq:sing-nonresonance} \rho_i>0,\quad\rho_i\notin\mathcal R_i,\quad i=1,2,
	\ee
	where  for   $\pa\Si\ne\varnothing,$
	\[\mathcal R_i:= \Big\{
	2\pi m+ \sum_{\ell=1}^{\iota}
	\varrho(p_\ell)x_{i\ell}:
	m\in\N _0,\ 
	(x_{1\ell},x_{2\ell})\in\mathcal L(a_\ell,b_\ell)
	\text{ for every }\ell
	\Big\}; \]
	for $\pa\Si=\varnothing$, 
	\[  \mathcal R_i:=\Big\{
	4\pi m+ \sum_{\ell=1}^{\iota}
	4\pi x_{i\ell}:
	m\in\N _0,\ 
	(x_{1\ell},x_{2\ell})\in\mathcal L(a_\ell,b_\ell)
	\text{ for every }\ell
	\Big\}.\]
	The joint set $\mathcal R_{*}$ defined in
	\eqref{eq:joint-mass-test} retains both masses at each
	concentration point. 
	The test also sets the total concentrated
	mass to equal $\rho_i$ for any component subject to the
	mass exhaustion condition \eqref{eq:joint-mass-test}.
	By Proposition \ref{prop:joint-compactness}, any positive limiting
	mass pair of a blow-up sequence lies in $\mathcal R_{*}$, and
	\be \label{eq:joint-projected-lines}
	\mathcal R_{*}\subseteq
	(\mathcal R_1\times(0,\infty))\cup
	((0,\infty)\times\mathcal R_2).
	\ee
	
	We compare the two sets in \eqref{eq:joint-projected-lines}
	in the regular and singular cases.	
\begin{rem}
	(1) If $\cQ=\varnothing$, equality holds in
	\eqref{eq:joint-projected-lines}. Thus $\mathcal R_*$ consists
	of the lines
	\[
	\rho_i=2\pi m\quad\text{if }\,\pa\Si\ne\varnothing,
	\quad
	\rho_i=4\pi m\quad\text{ if }\,\pa\Si=\varnothing,
	\]
	where $i\in\{1,2\}$ and $m\in\N$.
	Indeed, these values are obtained by placing mass $(2\pi,0)$
	at $m$ distinct boundary points or $(4\pi,0)$ at $m$
	distinct interior points. The joint mass test imposes no
	restriction on the other parameter. The horizontal lines
	follow by exchanging the components.

	(2) In the singular case, a mixed local mass pair may have
	one coordinate on a projected line and the other positive.
	The joint mass test then imposes an additional restriction
	on the other parameter, so the inclusion in
	\eqref{eq:joint-projected-lines} can be strict.
	For example, with one interior singularity,
	$(\rho_1,\rho_2)=(\frac{\pi}{2},\frac{8\pi}{5})$
	does not belong to $\mathcal R_*$, although
	$\rho_2\in\mathcal R_2$. Both masses are below $2\pi$,
	so no ordinary concentration is possible.
\end{rem}
	
	In any compact set of  $(0,\infty)^2\setminus \mathcal R_{*}$, Proposition \ref{prop:joint-compactness}
	provides local uniform estimates. Corollary \ref{cor:degree-local-nonresonance}
	extends the degree formula to any locally nonresonant pair,
	including the pairs in $(0,\infty)^2\setminus\mathcal R_{*}$.
	Under \eqref{eq:sing-beta-spectrum} and \eqref{eq:sing-nonresonance},
	Proposition \ref{prop:beta-continuation} proves \eqref{eq:beta-invariance}.
	A compact homotopy between the fixed inverses $G^g_\beta$ and $G^g_0$
	reduces the degree calculation to $\beta=0$.
	
	For boundary orders $a-1,b-1$ with $a,b>0$,
	\eqref{def:B_ab} defines the half-disk series $B_{a,b}(X,Y)$
	in units of $2\pi$. Proposition \ref{prop:half-recursion}
	computes its finitely many terms, with nonnegative real exponents.
	In particular,
	\be \label{eq:boundary-regular-intro}
	B_{1,1}(X,Y)=(1-X)(1-Y)(1+XY).
	\ee
	For $a,b\in(0,1]$, the explicit formula for $B_{a,b}$
	is in Corollary \ref{cor:boundary-only-explicit}. 
	

    Lemma \ref{lem:jams-buffered-product} establishes  the product formula
for the local degree series. In each chart, one cutoff measures
the local mass, and the other localizes the kernel.
Estimate \eqref{eq:product-cutoff-estimate} controls the densities
in the regions where the kernel changes.
Estimate \eqref{eq:product-uniform-confinement} shows that
concentration occurs only in the inner charts.
In Section \ref{sec:half-degree}, we will compute the boundary contribution
and the degree differences when one component remains normalized.

	We now combine the local degree series into a formula on $\Si$.
	Here $\chi(\Si)$ is the Euler characteristic of $\Si$, and
	$\#(\cQ\cap\intS)$ counts the prescribed interior points.
	\begin{thm}\label{thm:1}
		Let $h_1,h_2$ be smooth and positive, and let
		$\ga _{i\ell}>-1$ for $i=1,2$ and $\ell=1,\ldots,\iota$.
		Assume \eqref{eq:sing-beta-spectrum} and \eqref{eq:sing-nonresonance}.
		Define $c_{s,t}$ by 
		\begin{align}
			\sum_{s,t\ge0}c_{s,t}X^sY^t
			=&\,[(1-X^2)(1-Y^2)(1-X^2Y^2)]^{\chi(\Si)-\#(\cQ\cap\intS )}\nonumber\\
			&\,\times\prod_{p_\ell\in\intS }
			[1-X^{2a_\ell}-Y^{2b_\ell}
			+X^{2a_\ell}Y^{2(a_\ell+b_\ell)}
			+X^{2(a_\ell+b_\ell)}Y^{2b_\ell}
			-X^{2(a_\ell+b_\ell)}Y^{2(a_\ell+b_\ell)}]\nonumber\\
			&\,\times\prod_{p_\ell\in\pa \Si }
			\frac{B_{a_\ell,b_\ell}(X,Y)}{(1-X)(1-Y)(1+XY)}, \label{eq:sing-global}
		\end{align}
		where $B_{a,b}$ is defined by \eqref{def:B_ab} for $a,b>0.$
		Expand the right-hand side as a formal series at $X=Y=0$.
		Then
		\be \label{eq:degree-cumulative}
		d_\beta(\rho_1,\rho_2)=d_0(\rho_1,\rho_2)=
		\sum_{\substack{2\pi s<\rho_1\\2\pi t<\rho_2}}c_{s,t}.
		\ee
		The sums in \eqref{eq:sing-global} and \eqref{eq:degree-cumulative}
		are over exponent pairs $(s,t)$ of the formal series, with
		$s,t\ge0$. The sum in \eqref{eq:degree-cumulative} is finite.
	\end{thm}
	
	Fix $\Si$, weights, and linear parameter $\beta$ satisfying
	\eqref{eq:sing-beta-spectrum}. 
	A pair $\rho\in(0,\infty)^2$ is called \emph{locally nonresonant}
	if there is no sequence of solutions $u^{(n)}\in\cH$
	of \eqref{maineq1}, with parameters $\rho^{(n)}$, such that
	\[
	\rho^{(n)}\to \rho,
	\quad
	\|u^{(n)}\|_{\cH}\to +\infty\quad\text{ as }\, n\to\infty.
	\]

		Boundedness in $\cH$ and in $C^0$ are equivalent for solution
	sequences with bounded masses. Moser--Trudinger and H\"older
	turn an $H^1$ estimate into bounds for the densities.
	A $C^0$-estimate bounds the densities directly. Applying the fixed
	Green inverse yields a $W^{2,p}$ estimate for some $p>1$.
	
	Local boundedness lets us evaluate the degree at a nearby
	pair satisfying \eqref{eq:sing-nonresonance}.

\begin{cor}\label{cor:degree-local-nonresonance}
		At any locally nonresonant pair the degree $d_\beta(\rho_1,\rho_2)$
		equals the sum on the right of \eqref{eq:degree-cumulative},
		with $c_{s,t}$ from \eqref{eq:sing-global}. In particular, the formula holds and
		$d_\beta(\rho_1,\rho_2)=d_0(\rho_1,\rho_2)$
		for any $(\rho_1,\rho_2)\in(0,\infty)^2
		\setminus\mathcal R_{*}$. 
	\end{cor}
	
	The definition of $d_\beta$ uses $G^g_{\beta}$. The map for the full
	system written with $G^g_0$ has the same degree, since each negative eigenvalue of $\Id+\beta G^g_0$
	has even multiplicity in the two-component space. For a single scalar equation, changing
	from $G^g_{\beta}$ to $G^g_0$ instead multiplies the scalar degree by
	$(-1)^{\#\{j:\lam_j<-\beta\}}$, with multiplicities.
	Proposition \ref{prop:beta-continuation} proves both comparisons.
	
	Formula \eqref{eq:sing-global} combines the Euler characteristic
	with a six-term polynomial at each interior singular point
	and a correction at each boundary singular point.
	Equations \eqref{eq:degree-cumulative} and \eqref{eq:beta-invariance}
	determine the degree for any $\beta$ in \eqref{eq:sing-beta-spectrum}.
	Under the same hypotheses, a nonzero degree in
	\eqref{eq:degree-cumulative} proves existence for
	\eqref{maineq0}. However, a zero degree does not imply nonexistence, and existence
	may still be established by variational methods.
	
	The mass unit $4\pi$ simplifies \eqref{eq:sing-global}
	when all singular points lie in the interior.
	
	\begin{cor}
		\label{cor:no-boundary-singularities}
		Assume the hypotheses of Theorem \ref{thm:1} and
		$\cQ\cap\pa \Si =\varnothing$. Set $x=X^2$ and
		$y=Y^2$ in \eqref{eq:sing-global} and expand
		\begin{align*}
			\sum_{s,t\ge0}c_{s,t}x^sy^t
			=&\,[(1-x)(1-y)(1-xy)]^{\chi(\Si)-\iota}\\
			&\,\times\prod_{\ell=1}^\iota
			[1-x^{a_\ell}-y^{b_\ell}
			+x^{a_\ell}y^{a_\ell+b_\ell}
			+x^{a_\ell+b_\ell}y^{b_\ell}
			-x^{a_\ell+b_\ell}y^{a_\ell+b_\ell}].
		\end{align*}
		The degree is
		\be \label{eq:interior-explicit-degree}
		d_\beta(\rho_1,\rho_2)=
		\sum_{\substack{4\pi s<\rho_1\\4\pi t<\rho_2}}c_{s,t}.
		\ee
		Here the exponents record masses in units of $4\pi$.
		The formula is explicit for any interior order greater than $-1$.
		When $\pa\Si=\varnothing$, use the closed-surface condition
		in \eqref{eq:sing-nonresonance}.
	\end{cor}
	
	When all singular points lie on $\pa\Si$, the singular
	terms in \eqref{eq:sing-global} come from the half-disk series.	
	\begin{cor}
		\label{cor:boundary-only-explicit}
		Assume the hypotheses of Theorem \ref{thm:1},
		$\pa \Si \ne\varnothing$, and $\cQ\cap\intS =\varnothing$.
		Expand
		\begin{align}
			\sum_{s,t\ge0}c_{s,t}X^sY^t
			=&\,(1-X)^{\chi(\Si)-\iota}(1-Y)^{\chi(\Si)-\iota}
			(1+X)^{\chi(\Si)}(1+Y)^{\chi(\Si)}\nonumber\\
			&\,\times(1-XY)^{\chi(\Si)}(1+XY)^{\chi(\Si)-\iota}
			\prod_{\ell=1}^\iota B_{a_\ell,b_\ell}(X,Y).\label{eq:boundary-only-series}
		\end{align}
		The degree is the finite sum \eqref{eq:degree-cumulative}.
		If every boundary order is nonpositive, so that
		$a_\ell,b_\ell\in(0,1]$, the formula for $B_{a,b}$ is explicit:
		\be \label{eq:boundary-series-expanded}
		B_{a,b}(X,Y)=
		\left\{\begin{aligned}
			&1-X^a-Y^b+X^aY^{a+b}+X^{a+b}Y^b-X^{a+b}Y^{a+b}
			&&\text{ if }\, a+b\le1,\\
			&1-X^a-Y^b-X^aY^{a+b}-X^{a+b}Y^b+X^{a+b}Y^{a+b}
			+2X^aY+2XY^b-2XY
			&&\text{ if }\,  a+b>1.
		\end{aligned}\right.
		\ee
		If a boundary order is positive, compute $B_{a,b}$ by
		Proposition \ref{prop:half-recursion}.
	\end{cor}

	For example, \eqref{eq:half-scalar-axis} yields
	$B_{2,b}(X,0)=1-2X+X^2$. In the same $2\pi$ units the
	interior polynomial of order $a=2$ reduces to $1-X^4$ at $Y=0$.
	Halving the exponents changes this to $1-X^2$.
	
	In  regular settings, the product formula reduces to the degree formula of
	Lee, Li, Wei, Yang and Zhang \cite[Theorem 1.1]{LLWYZ2026} on closed
	surfaces at $\beta=0$. The following corollary also includes the linear
	parameter and the Neumann problem.
	
	\begin{cor}\label{cor:regular-degree}
		Assume the hypotheses of Theorem \ref{thm:1} with
		$\cQ=\varnothing$. Set
		\[
		m=\Big\lfloor\frac{\rho_1}{4\pi}\Big\rfloor,
		\quad k=\Big\lfloor\frac{\rho_2}{4\pi}\Big\rfloor,
		\]
	where $\lfloor r\rfloor$ denotes the greatest integer
	not exceeding $r$.	The degree depends only on $m$, $k$, and $\chi(\Si)$.
		For $m,k\in\N_0$, let $d_{m,k}$ be its value at pairs
		satisfying \eqref{eq:sing-nonresonance} in the rectangle
		\[
		(4\pi m,4\pi(m+1))\times(4\pi k,4\pi(k+1)).
		\]
		Then
		\be \label{eq:regular-degree-generating}
		\sum_{m,k\ge0}d_{m,k}x^my^k
		=(1-x)^{\chi(\Si)-1}(1-y)^{\chi(\Si)-1}(1-xy)^{\chi(\Si)}
		\ee
		and
		\be \label{eq:regular-finite-binomial}
		d_\beta(\rho_1,\rho_2)=d_{m,k}
		=\sum_{j=0}^{\min(m,k)}(-1)^j\binom{\chi(\Si)}{j}
		\binom{m-j-\chi(\Si)}{m-j}\binom{k-j-\chi(\Si)}{k-j}.
		\ee
		Here $\binom{r}{0}=1$ and
		$\binom{r}{n}=\frac{r(r-1)\cdots(r-n+1)}{n!}$ for $n\ge1$.
		In particular, 
		\be \label{eq:regular-first-strips}
		\begin{aligned}
			d_{0,k}&=\binom{k-\chi(\Si)}{k},\\
			d_{1,k}&=(1-\chi(\Si))\binom{k-\chi(\Si)}{k}
			-\chi(\Si)\binom{k-1-\chi(\Si)}{k-1},
			\quad d_{1,1}=\chi(\Si)^2-3\chi(\Si)+1,
		\end{aligned}
		\ee
		where the second binomial term is zero for $k=0$.
	\end{cor}
	
	The first two strips can be compared with the
	closed-surface one-bubble calculation.
	\begin{rem}
		For closed surfaces, \eqref{eq:regular-first-strips} reproduces the
		one-bubble formula of Lee, Lin, Wei and Yang \cite{LLWY2018}.
		For $\pa\Si\ne\varnothing$, \eqref{eq:sing-nonresonance} implies
		$\rho_i\notin2\pi\N$ for $i=1,2$. The value in
		\eqref{eq:regular-finite-binomial} depends only on the intervals
		$(4\pi m,4\pi(m+1))$ and $(4\pi k,4\pi(k+1))$
		containing $\rho_1$ and $\rho_2$, resp.
	\end{rem}

	\Needspace{8\baselineskip}
	The dependence on the topology is particularly simple when
	$\chi(\Si)\le0$. The conclusions for closed surfaces include
	\cite[Corollaries 2.16 and 2.17]{LLWYZ2026}.
	
	\begin{cor}\label{cor:topological-existence}
		Under the assumptions of Corollary \ref{cor:regular-degree}, the
		following statements hold.
		\begin{enumerate}[label=(\roman*)]
			\item If $\chi(\Si)\le0$, then $d_{m,k}>0$ for any admissible parameter
			pair, and \eqref{maineq0} admits a solution. In particular, if $\chi(\Si)=0$, as for the torus and the annulus,
			then $d_{m,k}=1$ for all $m,k\geq 0$.
			
			\item If $\Si $ is a disk, so that $\chi(\Si)=1$, then
			\[
			d_{0,0}=1,\quad d_{1,1}=-1,\quad
			d_{m,k}=0\quad\text{for all other }(m,k).
			\]
			
			\item If $\Si $ is a sphere, so that $\chi(\Si)=2$, then
			\be\label{eq:spherical-degree-table}
			(d_{m,k})_{m,k\in[0,3]\cap\N_0}
			=\begin{pmatrix}
				1&-1&0&0\\
				-1&-1&2&0\\
				0&2&-1&-1\\
				0&0&-1&1
			\end{pmatrix},
			\quad d_{m,k}=0\quad\text{if }\max(m,k)\ge4.
			\ee
			The rows and columns are indexed by $m$ and $k$, resp.
		\end{enumerate}
		In (ii) and (iii), a nonzero degree proves existence for the
		corresponding admissible parameters. 
	\end{cor}
	
	The scalar reduction yields the degree formulas of Chen--Lin
	\cite{CL2003,CL2015} and the regular Neumann formula of
	Ahmedou, Hu and Wang \cite{AHW2026}. Write $d_\beta(\rho_1,0)$
	for the system degree on the first axis and
	$d_{\mathrm{scalar},\beta}(2\rho_1)$ for the scalar degree at
	mass $2\rho_1$, defined using $G^g_\beta$.
	
	\begin{cor}\label{cor:scalar-recovery}
		Assume \eqref{eq:sing-beta-spectrum}, let $\rho_1>0$, and set
		$\rho_2=0$. Any solution of \eqref{maineq1} satisfies
		$u_2=-\frac{u_1}{2}$, and its first component solves
		\be \label{eq:scalar-reduction}
		-\Delta_g u_1+\beta u_1=2\rho_1
		\Big(\frac{V_{1,\beta}e^{u_1}}{\int_\Si  V_{1,\beta}e^{u_1}\dd v_g}
		-\frac1{|\Si |_g}\Big),
		\ee
		with the Neumann condition when $\pa \Si \ne\varnothing$.
		In either of the following cases,
		$d_\beta(\rho_1,0)=d_{\mathrm{scalar},\beta}(2\rho_1)$.
		\begin{enumerate}[label=(\roman*)]
			\item If $\pa \Si =\varnothing$, $\ga _{i\ell}>-1$, and
			$\rho_1\notin\mathcal R_1$, then
			\be \label{eq:scalar-degree-comparison}
				\sum_{s\ge0}c_sx^s
				=(1-x)^{\chi(\Si)-\iota}\prod_{\ell=1}^{\iota}(1-x^{a_\ell}),\quad 
				d_{\mathrm{scalar},\beta}(2\rho_1)
				=d_{\mathrm{scalar},0}(2\rho_1)
				=\sum_{4\pi s<\rho_1}c_s,
			\ee
			where $a_\ell=1+\ga _{1\ell}.$
			Only nonnegative real exponents in the formal expansion
			contribute to the sum, and only finitely many lie below
			each mass threshold.		
			\item If $\pa \Si \ne\varnothing$, $\cQ=\varnothing$,
			and $\rho_1\notin2\pi\N $, then
			\be\label{eq:scalar-neumann-degree}
			d_{\mathrm{scalar},\beta}(2\rho_1)
			=d_{\mathrm{scalar},0}(2\rho_1)
			=\binom{m-\chi(\Si)}{m},		
			\ee
            where  $m=\lfloor\frac{\rho_1}{4\pi}\rfloor$.
		\end{enumerate}
		In both cases, a nonzero degree yields a solution of
		\eqref{eq:scalar-reduction} and hence of the system with $\rho_2=0$.
	\end{cor}
	
	At $\beta=0$, \eqref{eq:scalar-degree-comparison} is the Chen--Lin
	formula with scalar parameter $2\rho_1$; its $8\pi$ mass thresholds
	are therefore $4\pi$ thresholds for $\rho_1$.
	Formula \eqref{eq:scalar-neumann-degree} has the same scalar
	normalization. The extension to the linear parameters in
	\eqref{eq:sing-beta-spectrum} follows from
	Proposition \ref{prop:beta-continuation}.

	We now return to the original singular system
\eqref{maineq0}. 
\begin{cor}\label{cor:original-degree}
    Assume \eqref{eq:sing-beta-spectrum} and
    $(\rho_1,\rho_2)\in(0,\infty)^2\setminus\mathcal R_*$.
    Then the Leray--Schauder degree of \eqref{maineq0}
    is equal to the degree of the regularized system
    \eqref{maineq1}. The formula is
    \[
    d_\beta(\rho_1,\rho_2)=d_0(\rho_1,\rho_2)
    =\sum_{\substack{2\pi s<\rho_1\\2\pi t<\rho_2}}c_{s,t},
    \]
    where $c_{s,t}$ are the coefficients in
    \eqref{eq:sing-global}. At any locally nonresonant pair,
    the degree of \eqref{maineq0} still equals
    $d_\beta(\rho_1,\rho_2)$ and is computed by the same sum.
\end{cor}

	\subsection{Proof strategy and organization of the paper}
	
	The degree calculation begins with the linear term.
	Proposition \ref{prop:beta-continuation} interpolates between $G^g_0$
	and $G^g_\beta$. The difference of the kernels is uniformly
	$C^{1,\alpha}$ in the first variable, so the local mass classification
	applies throughout the homotopy. Equality \eqref{eq:beta-invariance} holds
	even when the interval between $0$ and $\beta$ contains $-\lam_j$.

	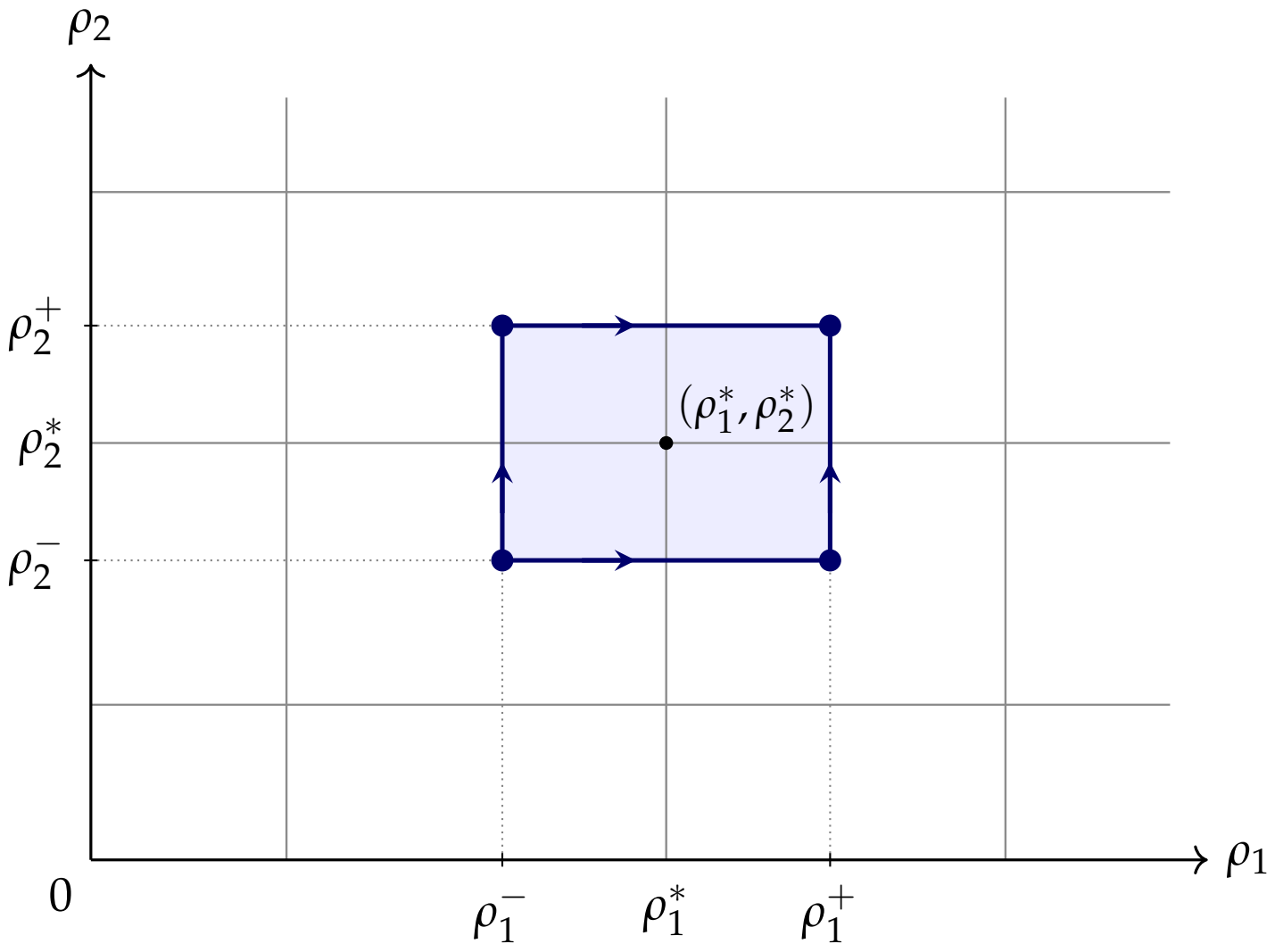
\begin{figure}[!ht]
		\centering
		\begin{tikzpicture}[
			x=1cm,y=1cm,font=\small,
			cut/.style={draw=black!45,line width=.45pt},
			outline/.style={draw=blue!42!black,line width=.95pt},
			guide/.style={draw=black!48,densely dotted,thin},
			pt/.style={circle,fill=blue!42!black,inner sep=1.65pt}
			]
			\fill[blue!7] (3.05,2.22) rectangle (5.48,3.96);
			\foreach \x in {1.45,4.265,6.78} \draw[cut] (\x,0) -- (\x,5.65);
			\foreach \y in {1.15,3.09,4.95} \draw[cut] (0,\y) -- (8,\y);
			
			\foreach \x/\sign in {3.05/-,5.48/+} {
				\draw[guide] (\x,0) -- (\x,2.22);
				\draw (\x,.05) -- (\x,-.05) node[below] {$\rho_1^{\sign}$};
			}
			\foreach \y/\sign in {2.22/-,3.96/+} {
				\draw[guide] (0,\y) -- (3.05,\y);
				\draw (.05,\y) -- (-.05,\y) node[left] {$\rho_2^{\sign}$};
			}
			\draw[->,semithick] (0,0) -- (8.28,0) node[right] {$\rho_1$};
			\draw[->,semithick] (0,0) -- (0,5.90) node[above] {$\rho_2$};
			\node[below left] at (0,0) {$0$};
			\node[below] at (4.265,-.05) {$\rho_1^*$};
			\node[left] at (-.05,3.09) {$\rho_2^*$};
			
			\draw[outline] (3.05,2.22) rectangle (5.48,3.96);
			\foreach \y in {2.22,3.96}
			\draw[outline,->,>=stealth] (3.64,\y) -- (4.04,\y);
			\foreach \x in {3.05,5.48}
			\draw[outline,->,>=stealth] (\x,2.57) -- (\x,2.95);
			\foreach \x in {3.05,5.48}
			\foreach \y in {2.22,3.96} \node[pt] at (\x,\y) {};
			\fill (4.265,3.09) circle (1.45pt)
			node[above right,inner sep=2pt,font=\footnotesize] {$(\rho_1^*,\rho_2^*)$};
		\end{tikzpicture}
		
		\caption{The parameter rectangle in Lemma \ref{lem:sing-differences}.
			Each interval $(\rho_i^-,\rho_i^+)$ contains exactly one value 
			$\rho^*_i \in\mathcal R_i$ for $i=1,2$. }
		\label{fig:parameter-rectangle}	
	\end{figure}
	
	At $\beta=0$, Lemma \ref{lem:sing-differences} computes the difference
	of the four corner degrees in Figure \ref{fig:parameter-rectangle}.
	For $i=1,2$, $\rho_i^-<\rho_i^+$ lie on opposite sides of
	$\rho_i^*\in\mathcal R_i$.
	
	Fixing small $c_1,c_2>0$ lets both masses vary.
	By Lemma \ref{lem:sing-differences}, the mixed corner difference
	equals the degree of the fixed-constant problem with
	\[
	\Big(\int_\Si c_1V_1 e^{u_1}\dd v_g,\,
	\int_\Si c_2V_2 e^{u_2}\dd v_g\Big)
	\in (\rho_1^-,\rho_1^+)\times(\rho_2^-,\rho_2^+).
	\]
	
	Use the local mass classification of Proposition \ref{prop:local-mass}
	and \cite{LWZ2015,LWYZ2018,HJM2026}. Lemma \ref{lem:jams-buffered-product}
	justifies excision for the kernel homotopy and separates the degree
	into a product of local degrees. Interior points lead to disks and
	boundary points to half-disks. The interior indices sum to $\chi(\Si)$.
	Adding the local degree differences, the scalar terms on the axes,
	and the value $1$ at the origin yields \eqref{eq:degree-cumulative}
	at $\beta=0$.

	Chen--Lin  \cite{CL2003, CL2015} computed scalar degree jumps from sharp blow-up
	estimates. In the Toda approach
	\cite{LLWY2018, LLYZ2020, LLWYZ2026}, a shadow system describes
	the limiting scalar field and concentration points. The shadow
	degree and local blow-up constructions determine the Toda jump.
	Here we compute the degree differences with fixed constants before
	localization. For an interior singularity,
	\eqref{eq:interior-local-polynomial} has six terms. At a
	boundary singularity, the scalar and mixed jumps determine
	\eqref{eq:boundary-series-expanded} for nonpositive
	orders and the rule in Proposition \ref{prop:half-recursion}
	for general orders. The two formulas show why halving the
	interior masses changes the series.
	
	Corollaries \ref{cor:regular-degree} and
	\ref{cor:topological-existence} state the regular degree formula and
	its topological consequences, including results of closed surfaces in \cite{LLWY2018, LLWYZ2026}.
	Corollary \ref{cor:scalar-recovery} illustrates the scalar reductions
	and their relation to \cite{CL2003,CL2015, AHW2026}.
	Section \ref{sec:sing-special} proves the corollaries.
	
	The prescribed powers are locally integrable for $\ga_{i\ell}>-1$. Under \eqref{eq:sing-beta-spectrum}, the Green operator
	is well defined on the subspace of functions with zero average. The mass condition \eqref{eq:sing-nonresonance} excludes the candidate blow-up pairs.
	For some configurations the exclusion can be larger than needed.

	
	The present paper is organized as follows. In Section \ref{sec:2}, we study local masses, the comparison of
	Green operators, and parameter differences at $\beta=0$.
	Section \ref{sec:sing-localization} is devoted to developing the local comparison
	and the disk calculation. In Section \ref{sec:half-degree}, we compute
	the degree on a half-disk. Section \ref{sec:sing-special}
	proves the results stated in Section \ref{sec:main-results}.

\medskip
	\noindent\textbf{Notation.}
	We collect some  notation used throughout the paper.
	\begin{itemize}
		\item  $C>0$ is a generic constant that can vary from different occurrences or equations.
		\item  $C(\alpha, \beta, \ldots)$ means that the positive constant $C$ depends on $\alpha, \beta, \ldots$.
		\item $\mathbb{N}=\{1,2, \ldots\}$ denotes the set of positive integers and $\mathbb{N}_0=\mathbb{N} \cup\{0\}$. 
		\item For a finite set $E$, $\#E$ denotes the number of elements of $E$.
		\item For $r\in\R$, $\lfloor r\rfloor$ denotes the greatest integer not exceeding $r$.
		\item 
		In a stated limit, $g=O(f)$ means $|g|\le C|f|$ for some constant $C$, and $g=o(f)$ means $g/f\to0$. 
	\end{itemize}

\section{Compactness and degree jumps}\label{sec:2}

\subsection{Local masses and compactness}

We first describe the possible local mass pairs at a prescribed
singular point. Let $\ga _1,\ga _2>-1$ be the singular
orders of the two components, and set
\[
a=1+\ga _1>0,\quad b=1+\ga _2>0.
\]
We measure the local masses in units of $4\pi$ at an interior
point and $2\pi$ at a boundary point.

By the local Pohozaev identity, any possible mass pair
$(x,y)$ lies on the ellipse
\[
x^2+y^2-xy=ax+by.
\]
We use this relation to define a finite set $\mathcal L(a,b)$.
The initial six pairs are
\be \label{eq:initial-mass-pairs}
(0,0),\quad (a,0),\quad (0,b),\quad 
(a,a+b),\quad (a+b,b),\quad (a+b,a+b).
\ee
Starting from \eqref{eq:initial-mass-pairs}, add each pair
$(x',y')$ on the same ellipse for which
\[
x'\ge x,\quad y'\ge y,\quad
 (x'-x\in\N _0\ \text{or}\ y'-y\in\N _0 ).
\]
Repeat until the set is closed under this rule.

We now prove finiteness of the set.
Let $M=\max\{a,b\}$. Since $x,y\ge0$, every point on the
ellipse satisfies
\[
\frac{(x+y)^2}{4}
\le x^2+y^2-xy
=ax+by
\le M(x+y).
\]
Hence $x+y\le4M$ for all pairs in $\mathcal L(a,b)$.

Consider the rule for adding new pairs. Whenever one coordinate
increases by a positive integer, the sum $x+y$ increases by
at least one. Since $x+y\le4M$, this can happen only finitely
many times.

At each step without a positive integer increase, one coordinate stays fixed.
If $x'=x$, the ellipse equation has at most one new value
of $y'$, namely
\[
y'=b+x-y.
\]
Similarly, if $y'=y$, the only possible new value of $x'$ is
\[
x'=a+y-x.
\]
Thus, between two positive integer increases, every new pair
comes from one of the two reflections
\[
(x,y)\mapsto(a+y-x,y),\quad
(x,y)\mapsto(x,b+x-y).
\]
Repeated reflection produces at most six pairs:
\[
\begin{gathered}
(x,y),\quad (a+y-x,y),\quad (x,b+x-y),\\
(a+b-y,b+x-y),\quad
(a+y-x,a+b-x),\quad
(a+b-y,a+b-x).
\end{gathered}
\]

Each positive integer increment is at most $4M$, and the
associated line meets the ellipse in at most two points.
Between positive integer steps, there are at most six
distinct pairs. Thus both the number of steps and the
size of $\mathcal L(a,b)$ are uniformly bounded for
$(a,b)$ in compact subsets of $(0,\infty)^2$.

For sequences indexed by $n\to\infty$, the construction has the following closure property.
\begin{equation}\label{eq:mass-set-closure}
\begin{gathered}
 \text{If } (a_n,b_n)\to(a,b)\in(0,\infty)^2,\quad
 (x_n,y_n)\in\mathcal L(a_n,b_n),\quad
 \text{and }(x_n,y_n)\to(x,y),\\
 \text{then }(x,y)\in\mathcal L(a,b).
\end{gathered}
\end{equation}
Indeed, pass to a subsequence with the same initial pair type
from \eqref{eq:initial-mass-pairs}, the same number of steps,
and the same choices of coordinate and integer increment.
The intermediate pairs are bounded. In the limit, the
ellipse equation, coordinate inequalities and integer
increments remain valid for the construction of $\mathcal L(a,b)$.

Lin, Wei and Zhang \cite[Definition 1.1 and Theorem 1.2]{LWZ2015}
use the same construction with uniform $C^3$ estimates
on the positive part of the weights. Hu, Jevnikar and Moon
\cite[Proposition 2.10]{HJM2026} use even reflection for
the Neumann problem. Proposition \ref{prop:local-mass}
proves the version for Lipschitz weights and converging orders
used in the Green operator comparison.

At an ordinary point, we take $a=b=1$. The possible
nonzero mass pairs are then the five nonzero pairs in
\eqref{eq:initial-mass-pairs}. For smooth positive weights with
uniform $C^1$ estimates, Lin, Wei, Yang and Zhang
\cite[(1-6) and Theorem 1.5]{LWYZ2018} showed that, if
$1,a,b$ are linearly independent over $\mathbb Q$, the
possible mass pairs belong to \eqref{eq:initial-mass-pairs}.

For later use, write $E(x,y)=x^2+y^2-xy-ax-by$.

For $z_0\in\R^2$ and $r>0$, write
\[
B_r(z_0)=\{z\in\R^2:|z-z_0|<r\},
\quad B_r=B_r(0).
\]

Two-sided estimates on the positive weights alone do not
suffice for mass quantization. The following example illustrates this.
For a radial function on $\R^2$, let
\[
U(r)=-\frac32\ln(1+r^4)+10^{-2}e^{-r^2},
\quad
H(r)=(-\Delta U)e^{-U}.
\]
Direct calculation yields
\[
-\Delta U
=\frac{24r^2}{(1+r^4)^2}
+4\cdot10^{-2}(1-r^2)e^{-r^2}>0.
\]
For $r\in[0,1]$, both terms are nonnegative.
For $r\ge1$, the second term is negative, but its absolute
value is smaller than the first. Indeed, their ratio is bounded by
\[
\frac{2}{300}r^8e^{-r^2}<1.
\]
Thus $H(r)>0$. Moreover, $H(r)\to24$ as $r\to\infty$.
Since $H$ is continuous, we have
\[
0<\inf_{r\ge0}H(r)
\le\sup_{r\ge0}H(r)<\infty.
\]

For $\var>0$, define on $B_1$
\[
u_\var(z)
=U\Big(\frac{|z|}{\var}\Big)
-U\Big(\frac{1}{\var}\Big),
\quad
c_\var=\frac{e^{U(\frac{1}{\var})}}{2\var^2}.
\]
A direct calculation shows that
\[
-\Delta u_\var
=2c_\var H\Big(\frac{|z|}{\var}\Big)e^{u_\var}
\quad\text{ in }\, B_1,
\quad
u_\var=0\quad\text{ on }\, \pa B_1.
\]
Since $-rU'(r)\to6$ as $r\to\infty$, we obtain
\[
c_\var H\Big(\frac{|z|}{\var}\Big)e^{u_\var}\dd z
\rightharpoonup6\pi\delta_0
\quad\text{ as }\, \var\downarrow0.
\]
Thus the mass concentrates at the origin and tends to $6\pi$.
This is different from the $4\pi$ mass of a regular scalar
Liouville bubble.

The positive parts of the weights $H(|z|/\var)$ have uniform upper and
lower bounds, but their gradients are not uniformly bounded
as $\var\downarrow0$. Hence bounds on the positive parts of the weights
alone are not enough for mass quantization.

\Needspace{6\baselineskip}
With Lipschitz weights and converging orders, the
local mass pairs still lie in $\mathcal L(a,b)$.

\begin{prop}\label{prop:local-mass}
Let $w_{i,n}$ solve
\[
-\Delta w_{i,n}
=\sum_{j=1}^2a_{ij}f_{j,n}+F_{i,n},
\quad
f_{i,n}=|z|^{2\ga _{i,n}}H_{i,n}e^{w_{i,n}},
\quad i=1,2,
\]
in the unit disk $B_1\subset\R^2$. Suppose $\ga _{i,n}\to\ga _i>-1$
as $n\to\infty$, and suppose $f_{i,n}\dd z$ can concentrate only at $0$.
Assume the following estimates hold uniformly in $n$ for some $q>2$:
\[
\begin{gathered}
H_{i,n}(z)\in[C^{-1},C]\quad(z\in B_1),\quad
\|\nabla\ln H_{i,n}\|_{L^\infty(B_1)}\le C,\\
\|F_{i,n}\|_{L^q(B_1)}\le C,\quad
\int_{B_1}f_{i,n}\dd z\le C,\\
\operatorname{osc}_{\pa  B_1}w_{i,n}\le C.
\end{gathered}
\]
Then, after passing to a subsequence,
\[
\frac1{4\pi}
\lim_{r\downarrow0}\lim_{n\to\infty}
\Big(
\int_{B_r}f_{1,n}\dd z,\,
\int_{B_r}f_{2,n}\dd z
\Big)
\in\mathcal L(1+\ga _1,1+\ga _2).
\]
For a half-disk, impose weak homogeneous Neumann conditions on the full
diameter, including $0$, take the oscillation on the unit arc, and assume the
weight estimates up to the diameter. The mass unit is then $2\pi$.
At an ordinary point take $\ga _1=\ga _2=0$.
\end{prop}

\begin{proof}
The proof will be divided into six steps. Sequence limits and asymptotic
estimates below are taken as $n\to\infty$ unless another limit is stated.

\textbf{Step 1.} \textit{Reflection and removal of $F_{i,n}$.}

We first reduce the half-disk case to the full-disk case.
In a Neumann chart, extend the functions evenly across the
diameter. The homogeneous Neumann condition implies that the
extended functions satisfy the same equation in the full disk
in the weak sense. The even extension of each positive part of the weight
$H_{i,n}$ is still Lipschitz and has the same uniform bounds.

We next remove $F_{i,n}$. Let $P_{i,n}$ solve
\[
-\Delta P_{i,n}=F_{i,n}\quad\text{ in }\, B_1,
\quad P_{i,n}=0
\quad\text{ on }\, \pa B_1.
\]
By elliptic regularity,
\[
\|P_{i,n}\|_{W^{2,q}(B_1)}+
\|P_{i,n}\|_{C^{1,\alpha}(\overline B_1)}\le C,\quad i=1,2,
\quad
\alpha\in\Big(0,1-\frac{2}{q}\Big).
\]
Set
\[
\widetilde w_{i,n}=w_{i,n}-P_{i,n},
\quad
\widetilde H_{i,n}=H_{i,n}e^{P_{i,n}}.
\]
Then
\[
-\Delta\widetilde w_{i,n}
=\sum_{j=1}^2a_{ij}|z|^{2\ga_{j,n}}
\widetilde H_{j,n}e^{\widetilde w_{j,n}}.
\]
The weights $\widetilde H_{i,n}$ still have uniform
positive upper and lower bounds and a uniform Lipschitz bound.
We use the same notation for the new functions. Thus, from
now on, we may assume that
\[
-\Delta w_{i,n}=\sum_{j=1}^2a_{ij}f_{j,n}.
\]
On $B_{\frac12}$, each $w_{i,n}$ is the sum of its
logarithmic potential and a harmonic function with
uniformly bounded gradient. Indeed, in the disk Green
representation the image term has bounded first derivatives
in the inner disk, and the boundary oscillation bounds the
harmonic extension up to a constant.

For fixed $n$, the densities are integrable. A small disk
therefore has arbitrarily small mass. The logarithmic
Jensen estimate yields $e^{w_{i,n}}\in L^q$ on a smaller disk
for any fixed finite $q$, by choosing the disk small enough.
Only the positive diagonal log term needs an upper estimate,
since the off-diagonal term is bounded above. The singular
power is in $L^p$ for some $p>1$, so H\"older's inequality and
elliptic regularity imply local continuity of $w_{i,n}$.

\textbf{Step 2.} \textit{Selection of concentration points and oscillation estimates.}

We choose a finite set $S_n=\{0\}\cup\{z_{j,n}:1\le j\le N\}$,
with $N$ independent of $n$ after a subsequence, such that
\be 
\label{eq:selection}
f_{i,n}(z)\,
\operatorname{dist}(z,S_n)^2
\le C,
\quad
z\in B_{\frac12}\setminus S_n,
\quad i=1,2.
\ee 
The selection bounds oscillation on
disk boundaries away from the selected points. If
\[
\pa  B_r(c_n)\subset B_{\frac14},
\quad
\operatorname{dist}
 (\pa B_r(c_n),S_n)\ge cr,
\]
then
\be 
\label{eq:osc}
\operatorname{osc}_{\pa  B_r(c_n)}w_{i,n}
:=
\sup_{z\in\pa B_r(c_n)}w_{i,n}(z)
-\inf_{z\in\pa B_r(c_n)}w_{i,n}(z)
\le C,
\quad i=1,2.
\ee 
The constant is independent of $n$, $c_n$, and $r$.

Use the selection procedure in \cite[Section 2]{LWZ2015}.
During selection $S_n$ denotes the current set, starting from $\{0\}$.
Suppose that there is a point $q_n\in B_{\frac12}\setminus S_n$
such that
\[
d_n^2\max_{i=1,2}f_{i,n}(q_n)\to\infty,
\quad
d_n=\operatorname{dist}(q_n,S_n).
\]
Choose $p_n$ maximizing
\[
\Big(\frac{d_n}{2}-|z-q_n|\Big)^2
\max_{i\in\{1,2\}}f_{i,n}(z)
\quad\text{ over }\, z\in\overline{B_{d_n/2}(q_n)}.
\]
The expression vanishes on the disk boundary and is positive
at $q_n$, so $p_n$ lies in the open disk. Define
\[
\var_n=
\Big(\max_{i=1,2}f_{i,n}(p_n)\Big)^{-\frac12},
\quad
R_n=\frac{\frac{d_n}{2}-|p_n-q_n|}{\var_n}.
\]
By the choice of $p_n$,
\[
R_n\to\infty,\quad
\frac{\var_n}{\operatorname{dist}(p_n,S_n)}\to0,
\quad
\var_n^2f_{i,n}(p_n+\var_n z)\le4
\quad\text{ in }\, B_{\frac{R_n}{2}}.
\]

We now rescale around $p_n$:
\[
v_{i,n}(z)
=
w_{i,n}(p_n+\var_n z)
+\ln \Big(
\var_n^2|p_n|^{2\ga_{i,n}}H_{i,n}(p_n)
\Big).
\]
Since $0\in S_n$, we have $\var_n=o(|p_n|)$. The
Lipschitz bounds on $H_{i,n}$ and the convergence of
$\ga_{i,n}$ therefore imply that, for any fixed $R>0$,
\[
\frac{H_{i,n}(p_n+\var_n z)}{H_{i,n}(p_n)}
\to1,
\quad
\Big(\frac{|p_n+\var_n z|}{|p_n|}\Big)^{2\ga_{i,n}}
\to1
\quad\text{uniformly in }B_R.
\]
The rescaled equations thus have constant positive weights
in the limit. Local elliptic estimates lead to one of two cases after passing to a subsequence:
\[
v_{i,n}\to v_i,\quad
-\Delta v_i=2e^{v_i}\quad\text{ in }\, \R^2,
\quad
v_{j,n}\to-\infty\quad(j\ne i),
\]
or
\[
(v_{1,n},v_{2,n})\to(v_1,v_2),\quad
-\Delta v_i=\sum_{j=1}^2a_{ij}e^{v_j}
\quad\text{ in }\, \R^2.
\]
The entire-solution classification in \cite[Section 2]{LWZ2015}
yields the following mass pairs in units of $4\pi$
\[
(1,0),\quad (0,1),\quad (2,2).
\]
A component tending to $-\infty$ contributes no mass to the profile.

We add $p_n$ to $S_n$ and repeat the same procedure.
The distance to each earlier center is large compared
with both profile scales. If $p_n$ lies in a bounded disk
at an earlier scale, the density estimate there contradicts
$\operatorname{dist}(p_n,S_n)^2\max_{i\in\{1,2\}} f_{i,n}(p_n)\to\infty$.
Hence the disks at fixed multiples of the profile scales
are disjoint for large $n$. Each carries a fixed positive
amount of mass, while the total mass is bounded:
\[
\sum_{i=1}^2\int_{B_1}f_{i,n}\dd z\le C.
\]
Hence only finitely many points can be added. We arrive at
a set
\[
S_n=\{0,z_{1,n},\ldots,z_{N,n}\},
\quad N\in\N_0,
\]
for which \eqref{eq:selection} holds. All selected centers
tend to the origin by the assumption on concentration.

We next prove \eqref{eq:osc}. Let
$\pa  B_r(c_n)\subset B_{\frac14}$ satisfy
\[
\operatorname{dist}(\pa  B_r(c_n),S_n)\ge cr.
\]
For $x,y\in\pa  B_r(c_n)$, the Green representation yields
\be 
\label{eq:osc-1}
|w_{i,n}(x)-w_{i,n}(y)|
\le C|x-y|
+C\sum_{j=1}^2\int_{B_1}
\Big|\ln\frac{|x-z|}{|y-z|}\Big|
f_{j,n}(z)\dd z.
\ee 
The first term comes from the harmonic part of the
representation. Its gradient is uniformly bounded on a
smaller disk.

Set
\[
\kappa=\min\Big\{\frac c4,\frac14\Big\},
\quad
U=B_{\kappa r}(x)\cup B_{\kappa r}(y).
\]
By \eqref{eq:selection}, $f_{j,n}\le Cr^{-2}$ on $U$.
Hence
\[
\int_U
\Big|\ln\frac{|x-z|}{|y-z|}\Big|f_{j,n}(z)\dd z
\le
Cr^{-2}\int_{B_{3r}}
\Big(1+\Big|\ln\frac{|z|}{r}\Big|\Big)\dd z
=
C\int_{B_3}(1+|\ln|\zeta||)\dd\zeta
\le C.
\] 
On $B_1\setminus U$, the points $x$ and $y$ are at distance
at least $\kappa r$ from $z$, and $|x-y|\le2r$. Hence
\[
\frac{1}{1+\frac2\kappa}
\le\frac{|x-z|}{|y-z|}
\le1+\frac2\kappa.
\]
The total mass bound yields
\be 
\label{eq:osc-3}
\int_{B_1\setminus U}
\Big|\ln\frac{|x-z|}{|y-z|}\Big|
f_{j,n}(z)\dd z\le C.
\ee 
Combining \eqref{eq:osc-1}--\eqref{eq:osc-3} proves
\eqref{eq:osc}. The same estimate holds after rescaling,
if the disk boundary stays away from the limiting
concentration points.

\textbf{Step 3.} \textit{The local Pohozaev identity.}

We now derive the identity that relates the two local masses.
Let $c_n\in B_{\frac14}$, $r_n\to0$, and $J_n\to\infty$
satisfy
\[
J_nr_n\to0.
\]
Set
\[
D_n=B_{\frac{r_n}{J_n}}(c_n),
\quad
M_{i,n}=\int_{D_n}f_{i,n}\dd z.
\]
Assume that the mass in the surrounding annulus tends to zero:
\[
\sum_{i=1}^2
\int_{B_{J_nr_n}(c_n)\setminus D_n}
f_{i,n}\dd z\to0.
\]
If $c_n\ne0$, also assume that
\[
\frac{r_n}{|c_n|}\to0.
\]
Define
\be \label{def:mu-in}
\mu_{i,n}=
\left\{\begin{aligned}
&1+\ga_{i,n}&&\text{ if }\, c_n=0,\\
&1&& \text{ if }\, c_n\ne0.
\end{aligned}\right.
\ee 
Thus $\mu_{i,n}$ records the singular power when the disk
is centered at the prescribed singular point. If the disk
is away from that point, the power is almost constant on
the disk and the effective order is zero.

Choose $\zeta\in C_c^\infty([0,\infty))$ such that
\[
\zeta=1\quad\text{ on }\, [0,1],
\quad
\zeta=0\quad\text{ on }\, [2,\infty),
\]
and use the vector field
\[
Z_n(z)=(z-c_n)\zeta \Big(\frac{|z-c_n|}{r_n}\Big).
\]
Away from the origin,
\[
\nabla f_{i,n}
=f_{i,n}\Big(
\nabla w_{i,n}
+2\ga_{i,n}\frac{z}{|z|^2}
+\nabla\ln H_{i,n}
\Big).
\]
Taking the scalar product with $Z_n$, integrating, and
summing over $i$ yields
\[
\sum_{i=1}^2\int_{B_1}Z_n\cdot\nabla f_{i,n}\dd z
=
\sum_{i=1}^2\int_{B_1}
f_{i,n}Z_n\cdot\nabla w_{i,n}\dd z
+\sum_{i=1}^2\int_{B_1}
\Big(
2\ga_{i,n}\frac{Z_n\cdot z}{|z|^2}
+Z_n\cdot\nabla\ln H_{i,n}
\Big)f_{i,n}\dd z.
\]
Integrate by parts on $B_1\setminus B_\var$ and
then let $\var\downarrow0$, with $n$ fixed. The outer
boundary term is zero because $Z_n$ has compact support.
The inner boundary term also tends to zero. We obtain
\[
\sum_{i=1}^2\int_{B_1}
\Big(
\operatorname{div}Z_n
+2\ga_{i,n}\frac{Z_n\cdot z}{|z|^2}
+Z_n\cdot\nabla\ln H_{i,n}
\Big)f_{i,n}\dd z=-\sum_{i=1}^2\int_{B_1}
f_{i,n}Z_n\cdot\nabla w_{i,n}\dd z.
\]

To handle the right-hand side, write $w_{i,n}$ as a
logarithmic potential plus a harmonic function:
\[
h_{i,n}(z)
:=
w_{i,n}(z)
+\frac{1}{2\pi}\sum_{j=1}^2a_{ij}
\int_{B_1}\ln|z-\xi|\,f_{j,n}(\xi)\dd\xi.
\]
Since
$-\Delta w_{i,n}=\sum_{j=1}^2 a_{ij}f_{j,n}$,
we have $\Delta h_{i,n}=0$ in $B_1$. The oscillation
estimate from Step 2 and the mass bound yield
\[
\|\nabla h_{i,n}\|_{L^\infty(B_{\frac12})}\le C.
\]
The Green representation reads as follows.
For fixed $n$, continuity implies $f_{i,n}(z)\le C_n|z|^{2\ga_{i,n}}$
near zero. If $Z_n$ meets zero, then $|Z_n(z)|\le C|z|$.
In the double integral with the differentiated log, pairs at
comparable dyadic radii $s$ contribute
$O_n(s^{4+2\ga_{i,n}+2\ga_{j,n}})$ in absolute value as $s\downarrow0$,
with $n$ fixed.
For pairs at noncomparable radii the differentiated
kernel multiplied by $Z_n(z)$ is bounded. Thus the
integrals are absolutely convergent.
\[
\begin{aligned}
-\sum_{i=1}^2\int_{B_1}
f_{i,n}Z_n\cdot\nabla w_{i,n}\dd z
={}&
\frac{1}{2\pi}\sum_{i,j=1}^2a_{ij}
\iint_{B_1\times B_1}
\frac{Z_n(z)\cdot(z-\xi)}{|z-\xi|^2}
f_{i,n}(z)f_{j,n}(\xi)\dd z\dd\xi\\
&-\sum_{i=1}^2\int_{B_1}
f_{i,n}Z_n\cdot\nabla h_{i,n}\dd z.
\end{aligned}
\]
The matrix $A$ is symmetric. We may therefore exchange
$(i,z)$ and $(j,\xi)$ in the double integral and average
the two expressions to obtain
\begin{align}
&\,\sum_{i=1}^2\int_{B_1}
\Big(
\operatorname{div}Z_n
+2\ga_{i,n}\frac{Z_n\cdot z}{|z|^2}
+Z_n\cdot\nabla\ln H_{i,n}
\Big)f_{i,n}\dd z\nonumber\\
=&\,
\frac{1}{4\pi}\sum_{i,j=1}^2a_{ij}
\iint_{B_1\times B_1}
\frac{(Z_n(z)-Z_n(\xi))\cdot(z-\xi)}
{|z-\xi|^2}
f_{i,n}(z)f_{j,n}(\xi)\dd z\dd\xi-\sum_{i=1}^2\int_{B_1}
f_{i,n}Z_n\cdot\nabla h_{i,n}\dd z.\label{eq:Pohozaev-1}
\end{align}

On $D_n$, the vector field is $Z_n(z)=z-c_n$.
Terms with a variable in $B_{J_nr_n}(c_n)\setminus D_n$
are $o(1)$ by the annulus estimate and the uniform Lipschitz
estimate for $Z_n$. In the double integral with one variable
in the complement of $B_{J_nr_n}(c_n)$, the integrand is zero unless the
other variable lies in $B_{2r_n}(c_n)$. In that case the
quotient is $O(J_n^{-1})$. The terms containing $\nabla\ln H_{i,n}$
and $\nabla h_{i,n}$ are $O(r_n)$. The constants in both estimates
are independent of $n$. If $c_n=0$, then
\[
\operatorname{div}Z_n
+2\ga_{i,n}\frac{Z_n\cdot z}{|z|^2}
=2(1+\ga_{i,n})
\quad\text{ on }\, D_n.
\]
If $c_n\ne0$, the condition $r_n=o(|c_n|)$ yields
\[
\operatorname{div}Z_n
+2\ga_{i,n}\frac{Z_n\cdot z}{|z|^2}
=2+o(1)
\quad\text{uniformly on }\, D_n.
\]
Also,
\[
Z_n(z)-Z_n(\xi)=z-\xi
\quad\text{for }z,\xi\in D_n.
\]
Thus \eqref{eq:Pohozaev-1} reduces to
\[
2\mu_{1,n}M_{1,n}+2\mu_{2,n}M_{2,n}
=
\frac{M_{1,n}^2+M_{2,n}^2-M_{1,n}M_{2,n}}{2\pi}
+o(1).
\]
Suppose that
\[
(M_{1,n},M_{2,n})\to4\pi(x,y),
\quad
(\mu_{1,n},\mu_{2,n})\to(a,b).
\]
Here $(a,b)=(1+\ga_1,1+\ga_2)$ when $c_n=0$,
and $(a,b)=(1,1)$ when $c_n\ne0$. In the limit,
\[
x^2+y^2-xy=ax+by.
\]
In other words,
\[
E(x,y)=0.
\]

\textbf{Step 4.} \textit{Mass estimates between two consecutive scales.}

We estimate the mass between two scales that enclose
the same group of centers. The argument uses means on disk boundaries as in \cite[Lemmas 4.1--4.2]{LWYZ2018}.

Consider the annulus
\[
B_{R_n}(c_n)\setminus B_{\ell_n}(c_n).
\]
Assume that all selected centers inside the inner disk
are much closer to $c_n$ than $\ell_n$, while every
selected center beyond the inner disk is at distance
at least $2R_n$ from $c_n$:
\[
\max_{z\in S_n\cap B_{\ell_n}(c_n)}|z-c_n|
=o(\ell_n),
\quad
\operatorname{dist} (
c_n,S_n\setminus B_{\ell_n}(c_n)
  )\ge2R_n.
\]
We also assume that $B_{R_n}(c_n)\subset B_{\frac14}$.
Let $s_n$ be the distance from $c_n$ to the nearest selected center
not in the group, or a fixed small radius if there is no such center.
We use $R_n=o(s_n)$ as $n\to\infty$ to construct a profile on the whole
rescaled plane. For large $n$, these conditions imply
\[
\operatorname{dist}(\pa  B_r(c_n),S_n)
\ge\frac r2,
\quad
r\in[\ell_n,R_n].
\]
Hence the oscillation estimate \eqref{eq:osc} holds
uniformly on these disk boundaries.

Write $r=\ell_ne^t$ and define the mass in $B_r(c_n)$ by
\[
x_{i,n}(t)=\frac{1}{4\pi}
\int_{B_r(c_n)}f_{i,n}\dd z,
\quad
t\in\Big[0,\ln\frac{R_n}{\ell_n}\Big].
\]
We also define
\[
L_{i,n}(t)=
\left\{\begin{aligned}
   & \frac{1}{2\pi r}
\int_{\pa  B_r(c_n)}w_{i,n}\dd s
+2(1+\ga_{i,n})\ln r
&&\text{ if }\, c_n=0,\\ 
&\frac{1}{2\pi r}
\int_{\pa  B_r(c_n)}w_{i,n}\dd s
+2\ln r+2\ga_{i,n}\ln|c_n|
&&\text{ if }\, c_n\ne0.
\end{aligned}\right.
\]
When $c_n\ne0$, assume in addition that
$R_n=o(|c_n|)$. Let $\mu_{i,n}$ be as in
\eqref{def:mu-in}.

By the oscillation estimate and Gauss' formula,
\[
c e^{L_{i,n}}\le x'_{i,n}\le C e^{L_{i,n}},
\]
and
\[
L'_{1,n}=2\mu_{1,n}-4x_{1,n}+2x_{2,n},
\quad
L'_{2,n}=2\mu_{2,n}+2x_{1,n}-4x_{2,n}.
\]
Here the prime denotes differentiation with respect to $t$.
The constants do not depend on $n$ or on the length of
the interval. Since the masses and $\mu_{i,n}$ are bounded,
we also have
\be 
\label{eq:s4-2}
|L'_{i,n}(t)|\le C,\quad i=1,2.
\ee 

We now check whether mass increases beyond the inner disk.
Assume both components have fast decay on its boundary:
\be 
\label{eq:s4-ass-1}
L_{i,n}(0)\to-\infty,\quad i=1,2.
\ee 
Let
\[
(x,y)=
\lim_{n\to\infty}\frac{1}{4\pi}
\int_{B_{\ell_n}(c_n)}(f_{1,n},f_{2,n})\dd z
\ne(0,0).
\]
Assume also that this mass pair satisfies the identity
from Step 3:
\[
E(x,y)=x^2+y^2-xy-ax-by=0,
\quad
(a,b)=\lim_{n\to\infty}(\mu_{1,n},\mu_{2,n}).
\]
Using the formulas for $L'_{i,n}$, we obtain
\[
x\lim_{n\to\infty}L'_{1,n}(0)
+y\lim_{n\to\infty}L'_{2,n}(0)
=-2 [x(2x-y-a)+y(2y-x-b)  ]
=-2(ax+by)<0.
\]
At least one of the two limiting derivatives is therefore
negative. After exchanging the components if necessary,
we may assume that
\[
L'_{1,n}(0)\le-\eta
\]
for some $\eta>0$. Set
\[
u_i(t)=x_{i,n}(t)-x_{i,n}(0)\ge0.
\]
As long as $u_2(t)\in[0,\eta/4]$, we have
\[
L'_{1,n}(t)
=L'_{1,n}(0)-4u_1(t)+2u_2(t)
\le-\frac{\eta}{2}.
\]
Hence
\[
0\le u_1(t)
\le C\int_0^t e^{L_{1,n}(s)}\dd s
\le\frac{2C}{\eta}e^{L_{1,n}(0)}
=o(1)
\]
uniformly for $t$ up to the first time when $u_2(t)$ reaches $\eta/4$,
or throughout the interval if it never reaches $\eta/4$.

There are two cases, according to the sign of
$\lim_{n\to\infty}L'_{2,n}(0)$.

First suppose that this limit is nonpositive. Then
\[
L'_{2,n}(t)
=L'_{2,n}(0)+2u_1(t)-4u_2(t)
\le\var_n-4u_2(t),
\quad
\var_n\ge0,\quad\var_n\to0.
\]
Since
\[
c e^{L_{2,n}}\le u'_2\le C e^{L_{2,n}},
\]
we get
\[
\frac{\dd(e^{L_{2,n}})}{\dd u_2}
=\frac{e^{L_{2,n}}L'_{2,n}}{u'_2}
\le\frac{\var_n}{c}-\frac{4}{C}u_2.
\]
Integrating from $u_2=0$ to $u_2(t)$ yields
\be 
\label{eq:s4-1}
0<e^{L_{2,n}(t)}
\le e^{L_{2,n}(0)}
+\frac{\var_n}{c}u_2(t)
-\frac{2}{C}u_2(t)^2.
\ee 
Fix $\delta\in(0,\eta/4)$. If $u_2$ reached $\delta$,
then \eqref{eq:s4-1} implies
\[
0<e^{L_{2,n}(t)}
\le e^{L_{2,n}(0)}
+\frac{\var_n}{c}\delta
-\frac{2}{C}\delta^2<0
\]
for large $n$, which is impossible. Thus $u_2$ cannot
reach any fixed $\delta\in(0,\eta/4)$. Together with
$u_1=o(1)$, we obtain
\[
\sup_{t\in[0,\ln\frac{R_n}{\ell_n}]}
 (u_1(t)+u_2(t)  )\to0.
\]
In this case, no new mass appears in the annulus.

Now suppose that
$L'_{2,n}(0)\to\eta_0>0$. Choose
\[
\delta\in\Big(0,\min\Big\{\frac{\eta}{4},\frac{\eta_0}{16}\Big\}\Big).
\]
As long as $u_2(t)\in[0,\delta]$, we have
\be 
\label{eq:s4-3}
0\le u_1(t)
\le\frac{2C}{\eta}e^{L_{1,n}(0)}=o(1).
\ee 
For large $n$, we therefore have
\be 
\label{eq:s4-4}
L'_{2,n}(t)
=L'_{2,n}(0)+2u_1(t)-4u_2(t)
\ge\frac{3\eta_0}{4}-4\delta
\ge\frac{\eta_0}{2}.
\ee 
Consequently,
\[
u_2(t)
\le C\int_0^t e^{L_{2,n}(s)}\dd s
\le\frac{2C}{\eta_0}e^{L_{2,n}(t)}.
\]
Suppose the total increase at the outer radius is at
least $\varepsilon>0$ on a subsequence. Take
$\delta\in(0,\varepsilon/2)$ as well, and fix $M>0$ with
$2Ce^{-M}/\eta_0<\delta$. Stop when $r=R_n$, $u_2=\delta$,
or $L_{2,n}=-M$, whichever happens first.
Up to this time \eqref{eq:s4-3} and \eqref{eq:s4-4}
hold. At $u_2=\delta$ and $L_{2,n}\le-M$, the last estimate implies
$\delta\le 2Ce^{-M}/\eta_0<\delta$.
At $r=R_n$, if neither threshold is reached,
$u_1+u_2\le o(1)+\delta<\varepsilon$.
Thus the first stopping time $t_n$ satisfies
$L_{2,n}(t_n)=-M$ and $u_2(t_n)<\delta$.

Write $r_n=\ell_ne^{t_n}$. Since $r_n\le R_n=o(s_n)$,
on each fixed rescaled annulus the exterior centers escape
to infinity. The inner centers converge to zero by
$\ell_n/r_n\to0$, proved just below. If $c_n\ne0$, the
origin is an exterior center, so $s_n\le |c_n|$ and the
normalized power converges uniformly on every fixed
rescaled annulus. Hence \eqref{eq:osc}, Gauss' formula
and the bound \eqref{eq:s4-2} apply on those annuli,
including at radii larger than $R_n/r_n$. The slope
estimate \eqref{eq:s4-4} is used only before $t_n$.
From \eqref{eq:s4-ass-1} and
\eqref{eq:s4-2}, we obtain
\[
t_n\to\infty,
\quad
\frac{\ell_n}{r_n}\to0.
\]
For the first component, $L'_{1,n}\le-\eta/2$ on
$[0,t_n]$. Hence
\[
L_{1,n}(t_n)
\le L_{1,n}(0)-\frac{\eta}{2}t_n\to-\infty.
\]
Consider the rescaled potentials
\[
v_{i,n}(z)=w_{i,n}(c_n+r_nz)+
\left\{\begin{aligned}
&2(1+\ga_{i,n})\ln r_n&&\text{ if }\, c_n=0,\\
&2\ln r_n+2\ga_{i,n}\ln|c_n|&& \text{ if }\, c_n\ne0.
\end{aligned}\right.
\]
By \eqref{eq:s4-2}, the means on boundaries at radii in a fixed annulus
are $L_{i,n}(t_n)+O(1)$. By \eqref{eq:osc},
$v_{1,n}\to-\infty$ and a two-sided estimate for $v_{2,n}$
on that annulus. The rescaled weights are bounded above
and below there and converge after passing to a
subsequence. Local elliptic estimates yield a finite limit
of $v_{2,n}$ on the punctured plane. The first rescaled
density tends to zero there, while the second has a
positive limit with finite integral by Fatou's lemma.

For the second component, fix $\theta\in(0,1)$ and set
$t_{\theta,n}=t_n+\ln\theta$. For large $n$,
$t_{\theta,n}\in(0,t_n)$ and
$\ell_ne^{t_{\theta,n}}=\theta r_n$. By
\eqref{eq:s4-4},
\[
L_{2,n}(t_{\theta,n})
\le L_{2,n}(t_n)
-\frac{\eta_0}{2}(t_n-t_{\theta,n})
=-M+\frac{\eta_0}{2}\ln\theta.
\]
Hence
\[
\frac{1}{4\pi}
\int_{B_{\theta r_n}(c_n)\setminus B_{\ell_n}(c_n)}
f_{2,n}\dd z
\le Ce^{-M}\theta^{\frac{\eta_0}{2}}+o(1).
\]
Here $M$ and $\theta\in(0,1)$ are fixed as $n\to\infty$.
Together with \eqref{eq:s4-3}, this shows that
\[
\lim_{\theta\downarrow0}\lim_{n\to\infty}
\frac{1}{4\pi}
\int_{B_{\theta r_n}(c_n)}
(f_{1,n},f_{2,n})\dd z
=(x,y).
\]
Thus the mass at the origin of the new rescaled limit
is exactly the mass already found inside the smaller disk.
The second component adds the positive mass of the
limiting density off the origin.

We now choose radii where both components have fast decay.
The same choice is used in Steps 5--6. Suppose the limit at scale $r_n=o(s_n)$
has finite mass and the densities converge uniformly on
fixed annuli beyond the limiting centers. For a finite
limiting potential $v_i$, the corrected mean
$\overline v_i(R)+2\mu_i\ln R$ has bounded derivative in
$\ln R$ by Gauss' formula, where
$\mu_i=\lim_{n\to\infty}\mu_{i,n}$. Beyond all limiting centers,
the exponential of this mean is comparable to the
limiting density times $R^2$ by \eqref{eq:osc}.
Integrability in $\dd R/R$ and the derivative estimate
imply decay to zero as $R\to\infty$. A vanishing component already has
zero limiting density.

Take $J$, $J^2$, and $J^3$ beyond the limiting centers, so
the rescaled weak limits assign zero mass to the boundaries.
First take $n\to\infty$ at each fixed $J$, and then let $J\to\infty$.
Weak convergence in the disks and uniform convergence on the annuli allow
a choice of $J_n\to\infty$ slowly enough that $J_n^3r_n=o(s_n)$,
\[
\sum_{i=1}^2
\int_{B_{J_n^3r_n}(c_n)\setminus B_{J_nr_n}(c_n)}
f_{i,n}\dd z=o(1),\quad
\max_{i\in\{1,2\}}\sup_{z\in\pa B_{J_n^2r_n}(c_n)}
(J_n^2r_n)^2 f_{i,n}(z)=o(1).
\]
At all three radii, the enclosed mass tends to the full
mass of the rescaled limit, including its point masses.
Both components have fast decay on $\pa B_{J_n^2r_n}(c_n)$.
If $c_n\ne0$, the nearest exterior center is at distance
at most $|c_n|$, since the mark is not in the group.

Apply Step 3 with cutoff radius $J_n^2r_n$. The inner
and outer radii are $J_nr_n$ and $J_n^3r_n$, resp.
Since the mass in the intervening annulus tends to zero,
the Pohozaev identity implies
\[
E(x,y')=0,
\]
where $(x,y')$ is the limiting mass pair inside
$B_{J_nr_n}(c_n)$. The first coordinate is unchanged,
and the scalar profile adds positive mass, so $y'>y$. Since $E(x,y)=0$, we have
\[
0=E(x,y')-E(x,y)
=(y'-y)(y'+y-x-b).
\]
As $y'>y$, we obtain $y'=b+x-y$.
The same argument, with the two components exchanged,
shows that an increase in the first coordinate must satisfy
\[
x'=a+y-x.
\]
After each mass increase above, the new pair lies in $\mathcal L(a,b)$.

\textbf{Step 5.} \textit{The first mass at the prescribed singular point.}

We now determine the first mass that can form at the
origin. Let $d_n$ be half the distance from the origin
to the nearest ordinary selected center. With no ordinary
center, take $d_n$ to be a fixed small number.
Define $\delta_n>0$ by
\[
-2\ln\delta_n
=
\max_{i\in\{1,2\}}\max_{z\in\overline B_{d_n}}
\frac{w_{i,n}(z)}{1+\ga_{i,n}}.
\]

First suppose that $\delta_n=o(d_n)$. In this case
$\delta_n\to0$. Rescale by $\delta_n$ and set
\[
v_{i,n}(z)
=w_{i,n}(\delta_n z)
+2(1+\ga_{i,n})\ln\delta_n.
\]
By the definition of $\delta_n$,
\[
v_{i,n}\le0
\quad\text{ in }\, B_{\frac{d_n}{\delta_n}}.
\]
Choose $i_n\in\{1,2\}$ and
$q_n\in\overline B_{d_n}$ where the maximum defining
$\delta_n$ is attained. If $q_n\ne0$, then
$\operatorname{dist}(q_n,S_n)=|q_n|$, because
$B_{d_n}$ contains no ordinary selected center.
By the selection estimate \eqref{eq:selection},
\[
1\ge C^{-1}f_{i_n,n}(q_n)|q_n|^2
\ge C^{-1}
\Big(\frac{|q_n|}{\delta_n}\Big)^{
2(1+\ga_{i_n,n})}.
\]
Here we used the uniform lower bound for $H_{i_n,n}$.
Thus $q_n/\delta_n$ stays bounded. If $q_n=0$, this
is immediate. In either case, one rescaled component
takes the value zero at a bounded point. On any fixed
disk the rescaled right-hand sides have a uniform $L^p$
estimate for some $p>1$, since $v_{i,n}\le0$ and the
orders stay above $-1$. Subtract the Dirichlet potentials
of the right-hand sides on a slightly larger disk.
A uniform $C^0$ estimate holds for the Dirichlet potentials.
Harnack's inequality
for the harmonic parts yields a finite limit for the
component with value zero at a bounded point, after
passing to a subsequence with $i_n$ fixed. The other
component has a finite limit or tends locally uniformly
to $-\infty$.

Moreover,
\[
|z|^{2\ga_{i,n}}
H_{i,n}(\delta_n z)e^{v_{i,n}(z)}
\le C|z|^{2\ga_{i,n}}.
\]
Choose $\var>0$ so that
$\ga_{i,n}\ge-1+\var$ for large $n$.
Since $v_{i,n}\le0$ and $H_{i,n}\le C$, for
$\theta\in(0,1)$ we have
\[
\int_{B_\theta}
|z|^{2\ga_{i,n}}
H_{i,n}(\delta_n z)e^{v_{i,n}(z)}\dd z\le
C\int_{B_\theta}|z|^{-2+2\var}\dd z
\le C\theta^{2\var}\to0
\quad\text{ as }\, \theta\downarrow0,
\]
uniformly in $n$. Hence the rescaled limit has no
additional point mass at the origin.

The scalar and entire Toda classifications yield $(a,0)$,
$(0,b)$ or $(a+b,a+b)$ in units of $4\pi$.
See \cite[Section 5]{LWZ2015} for the singular profiles.
We can choose the radii as in Step 4 since $\delta_n=o(d_n)$.

Now assume $\delta_n\ge c d_n$ for some fixed $c>0$.
By the definition of $\delta_n$,
\[
e^{w_{i,n}}
\le\delta_n^{-2(1+\ga_{i,n})}
\quad\text{ in }\, B_{d_n}.
\]
Therefore,
\[
\int_{B_{\theta d_n}}f_{i,n}\dd z
\le C\theta^{2(1+\ga_{i,n})},
\quad \theta\in(0,1).
\]
Letting $n\to\infty$ and then $\theta\downarrow0$,
we obtain
\[
\lim_{\theta\downarrow0}\lim_{n\to\infty}
\frac{1}{4\pi}
\int_{B_{\theta d_n}}(f_{1,n},f_{2,n})\dd z
=(0,0).
\]
Thus this case produces no initial mass at the origin.

\textbf{Step 6.} \textit{Classification of the full local mass.}

First consider a group of selected centers with representative
$c_n$ chosen from the group, and take $c_n=0$ if the group
contains the mark. Let $s_n$ be the distance from $c_n$
to the nearest center not in the group. Use a fixed small
radius for $s_n$ when there is no exterior center.
Suppose a disk of radius $\ell_n=o(s_n)$ already encloses
the group, and the group's diameter is $o(\ell_n)$.
Suppose also that its limiting mass pair is nonzero and
belongs to the local mass set, with orders $(a,b)$ for a
group containing the mark and $(1,1)$ otherwise.

We claim that $\ell_n$ can be chosen so that
the mass in $B_{R_n}(c_n)\setminus B_{\ell_n}(c_n)$ is $o(1)$
for any larger radius $R_n=o(s_n)$.
Otherwise pass to a subsequence and choose $R_n$ with
positive excess mass. We may enlarge $R_n$ within $o(s_n)$
to have $\ell_n=o(R_n)$. In a group away from the mark,
$R_n=o(|c_n|)$. Step 4 yields $o(1)$ excess in the
nonpositive-slope case. In the positive-slope case,
the first crossing produces a scalar
profile at scale $r_n\le R_n$, hence $r_n=o(s_n)$.
The radius chosen in Step 4 for this profile is still $o(s_n)$.
The reflection in Step 4 increases one coordinate and leaves the
other fixed. The new pair belongs to the local mass set.

All replacements within this group use the same
limiting orders $a,b$. At a nonzero ellipse pair, write $p=a+y-2x$ and $q=b+x-2y$ for the
two possible increments. Then $xp+yq=-ax-by<0$.
If the first reflection increases $x$, we have $p>0$,
$q<0$, and the increments become $(-p,p+q)$. A second
increase is possible only in $y$, in which case the
increments become $(q,-p-q)$, both strictly negative.
The argument is symmetric when the first increase is
in $y$. Hence there are at most two replacements.
Any positive excess after the last replacement leads to
another strict increase by Step 4, a contradiction.
Therefore, after the finitely many subsequence choices,
any radius $R_n=o(s_n)$ larger than the final $\ell_n$
captures the same limiting mass. In particular,
\[
\lim_{\theta\downarrow0}\limsup_{n\to\infty}
\frac{1}{4\pi}\int_{B_{\theta s_n}(c_n)}
(f_{1,n},f_{2,n})\dd z
=
\lim_{\theta\downarrow0}\liminf_{n\to\infty}
\frac{1}{4\pi}\int_{B_{\theta s_n}(c_n)}
(f_{1,n},f_{2,n})\dd z
\]
equals the final mass pair, with limits taken componentwise.
The lower estimate follows since $B_{\theta s_n}(c_n)$
contains $B_{\ell_n}(c_n)$ with the final choice of $\ell_n$ for fixed $\theta>0$.
If the upper limit exceeded the final mass, choose
$\theta_k\downarrow0$ and increasing indices $n_k\to\infty$ so that
$\ell_{n_k}<\theta_k s_{n_k}$ and the excess stays bounded
below by a positive constant. The radii
$R_{n_k}=\theta_k s_{n_k}$ contradict the terminal
property.

We now apply this comparison to the finite collection
of all selected centers, including the mark. Pass to a
subsequence so all ratios of pairwise distances have
limits. Starting with the whole collection, split each
group of diameter $d_n>0$ into classes of centers at
mutual distance $o(d_n)$. There are at least two classes,
with distances comparable to $d_n$ between distinct
classes. For each subgroup, the other classes in the same group
are at distances comparable to $d_n$. Centers beyond this group
are farther away on a larger scale. Thus the nearest exterior
distance of each subgroup is comparable to $d_n$. The splitting ends
at singletons. Classify the enclosed mass of each group, then use
the scale comparison to pass to the next larger group.

For an ordinary singleton, the selected profile of
Step 2 has scale $o(s_n)$ and one of the three nonzero
initial mass pairs recorded there. Choose the radius as in Step 4.
The scale comparison then determines the mass at the next scale.
For the marked singleton, Step 5 either produces a nonzero
initial profile of scale $o(s_n)$, or shows that all
disks of radius $o(s_n)$ have mass $o(1)$. In the latter
case the estimate from Step 5 shows that the mark has zero
point mass after rescaling at the next larger scale. The same
argument applies when the full collection has one center.

Consider a group with at least two subgroups and suppose
the mass of every subgroup has been classified. Rescale
at the group diameter $d_n$, centered at its representative
$c_n$. If the group omits the mark, $d_n=o(s_n)$ and
$s_n\le |c_n|$, so the rescaled powers have constant limits.
After passing to a subsequence, the subgroups have distinct
limiting positions $p_j$, $j=1,\ldots,J$, where $J$ is the
number of subgroups. Positivity and
bounded total masses allow weak limits of the scaled
measures. For a continuity radius $\theta>0$ at $p_j$,
the physical disk of radius $\theta d_n$ centered at
$c_n+d_np_j$ lies between disks of radii
$\theta d_n/2$ and $2\theta d_n$ about the center of the corresponding
subgroup for large $n$. Both radii are comparable to $\theta$
times the subgroup's exterior distance. Apply the scale comparison for the
subgroup, taking $n\to\infty$ and then $\theta\downarrow0$
through continuity radii. The two bounds identify
the terminal mass of the subgroup at $p_j$. Denote this
pair by $(x_j,y_j)$ in units of $4\pi$.

On compact subsets of the punctured plane, the selection
bound controls the rescaled densities. Use the potentials
from Step 4 with $r_n=d_n$. Join points of a compact
set to a fixed regular point by chains of short segments
in a larger compact set away from the punctures. Disk boundaries
with these segments as diameters satisfy
\eqref{eq:osc}. Summing their oscillation estimates bounds
the difference from the fixed regular value. The
selection estimate bounds the potentials above on the
same compact sets. Pass to a subsequence on which
its value at the regular point either converges or tends
to $-\infty$. In the first case the local elliptic estimates
yield a finite limit throughout the punctured plane. In the
second case the component tends locally uniformly to
$-\infty$. Thus the densities converge uniformly on
compact sets away from the subgroup positions.
For a finite component, the logarithmic contribution
at $p_j$ has mean on $\pa B_r(p_j)$
$2(A(x_j,y_j)^{\mathsf T})_i\ln(1/r)$ in the limiting
potential at radius $r$. To see this, subtract the
potential at a fixed regular point in the rescaled
Green representation. The difference of the two log
kernels is $O(1/R)$ as $R\to\infty$, uniformly in $n$ for fixed
evaluation points, when the integration variable has distance greater than $R$.
On bounded sets the log potentials
converge in distributions. Near a regular point,
the local density estimate also permits pointwise
convergence. The part of the limiting measure
without an atom at $p_j$ has mean on $\pa B_r(p_j)$
$o(\ln(1/r))$ as $r\downarrow0$, by the mean of the log kernel
on the disk boundary. Here the weak limit is taken as $n\to\infty$
before letting $r\downarrow0$ in its potential.

At least one subgroup has nonzero mass, since the group
contains an ordinary selected center. For a subgroup with
nonzero mass, take $(a_j,b_j)=(a,b)$ if the mark lies in
the subgroup and $(a_j,b_j)=(1,1)$ otherwise. The classified pair satisfies
\[
x_j(2x_j-y_j-a_j)+y_j(2y_j-x_j-b_j)
=a_jx_j+b_jy_j>0.
\]
At least one component exceeds its integrability threshold.
For example, if $2x_j-y_j>a_j$ and the first component
has a finite limit away from $p_j$, the mass near $p_j$
is bounded below by a positive multiple of
\[
\int_0^\var r^{2a_j-1-2(2x_j-y_j)+o(1)}\dd r=\infty
\]
by Jensen's inequality, for any sufficiently small $\var>0$.
The error in the exponent tends to zero as $r\downarrow0$.
The power $a_j-1$ is present at
$p_j=0$ if the subgroup contains the mark and is zero at
an ordinary subgroup. This contradicts the finite mass.
Consequently at most one component can have a nonzero
limiting density off the subgroup positions.

Choose radii as in Step 4, now at the group scale $d_n$.
The rescaled masses include all point masses of the subgroups
and the remaining density of at most one component.
For the enclosed mass pair $(x,y)$, Step 3 yields
\be\label{eq:s6-1}
E(x,y)=0,\quad x\ge\sum_{j=1}^J x_j,\quad y\ge\sum_{j=1}^J y_j, \quad
\Big(x-\sum_{j=1}^J x_j\Big)\Big(y-\sum_{j=1}^J y_j\Big)=0.
\ee
If the group is ordinary, $(a,b)=(1,1)$ and every subgroup
pair has integer coordinates. At least one coordinate
of $(x,y)$ is thus an integer. Since
$x,y\in[0,1+2/\sqrt3]\subset[0,3)$, substitution of $0,1,2$
into one coordinate of $E=0$ places the pair in
$\mathcal L(1,1)$.

If the group contains the mark, denote the mass of its
subgroup containing the mark by $(x_0,y_0)\in\mathcal L(a,b)$.
Every other subgroup contributes integer coordinates.
By \eqref{eq:s6-1}, $x\ge x_0$ and $y\ge y_0$, and at
least one of $x-x_0$, $y-y_0$
is a nonnegative integer. With $E(x,y)=0$, this is
the defining rule of $\mathcal L(a,b)$.

The enclosed mass pair therefore belongs to the corresponding local mass set.
Apply the scale comparison before passing to the next larger group.
The induction ends at the full collection, for which $s_n$ is fixed.
Taking $n\to\infty$ and then $\theta\downarrow0$ in the
terminal comparison for radii $\theta s_n$ identifies the
local mass in the statement of the proposition.

We finish by checking that the argument only uses the
Lipschitz bounds on the positive parts of the weights. For any fixed
$R>0$ and any rescaling with $r_n\to0$,
\[
\|\ln H_{i,n}(c_n+r_n\,\cdot)-\ln H_{i,n}(c_n)\|_{L^\infty(B_R)}
\le CRr_n,\quad \|\nabla_z[\ln H_{i,n}(c_n+r_nz)]\|_{L^\infty(B_R)}
\le Cr_n.
\]
If the prescribed point is far from the group at scale $r_n$,
the change in the normalized power contributes an error of size
\[
O\Big(\frac{r_n}{|c_n|}\Big)=o(1)
\]
as $n\to\infty$, uniformly for $z\in B_R$ at fixed $R$.
We also use $\ga_{i,n}$ in Gauss' formula and in the
Pohozaev identity until the limit is taken. Since $\ga_{i,n}\to\ga_i>-1$, discard finitely many indices
and choose $p>1$ with
\[
\sup_{n\ge1}\big\||z|^{2\ga_{i,n}}\big\|_{L^p(B_1)}<\infty,
\quad i=1,2.
\]
Equation \eqref{eq:mass-set-closure} yields the mass set
for the limiting orders.

Finally, even reflection doubles each local mass.
Thus the mass unit is $4\pi$ on the full disk and
$2\pi$ on the original half-disk.
\end{proof}

At $\beta=0$, we use
\[
u_i=\sum_{j=1}^2a_{ij}G^g_0f_j,\quad
f_i=c_iV_i e^{u_i},\quad c_i\ge0,\quad i=1,2.
\]
Assume that the total masses are uniformly bounded.
Away from the concentration points, choose a small ball
and split the Green integral into the parts inside and
in its complement. Jensen's and H\"older's inequalities
estimate the inner integral when the local mass is small.
Near a singular point, first choose $p>1$ for which the
prescribed power belongs to $L^p$, then choose the mass
threshold. The total mass bounds the outer integral.
Thus $u_i$ are locally bounded away from concentration
and converge locally on a subsequence.

For Proposition \ref{prop:local-mass}, write the
local Green potential as a logarithmic term plus a regular
part $S_i$. If $c_i>0$, set $\widetilde u_i=u_i+\ln c_i-S_i$.
The new weight is the original weight times $e^{S_i}$.
Bounded masses and estimates for the regular Green term
yield uniform $C^1$ estimates on smaller charts, including
boundary charts. After dividing out the prescribed powers,
the weights are uniformly positive and bounded.
On disk boundaries away from the concentration points, the
potential estimates bound oscillation, unchanged
by adding $\ln c_i$.
In a boundary chart, use the mass set for the reflected problem.
For orders in a compact subset of $(-1,\infty)$, the
powers are uniformly bounded in one $L^p$, $p>1$.
If $c_i=0$, its density vanishes. Apply the scalar
form of the dilation identity in Step 3 to the
other component. With $\mu$ its local order plus one,
the mass in units of $4\pi$ after reflection if needed
satisfies $x(x-\mu)=0$. This is the corresponding
axis of $\mathcal L(a,b)$.

The following criterion determines which components
concentrate all their mass.

\begin{lem}\label{lem:full-concentration}
In the preceding Green representation, let
$f_{i,n}=c_{i,n}V_{i,n}e^{u_{i,n}}$ have bounded total masses. Assume that
as $n\to\infty$ the orders converge to limits greater than $-1$. Assume
also that the positive parts of the weights are uniformly bounded above
and away from zero, the potentials are locally uniformly bounded off
the concentration points, and the local masses satisfy the Pohozaev identity of
Proposition \ref{prop:local-mass}. If $c_{i,n}\to0$ as $n\to\infty$,
the limiting measure of component $i$ is supported on the concentration
points. This convergence of $c_{i,n}$ holds if a nonzero normalized mass
pair $(x,y)$ satisfies
\[
(A(x,y)^{\mathsf T})_i\ge\mu_i
\]
at some concentration point, where $\mu_i$ is one plus the local
order of component $i$.
At any nonzero pair, the inequality is strict for at least one component.
The same conclusions hold with uniformly bounded regular corrections
to the potentials and on a Dirichlet disk without boundary concentration.
\end{lem}

\begin{proof}
Off the concentration points, $u_{i,n}$ is locally bounded.
The weights are uniformly locally integrable there, since
the orders are bounded away from $-1$. Thus $c_{i,n}\to0$
implies local $L^1$ convergence of $f_{i,n}$ to zero there,
and the limiting measure is supported on the concentration points.

Fix a concentration point $q$ and write $a=\mu_1$, $b=\mu_2$.
Let $u_i$ be the limiting potential off the concentration
points. Take its mean over the boundary of the coordinate disk
of radius $r$ about $q$, after reflection at a boundary point.
The leading term is
$2(A(x,y)^{\mathsf T})_i\ln(1/r)$. The remaining potential
has mean $o(\ln(1/r))$ on the same boundary as $r\downarrow0$, because
the remaining measure has no point mass at $q$.

Suppose that $c_{i,n}\ge c_0>0$ on a subsequence and
$(A(x,y)^{\mathsf T})_i>\mu_i$. At each fixed radius the
local powers converge. Jensen's inequality on the
boundaries and Fatou's lemma, taking the limit in $n$
before the limit in the radius, imply
\[
\int_0^{r_0}
r^{2\mu_i-1-2(A(x,y)^{\mathsf T})_i+o(1)}\dd r
=\infty
\]
for every sufficiently small $r_0>0$. The error in the exponent tends to zero as $r\downarrow0$.
The divergence contradicts the uniform mass estimate. Hence $c_{i,n}\to0$ whenever
$(A(x,y)^{\mathsf T})_i>\mu_i$.

At least one component satisfies this inequality. Indeed,
since $E(x,y)=0$,
\[
x(2x-y-a)+y(2y-x-b)=ax+by>0.
\]
Thus $2x-y>a$ or $2y-x>b$.

If $(A(x,y)^{\mathsf T})_i=\mu_i$, the same identity
implies strict inequality for the
other component. Its measure is a finite sum of point
masses by the preceding argument. There are finitely many
such points: every nonzero local pair has coordinate sum
at least $\min\{a,b\}$ in the local unit, and the total mass
is bounded. Its potential is therefore its logarithmic term
at $q$ plus a bounded function near $q$. In the potential of component $i$,
the remaining self-interaction is bounded below, since
the Green kernel is bounded below. Hence the limiting
potential $u_i$ satisfies
$u_i\ge 2\mu_i\ln(1/r)-C$ at distance $r$ from $q_k$
in the chart. If $c_{i,n}\ge c_0>0$ on a subsequence,
the same argument now has a divergent integral of $r^{-1}$.
Thus $c_{i,n}\to0$ also in the equality case. Uniformly bounded
regular corrections leave the logarithmic terms and the lower
estimate unchanged. The same proof applies to interior
concentration points of the Dirichlet disk.
\end{proof}

The estimates are uniform on compact families of weights
with fixed singular powers. If both $c_i$ are fixed and positive,
Lemma \ref{lem:full-concentration} excludes concentration.

Use both coordinates of each local mass pair. At each prescribed singular point $p_\ell$, choose either no mass or one nonzero pair
\[
\varrho(p_\ell)(x,y),\quad
(x,y)\in\mathcal L(a_\ell,b_\ell).
\]
At ordinary points, allow finitely many nonzero pairs from
$\mathcal L(1,1)$, with repetitions. Their integer coordinates
are in units of $4\pi$ in the interior and $2\pi$ on the boundary.
Write $\si(q)=(\si_1(q),\si_2(q))$ for the mass pair at $q$.
Let $\ga_i(q)$ be the prescribed order at a singular point
and $0$ elsewhere. The pair $\rho\in(0,\infty)^2$ belongs to
$\mathcal R_{*}$ if a nonempty collection satisfies
\be \label{eq:joint-mass-test}
\begin{gathered}
\sum_q\si_i(q)\le\rho_i,\quad i=1,2,\\
\sum_q\si_i(q)=\rho_i
\quad\text{ if }\quad
(A\si(q))_i\ge\varrho(q)(1+\ga_i(q))
\quad\text{for some }q.
\end{gathered}
\ee
Both sums are over the chosen finite collection of points $q$.
With bounded total masses, only finitely many collections
are possible after forgetting the ordinary locations.
Record the pairs at marked points and the multiset of
ordinary pairs on each stratum. The sum of the coordinates
of a nonzero pair is bounded below by a positive constant.

The mass test \eqref{eq:joint-mass-test} now yields
compactness when $(\rho_1,\rho_2)\notin\mathcal R_{*}$.

\begin{prop}\label{prop:joint-compactness}
Assume \eqref{eq:sing-beta-spectrum}. On any compact set
$K\subset(0,\infty)^2\setminus\mathcal R_{*}$, solutions of \eqref{maineq1}
with $(\rho_1,\rho_2)\in K$ satisfy a uniform $C^0(\Si)^2$ estimate.
The estimate holds throughout the Green operator homotopy in
Proposition \ref{prop:beta-continuation}. The set $\mathcal R_{*}$ is
closed in $(0,\infty)^2$ and satisfies
\[
\mathcal R_{*}\subset
(\mathcal R_1\times(0,\infty))
\cup((0,\infty)\times\mathcal R_2).
\]
\end{prop}

\begin{proof}
On each bounded mass rectangle the preceding finite
collections define a finite union of closed sets by
\eqref{eq:joint-mass-test}. Hence $\mathcal R_{*}$
is closed in $(0,\infty)^2$.

By the Pohozaev identity, every nonzero local mass pair
satisfies
\[
(A\si(q))_i>\varrho(q)(1+\ga_i(q))
\]
for at least one component $i$. The corresponding equality
in \eqref{eq:joint-mass-test} then implies
$\rho_i\in\mathcal R_i$, proving the inclusion.

For a blow-up sequence, positivity yields the inequalities
in \eqref{eq:joint-mass-test}. Lemma \ref{lem:full-concentration}
yields equality in each component that meets the threshold.
The lemma also applies throughout the Green operator interpolation,
whose regular part is uniformly bounded. Thus any blow-up sequence
has limiting parameters in $\mathcal R_*$.
\end{proof}

At $\beta=0$, the positive parts of the weights at an interior singular
point are smooth. If $1,a,b$ are linearly independent over
$\mathbb Q$, \cite[Theorem 1.5]{LWYZ2018} shows that the
possible pairs belong to \eqref{eq:initial-mass-pairs}. Thus at
$\beta=0$ the six pairs yield a smaller sufficient exclusion.
The Green operator homotopy in Proposition \ref{prop:beta-continuation}
uses all of $\mathcal L(a,b)$.

The set $\mathcal L(a,b)$ can exclude more parameters than the six
initial pairs. For example, consider a surface with boundary
and one interior singular point, with
\[
a=1+\frac{\sqrt2}{10},\quad
b=1+\frac{\sqrt3}{10}.
\]
The closure rule adds the pair $(1,r)$, where $r$ is the
positive root of
\[
r^2-(1+b)r+1-a=0.
\]
Since $E(1,1+b)<0$ and $E(1,a+b)>0$, we have
\[
r\in(1+b,a+b),\quad a+b<\frac52.
\]
In units of $4\pi$, the six initial pairs yield the
second-coordinate exclusion
\[
\frac12\N_0+\{0,b,a+b\}.
\]
This set omits $r$. The construction of
$\mathcal L(a,b)$ includes $r$ as a second coordinate.

The same orders illustrate a strict difference from actual
blow-up on a closed surface at $\beta=0$. Take one marked
point and choose $(\rho_1,\rho_2)=4\pi(s,r)$ with $s\in(1,a)$.
The candidate $(1,r)$ satisfies \eqref{eq:joint-mass-test}:
$2-r<a$ and $2r-1>b$. However, the smooth classification
\cite[Theorem 1.6]{LWYZ2018} proves compactness, since
\[
s\notin\N_0+\{0,a,a+b\},\quad
r\notin\N_0+\{0,b,a+b\}.
\]
Thus even at $\beta=0$, some pairs in $\mathcal R_{*}$
are locally nonresonant.

The joint test can prove compactness even when one of the
parameters belongs to its projected set $\mathcal R_i$.
For example, take a surface with
boundary and one interior singular point, and let
\[
a=b=\frac15,\quad
(\rho_1,\rho_2)=
\Big(\frac{\pi}{2},\frac{8\pi}{5}\Big).
\]
The ellipse identity implies
\[
\frac{(x+y)^2}{4}
\le x^2+y^2-xy
=\frac{x+y}{5},
\quad x+y\le\frac45.
\]
Thus no positive integer increase is possible, and the
six initial pairs are already closed under the two
reflections. The smallest nonzero local mass is
$4\pi/5$ at the singular point and $2\pi$ at an ordinary
point. Since both parameters are below $2\pi$ and
$\rho_1<4\pi/5$, the only possible nonzero local mass
pair is $(0,4\pi/5)$ at the singular point. For this pair, all the mass of the second component
concentrates, so $\rho_2=4\pi/5$, contrary to
$\rho_2=8\pi/5$.

Therefore, $(\rho_1,\rho_2)\notin\mathcal R_{*}$,
although $\rho_2\in\mathcal R_2$ by the singular pair
$(a,a+b)$. Corollary \ref{cor:degree-local-nonresonance}
then yields degree zero. Indeed, only the terms with
exponents $(0,0)$ and $(0,2b)$ contribute to
\eqref{eq:degree-cumulative}, and their contributions
cancel.

Compactness may fail at a resonant pair when $\beta=0$.
We start with an example on the round hemisphere with no
prescribed singularities. Represent the hemisphere by the
unit disk with metric
\[
g=\frac{4|dz|^2}{(1+|z|^2)^2}.
\]
For $r\in(0,1)$, let
\[
T_r(z)=\frac{z-r}{1-rz},
\quad T_r^*g=e^{v_r}g.
\]
By the curvature formulas and preservation of area,
\[
-\Delta_g v_r=2(e^{v_r}-1),\quad
\pa_{\nu_g}v_r=0,\quad
\int_\Si e^{v_r}\dd v_g=2\pi.
\]
Set
\[
u_1=u_2=v_r-\frac1{|\Si|_g}\int_\Si v_r\dd v_g.
\]
Since $A(1,1)^{\mathsf T}=(1,1)^{\mathsf T}$,
the pair solves \eqref{maineq1} with
$h_1=h_2=1$, $\beta=0$, and
$\rho_1=\rho_2=4\pi$.

As $r\uparrow1$, the oscillation of $v_r$ tends to infinity,
and both densities concentrate at $z=1$. Thus compactness
fails at $(\rho_1,\rho_2)=(4\pi,4\pi)$.

Next consider an example where the same resonant pair has
no solution. On the same hemisphere, take
\[
\beta=0,\quad h_1=h_2=e^{\kappa x_1},
\quad \kappa>0,
\]
where $x_1$ is a horizontal coordinate on the sphere.
Let
\[
Z=\nabla_g x_1,\quad b_Z=\operatorname{div}_g Z=-2x_1.
\]
The field $Z$ is conformal and tangent to the boundary.
Moreover,
\[
-\Delta_g b_Z=2b_Z,\quad
\pa_{\nu_g}b_Z=0.
\]

Let $T_t$ be the flow of $Z$. For a solution
$(u_1,u_2)$, define
\[
u_i(t)=u_i\circ T_t+\ln\operatorname{Jac}_g T_t-\frac1{|\Si|_g}\int_\Si
(u_i\circ T_t+\ln\operatorname{Jac}_g T_t)
\dd v_g,\quad 
Z_i(t)=\int_\Si h_i e^{u_i(t)}\dd v_g.
\]
Conformal invariance of the Dirichlet form and the row sums
of $A^{-1}$ imply
\[
\sum_{i=1}^2\int_\Si
\nabla_g u_i\cdot\nabla_g b_Z\dd v_g
=2\sum_{i=1}^2\int_\Si u_i b_Z\dd v_g.
\]
Differentiating the normalization integrals yields
\[
\frac{\dd}{\dd t}\ln Z_i(t)\Big|_{t=0}
=\frac1{2\pi}\int_\Si u_i b_Z\dd v_g
-\frac1{\rho_i}\int_\Si Z(\ln h_i)f_i\dd v_g.
\]

At a solution, the first variation of the energy is zero.
Since $\rho_i/(2\pi)=2$, the terms involving
$\int_\Si u_i b_Z\dd v_g$ cancel. We obtain
\[
0=\sum_{i=1}^2\int_\Si Z(\ln h_i)f_i\dd v_g
=\kappa\sum_{i=1}^2\int_\Si
(1-x_1^2)f_i\dd v_g>0,
\]
which is impossible. Hence the system has no solution at
$(4\pi,4\pi)$.

The degree at this pair is zero. To obtain solutions at
nearby parameters, take $\rho_1=\rho_2=r\in(0,4\pi)$ and minimize
\[
 \frac12\int_\Si|\nabla_g u|_g^2\dd v_g
 -r\ln\int_\Si e^{\kappa x_1}e^u\dd v_g
 \quad\text{ on }\, \oH(\Si).
\]
The Neumann Moser--Trudinger inequality implies coercivity
for $r\in(0,4\pi)$. The compact embedding into $L^2$ and uniform
integrability of $e^u$ on bounded subsets of $\oH(\Si)$ yield
a minimizer. Since $A(1,1)^{\mathsf T}=(1,1)^{\mathsf T}$,
each minimizer determines a diagonal solution of \eqref{maineq1}.
A bounded subsequence as $r\uparrow4\pi$ would converge to a solution
at $(4\pi,4\pi)$, a contradiction. Thus the pair is locally resonant
although its solution set is empty.

If $\pa\Si=\varnothing$, use the inverse of $-\Delta_g$
on functions with zero average and omit the boundary charts.
Every ordinary local mass is then a multiple of $4\pi$.
The same proof applies, with $4\pi$ in the candidate mass sums.

The kernels $G^g_0$ and $G^g_\beta$ have the same logarithmic
singularity and a uniformly $C^{1,\alpha}$ difference.
Proposition \ref{prop:local-mass} therefore applies throughout their
linear interpolation.

\begin{prop}\label{prop:beta-continuation}
Assume \eqref{eq:sing-beta-spectrum}. For
$(\rho_1,\rho_2)\in(0,\infty)^2\setminus\mathcal R_{*}$, the degree of
\eqref{maineq1} is well defined and satisfies
\be \label{eq:beta-invariance}
d_\beta(\rho_1,\rho_2)=d_0(\rho_1,\rho_2).
\ee
On either axis, the equality holds if the nonzero mass avoids its scalar
critical masses. The scalar degree uses $G^g_\beta$.
\end{prop}

\begin{proof}
The proof will be divided into six steps.
Fix $\beta$ satisfying \eqref{eq:sing-beta-spectrum}.
All constants below may depend on this fixed $\beta$.

\textbf{Step 1.} \textit{Estimate for the difference of the Green functions.}

For $z_0\in\Si$, the resolvent identity reads
\[
G^g_{\beta}(\,\cdot\,,z_0)-G^g_0(\,\cdot\,,z_0)
=-\beta G^g_{\beta}G^g_0(\,\cdot\,,z_0).
\]
The kernel $G^g_0(\,\cdot\,,z_0)$ has a uniform
$L^q$ estimate for any finite $q>1$.
Elliptic regularity for the fixed operator $G^g_\beta$
therefore yields
\[
\sup_{z_0\in\Si}
\|G^g_\beta(\cdot,z_0)-G^g_0(\cdot,z_0)\|_{W^{2,q}(\Si)}
\le C_{\beta,q}.
\]
For $q>2$, Sobolev embedding yields a uniform
$C^{1,\alpha}$ estimate, with $\alpha<1-2/q$.

\textbf{Step 2.} \textit{Construction of the homotopy.}

For $t\in[0,1]$, define
\[
K_t=(1-t)G^g_0+tG^g_{\beta},\quad 
V_{i,t}=h_i\exp\Big(-\sum_{\ell=1}^{\iota}
\varrho(p_\ell)\ga_{i\ell}K_t(\,\cdot\,,p_\ell)\Big),\quad 
f_{i,t}(u)=
\frac{\rho_iV_{i,t}e^{u_i}}
{\int_\Si V_{i,t}e^{u_i}\dd v_g}.
\]
Let
\[
\mathcal X=
\Big\{u\in C^0(\Si)^2:
\int_\Si u_i\dd v_g=0, i=1,2\Big\}.
\]
We consider the equation
\[
u-AK_tf_t(u)=0
\quad\text{ in }\, \mathcal X.
\]
At $t=0$ and $t=1$, this is the fixed-point equation
for $d_0$ and $d_\beta$, resp. The intermediate
operators only define the homotopy; no inverse is needed
for $t\in(0,1)$.

By Step 1, for some fixed $p>1$,
\[
e^{-C}V_i\le V_{i,t}\le e^CV_i,
\quad V_i=V_{i,0},
\]
and $V_{i,t}$ depends continuously on $t$ in $L^p(\Si)$.
Since $u_i$ and the Green functions have zero average,
Jensen's inequality yields
\[
\int_\Si V_{i,t}e^{u_i}\dd v_g
\ge |\Si|_g\exp\Big(
\frac1{|\Si|_g}\int_\Si\ln h_i\dd v_g
\Big)>0.
\]
Thus the denominators have a uniform positive lower
bound.

At a zero of the homotopy,
\[
u=AK_tf_t(u),\quad
\int_\Si f_{i,t}(u)\dd v_g=\rho_i.
\]
The uniform $L^q$ estimates for the Green kernels then
yield uniform $L^q$ estimates for $u_i$ for any finite
$q>1$, as long as the masses remain bounded.

We also have
\[
\|A(K_t-G^g_0)f_t\|_{W^{2,q}(\Si)^2}
=\|t\beta AG^g_\beta G^g_0f_t\|_{W^{2,q}(\Si)^2}
\le C\sum_{i=1}^2\|f_{i,t}\|_{L^1(\Si)}
\le C.
\]
Hence the difference between the two potentials is
uniformly bounded in $C^{1,\alpha}$.

\textbf{Step 3.} \textit{Local mass classification for the homotopy.}

Write
\[
w_t=A(K_t-G^g_0)f_t,\quad
\widetilde u=u-w_t=AG^g_0f_t.
\]
The densities can then be written as
\[
f_{i,t}=c_{i,t}V_{i,t}e^{(w_t)_i}
e^{\widetilde u_i},
\quad
c_{i,t}=
\frac{\rho_i}{\int_\Si V_{i,t}e^{u_i}\dd v_g}.
\]
In an isothermal chart with $g=e^\psi|dz|^2$, apply
Proposition \ref{prop:local-mass} to
$\widetilde u_i+\ln c_{i,t}$. The density in the chart is
$e^\psi f_{i,t}$ and the remaining term is
$-e^\psi|\Si|_g^{-1}\sum_{j=1}^2 a_{ij}\rho_j$.
After dividing out the prescribed powers, the positive
weight $e^\psi V_{i,t}e^{(w_t)_i}$ has uniform upper,
lower, and $C^1$ estimates. The Green representation
bounds oscillation on fixed disk boundaries away from other
concentration points. On a boundary chart
$\widetilde u_i$ has zero weak normal derivative on
the diameter. Proposition \ref{prop:local-mass}
therefore implies $(x,y)\in\mathcal L(a,b)$ in the
interior and boundary mass units, resp.

\textbf{Step 4.} \textit{Exclusion of concentration.}

Lemma \ref{lem:full-concentration} applies to the densities
from Step 3. Every blow-up limit therefore satisfies
\eqref{eq:joint-mass-test}, which is excluded when
$(\rho_1,\rho_2)\notin\mathcal R_*$.

\textbf{Step 5.} \textit{Uniform estimates and degree invariance.}

With concentration excluded, the local estimates for
small masses bound $u_i$ uniformly in $C^0$.
The uniform $L^p$ estimates for $V_{i,t}$ then imply
\[
\|f_{i,t}\|_{L^p(\Si)}\le C,\quad i=1,2.
\]
Elliptic regularity yields
\[
\|u_i\|_{W^{2,p}(\Si)}\le C,\quad i=1,2.
\]
All estimates are uniform for mass parameters in compact
subsets of
$(0,\infty)^2\setminus\mathcal R_{*}$.

The maps $u\mapsto AK_tf_t(u)$ form a continuous compact
family on $\mathcal X$, with all zeros in one ball.
Homotopy invariance proves \eqref{eq:beta-invariance}.

\textbf{Step 6.} \textit{Comparison with the original singular equation.}

We finally compare the two regularizations of the
original equation. Set
\[
S_i=\sum_{\ell=1}^{\iota}\varrho(p_\ell)\ga_{i\ell}
G^g_0(\,\cdot\,,p_\ell),
\quad
S_{i,\beta}=\sum_{\ell=1}^{\iota}\varrho(p_\ell)\ga_{i\ell}
G^g_\beta(\,\cdot\,,p_\ell).
\]
Both have zero average, and
$G^g_0S_i\in W^{2,q}(\Si)$ for any finite $q>1$.

Write $f_\beta(u)=f_{t=1}(u)$ and set
\[
u^0=u+S-S_\beta.
\]
The potential $u^0$ uses
$G^g_0$. Since
\[
V_{i,0}e^{u_i^0}
=h_i e^{-S_i}e^{u_i+S_i-S_{i,\beta}}
=V_{i,\beta}e^{u_i},
\]
we have
\[
f_0(u^0)=f_\beta(u).
\]
The corresponding map is
\be \label{eq:beta-fixed-residual}
(\Id+\beta G^g_0)u^0
-AG^g_0f_0(u^0)-\beta G^g_0S.
\ee
By the resolvent identity,
\[
(\Id+\beta G^g_0)S_\beta=S,
\quad
(\Id+\beta G^g_0)G^g_\beta=G^g_0.
\]
Hence \eqref{eq:beta-fixed-residual} equals
\[
(\Id+\beta G^g_0)
(u-AG^g_\beta f_\beta(u)).
\]

On the eigenspace corresponding to $\lam_j$, the
linear operator $\Id+\beta G^g_0$ has eigenvalue
$(1+\frac{\beta}{\lam_j})$.
The eigenvalue is negative precisely when
$\lam_j<-\beta$. Counting multiplicities, its
Leray--Schauder degree on the two components is
\[
(-1)^{2\#\{j:\lam_j<-\beta\}}=1.
\]
The fixed translation $u\mapsto u^0$ does not change
the degree. Thus the maps defined by
\eqref{eq:beta-fixed-residual} and by $G^g_\beta$ have the same degree.

On the face $\rho_2=0$, we have $f_2=0$.
The triangular change of variables
\[
(u_1,u_2)\mapsto
\Big(u_1,u_2+\frac{u_1}{2}\Big)
\]
applied to both the variables and the values of the map yields
the scalar equation
\[
u_1-2K_tf_{1,t}(u_1)=0
\]
and an identity in the second component. The scalar
mass classification proves compactness for the same
homotopy. Thus the degree identity also holds on this
face. The other face follows by exchanging the two
components.

For the same scalar equation at fixed $\beta$, writing
the map with $G^g_0$ contributes the sign
\[
(-1)^{\#\{j:\lam_j<-\beta\}}.
\]
In the full system, the inactive component contributes
the same sign. Their product is $+1$.
\end{proof}

\subsection{Parameter differences}\label{sec:mass-differences}

By \eqref{eq:beta-invariance}, compute the degree at
$\beta=0$ and write $V_i=V_{i,0}$.

Choose $p>1$ such that $V_i\in L^p(\Si)$. Since
$G^g_0:L^p\to W^{2,p}$ is bounded and
$W^{2,p}(\Si)\Subset C^0(\Si)$, the map
\[
f\mapsto AG^g_0f
\]
is compact from $L^p(\Si)^2$ into the space of continuous
mean-zero pairs. The normalized density map is continuous
from this space into $L^p(\Si)^2$. By the commutativity
property of Leray--Schauder degree \cite{M1993}, we can
therefore compute the degree using the density equation
\[
f_i-\frac{\rho_iV_i e^{(AG^g_0f)_i}}{Z_i(f)},
\quad
Z_i(f)=\int_\Si V_i e^{(AG^g_0f)_i}\dd v_g,
\quad i=1,2.
\]
The denominators are positive for any $f$, even when
the components $f_i$ change sign.

For the cutoff problems, fix an inner set of positive measure
on which the weight is bounded below by a positive constant.
At a zero, $f_i\ge0$. For bounded masses, Jensen's inequality on this set and the Green representation
imply $Z_i(f)\ge c>0$ uniformly.

A degree formula in a small-mass range follows from the
local Pohozaev identity alone. Retain
\eqref{eq:sing-beta-spectrum} and suppose
\[
\rho_i\in
\Big[0,\min_{q\in\Si} \{\varrho(q)(1+\ga_i(q)) \}\Big),
\quad i=1,2,
\]
where $\ga_i(q)=0$ at ordinary points. Then
$d_\beta(\rho_1,\rho_2)=1$.

For masses $t(\rho_1,\rho_2)$ with $t\in[0,1]$, a nonzero
local mass pair at $q$ would have normalized coordinates
$(x,y)\in[0,a)\times[0,b)$, with $a=1+\ga_1(q)$ and
$b=1+\ga_2(q)$. Proposition \ref{prop:local-mass} and
the scalar identity on the axes imply
\[
0=x(x-a)+y(y-b)-xy,
\]
whose right-hand side is negative for a nonzero pair in this
rectangle. Thus the homotopy is compact, with the identity map
at $t=0$. The degree is $1$ and \eqref{maineq0} has a weak solution.

We will also use an estimate when only one mass is small.
For a nonnegative density pair of bounded total mass, the
lower estimate for the Green kernel implies
\[
(AG^g_\beta f)_i(z)
\le C+\frac{2}{\pi}\int_\Si
 \ln_+\frac{D}{d_g(z,w)}\,f_i(w)\dd v_g(w),
\quad D>\operatorname{diam}_g\Si .
\]
If $q\int_\Si f_i\dd v_g<\pi$ with a fixed positive gap,
Jensen's inequality yields a uniform $L^q(\Si)$ estimate
for $e^{(AG^g_\beta f)_i}$. Indeed, the resulting kernel
power is less than two. The same argument works for the
Dirichlet disk Green function, whose logarithmic upper
estimate has a smaller constant. For $q>p/(p-1)$ with
$V_i\in L^p$, H\"older's inequality supplies an $L^r$ estimate
for $V_ie^{(AG^g_\beta f)_i}$ for some $r>1$.

Near an isolated mass value in each coordinate, the mixed
degree difference can be computed with fixed constants.

\begin{lem}\label{lem:sing-differences}
For $i=1,2$, choose an interval $[\rho_i^-,\rho_i^+]$ with
$\rho_i^->0$ and a single candidate mass $\rho_i^*\in(\rho_i^-,\rho_i^+)$.
For sequences of normalized solutions with masses in
$[\rho_1^-,\rho_1^+]\times[\rho_2^-,\rho_2^+]$, assume
$Z_i(f_n)\to\infty$ implies $\rho_{i,n}\to\rho_i^*$ as $n\to\infty$ for
each $i$. For each sufficiently small fixed pair $c_1,c_2>0$, there is an
$R_0$ depending on the pair. For $R>R_0$, the degree of
\be \label{eq:sing-fixed}
f_i-c_iV_i e^{(AG^g_0f)_i},\quad i=1,2,
\ee
on
\[
\Big\{f\in L^p(\Si)^2:
\|f\|_{L^p(\Si)^2}<R,
\int_\Si f_i\dd v_g\in(\rho_i^-,\rho_i^+),
 i=1,2\Big\}
\]
equals
\[
d_0(\rho_1^+,\rho_2^+)
-d_0(\rho_1^+,\rho_2^-)
-d_0(\rho_1^-,\rho_2^+)
+d_0(\rho_1^-,\rho_2^-).
\]
If one mass varies under the same condition and the fixed mass lies off
its projected candidate set, the jump in the varying mass equals the
degree on that interval with a fixed constant in the varying equation
and the other equation still normalized.
This comparison also holds for the scalar equation. On a Dirichlet disk
or its even subspace, use the Dirichlet Green operator and the corresponding
candidate masses.
\end{lem}

\begin{proof}
The proof will be divided into four steps.

\textbf{Step 1.} \textit{Construction of the homotopy.}

For each of the four corners, indexed by
$\var=(\var_1,\var_2)$ with $\var_i\in\{-,+\}$, define
\[
\rho_{i,t}^{\var}(f)
=(1-t)\rho_i^{\var_i}
+t\min\Big\{\rho_i^{\var_i},
\max\{\rho_i^-,c_iZ_i(f)\}\Big\},
\quad t\in[0,1].
\]
Consider the homotopy
\[
f_i-\frac{\rho_{i,t}^{\var}(f)
V_i e^{(AG^g_0f)_i}}{Z_i(f)},
\quad i=1,2.
\]
The density terms are compact on bounded subsets of
$L^p(\Si)^2$. At $t=0$, the four maps correspond to the
four normalized problems at the corners. At any zero,
\[
\int_\Si f_i\dd v_g
=\rho_{i,t}^{\var}(f)
\in[\rho_i^-,\rho_i^+].
\]
In particular, $f_i\ge0$ at every zero.

\textbf{Step 2.} \textit{Uniform estimates for zeros.}

Fix $c_1,c_2>0$. Suppose that a sequence of zeros is
unbounded. By the concentration argument in
Section \ref{sec:2}, after passing to a subsequence,
$Z_i(f_n)\to\infty$ for some $i$. Hence
$c_iZ_i(f_n)>\rho_i^+$ for large $n$, and
\[
\rho_{i,t_n}^{\var}(f_n)
=\rho_i^{\var_i}\in\{\rho_i^-,\rho_i^+\}.
\]
This contradicts the assumed convergence
$\rho_{i,t_n}^{\var}(f_n)\to\rho_i^*$ as $n\to\infty$.
Thus, for fixed positive constants, all zeros of the
four homotopies lie in one bounded set.

The same assumption also yields constants $C_i>0$ such that
\[
Z_i(f)\le C_i
\quad\text{at normalized zeros with}\quad
\rho_i\in\{\rho_i^-,\rho_i^+\},
\]
uniformly in the other parameter. We now choose $c_i>0$
so small that
\[
c_iC_i<\rho_i^-,
\quad i=1,2.
\]
Then choose one ball containing all zeros of the
four homotopies in its interior.

\textbf{Step 3.} \textit{Exclusion of boundary zeros.}

At $t=1$, if $c_iZ_i(f)=\rho_i^-$, the proposed mass for
component $i$ is $\rho_i^-$. If $c_iZ_i(f)\ge\rho_i^+$, the proposed
mass equals the chosen corner coordinate $\rho_i^{\var_i}$.
At any zero with either property, the estimate at the corner mass
yields $c_iZ_i(f)\le c_iC_i<\rho_i^-$, a contradiction.
At a zero of \eqref{eq:sing-fixed} on either mass face,
$\int_\Si f_i\dd v_g=c_iZ_i(f)=\rho_i^\pm$ leads to the same contradiction.

\textbf{Step 4.} \textit{Cancellation of the four corner degrees.}

Split the large norm ball into open cells according
to the signs of $c_iZ_i(f)-\rho_i^-$ for $i=1,2$.
Step 3 excludes zeros on the faces $c_iZ_i(f)=\rho_i^-$.
On any cell with a negative sign, pairing the maps
with the two choices of $\var_i$ produces identical
restrictions and opposite signs in the alternating
sum. Their degrees cancel by additivity. If $c_iZ_i(f)\ge\rho_i^+$, there is no zero.

The remaining terms satisfy
\[
c_iZ_i(f)\in(\rho_i^-,\rho_i^+),
\quad i=1,2.
\]
If $\var_i=-$ for either component, its mass at a zero
equals $\rho_i^-$. The estimate at $\rho_i^-$ then implies $c_iZ_i(f)<\rho_i^-$, which is impossible.
Hence only the corner $(+,+)$ contributes.

On the open set where both $c_iZ_i(f)\in(\rho_i^-,\rho_i^+)$,
the $(+,+)$ map at $t=1$ equals \eqref{eq:sing-fixed}.
Intersect this set with the open mass rectangle in density variables.
The intersection contains all zeros of the remaining corner map
in the cell and all zeros of \eqref{eq:sing-fixed} in the rectangle,
since $\int_\Si f_i\dd v_g=c_iZ_i(f)$ at each of these zeros.
Excision on the intersection yields the four-corner difference.

For the one-coordinate jump, use the two choices of $\var_1$
with the second equation fixed. If $Z_2$ became unbounded, the
second constant $\rho_2/Z_2$ would tend to zero. The second
measure would be a sum of local masses by
Lemma \ref{lem:full-concentration}, contrary to the choice
of $\rho_2$ off its projected candidate set. Thus any unbounded
sequence of zeros must have $Z_1\to\infty$ on a subsequence,
which is excluded by Step 2. The estimates at $\rho_1^\pm$
and the cancellation in the first coordinate then apply.
The scalar case omits the second equation. For the Dirichlet disk and its even subspace, Jensen's
inequality on an inner annulus and the $L^1$ estimate for the
Green potentials bound the normalization integrals away from
zero. The disk estimates in Section \ref{sec:sing-localization}
exclude concentration on the outer boundary.
\end{proof}

For a difference on the first coordinate axis, take
$\rho_2^+\in (0,\min(\mathcal R_2\setminus\{0\}) )$
small enough for the preceding Jensen estimate. At both first
corners, replace the second mass by
\[
 (1-t)\rho_2^++t\min\{\rho_2^+,c_2Z_2(f)\},\quad t\in[0,1] .
\]
Use the first-coordinate comparison simultaneously. Every zero
has second mass in $[0,\rho_2^+]$, so the small-mass estimate bounds
$Z_2$ uniformly for bounded first masses. If $Z_1$ tended to infinity
at zeros, then the first mass would equal the chosen corner for large
indices. Full concentration would then imply that the chosen first
mass belongs to $\mathcal R_1$. The resulting norm estimate is uniform
for each fixed choice of positive $c_i$. The same concentration argument bounds
$Z_1$ on either first mass face, uniformly in the second mass.
Choose $c_1$ and $c_2$ sufficiently small for the first-coordinate
excision and for $c_2Z_2(f)<\rho_2^+$ at all zeros.
At $t=1$, cancellation in the first coordinate yields the degree
of \eqref{eq:sing-fixed} on the chosen interval for the first mass
with $\int_\Si f_2\dd v_g<\rho_2^+$. Use any strictly negative lower
limit on the second mass to include the face $\int_\Si f_2\dd v_g=0$.
At $t=0$ the two normalized corner degrees are the axis degrees:
for each first corner, vary the second mass in $[0,\rho_2^+]$.
The estimate for $Z_2$ and the exclusion of the first corner from
$\mathcal R_1$ imply compactness up to zero second mass. Exchange the
components for the second axis. For two small masses, the degree is $1$,
so the coefficient at $(0,0)$ is $1$.

\subsection{Integral identities}

Let $Z$ be a smooth vector field tangent to $\pa\Si$ and
vanishing at every prescribed singular point. Write
$Z\ln V_i=Z\cdot\nabla_g\ln V_i$, and let $Z_z$ and $Z_w$
denote differentiation in the first and second kernel variables.
For $u=AG^g_0f$ and $f_i=c_iV_i e^{u_i}$, symmetry of $A$
and $G^g_0$, together with integration by parts, yields
\be \label{eq:sing-stress}
\sum_{i=1}^2\int_\Si(\operatorname{div}_gZ+Z\ln V_i)f_i\dd v_g
=-\frac12\sum_{i,j=1}^2a_{ij}\iint_{\Si\times\Si}
(Z_z+Z_w)G^g_0(z,w)f_i(z)f_j(w)\dd v_g(z)\dd v_g(w).
\ee

We also need this identity when the density contains a
cutoff. Let $K$ be one of the symmetric Green or local
logarithmic kernels below, with smooth cutoffs and regular
parts with bounded first derivatives. Consider
\[
f_i=c_i bV_i e^{M\varphi+(AKf)_i},
\quad c_i\ge0,\quad b\ge0,
\]
where $b$ and $\varphi$ are smooth and $b$ may vanish.
Away from the singular
points, for $z\in\Si\setminus\cQ$ and $i=1,2$ differentiation yields
\[
\begin{aligned}
Zf_i(z)
={}& f_i(z)\Big(
Z\ln V_i(z)+MZ\varphi(z)
+\sum_{j=1}^2 a_{ij}\int_\Si Z_zK(z,w)f_j(w)\dd v_g(w)
\Big)\\
&+c_i(Zb)(z)V_i(z)e^{M\varphi(z)+(AKf)_i(z)}.
\end{aligned}
\]
Integrating over $\Si$ and using
\[
\int_\Si Zf_i\dd v_g
=-\int_\Si(\operatorname{div}_gZ)f_i\dd v_g,
\]
we obtain an integral identity. Exchanging $(i,z)$ and
$(j,w)$ in the double integral and using the symmetry of
$A$ and $K$, we get
\begin{align}
&\,\sum_{i=1}^2\int_\Si
(\operatorname{div}_gZ+Z\ln V_i+MZ\varphi)f_i\dd v_g
\nonumber\\
=&\,-\frac12\sum_{i,j=1}^2a_{ij}\iint_{\Si\times\Si}
(Z_z+Z_w)K(z,w)f_i(z)f_j(w)\dd v_g(z)\dd v_g(w)
\nonumber\\
&\,-\sum_{i=1}^2 c_i\int_\Si(Zb)V_i
e^{M\varphi+(AKf)_i}\dd v_g.
\label{eq:sing-cutoff-stress}
\end{align}
Taking $b=1$, $M=0$ and $K=G^g_0$ yields
\eqref{eq:sing-stress}.

At a fixed solution, $f_i\in L^p$ for some $p>1$,
and the potentials are continuous. We first remove small
disks around the singular points and integrate by parts
on the remaining domain. Near $p_\ell$, $Z=O(r)$ as the local radius
$r\downarrow0$. The boundary term on the disk of radius $r$ is
\[
O(r^{2+2\ga_{i\ell}})\to0
\quad\text{ as }\, r\downarrow0,
\]
because $\ga_{i\ell}>-1$. Thus the terms at the singular
points vanish. After even reflection, the two boundary
terms on the diameter also cancel.

For the direct logarithm, we have
\[
|(Z_z+Z_w)\ln|z-w||
=\Big|\frac{(Z(z)-Z(w))\cdot(z-w)}{|z-w|^2}\Big|
\le\operatorname{Lip}(Z).
\]
The reflected logarithm satisfies the same estimate,
by extending the tangential component of $Z$ evenly and
the normal component oddly. By tangency the extension is Lipschitz. Also, $Z\ln V_i$ is
bounded because $Z$ vanishes at every prescribed singular
point. The terms before symmetrization are also absolutely
integrable. Near a singular point, use coordinates centered
at it, so $|Z(z)|\le C|z|$. In $|z-w|\ge |z|/2$ the
kernel derivative multiplied by $Z(z)$ is bounded. In
$|z-w|<|z|/2$ we have $|w|\asymp |z|$ and
\[
\int_{|w-z|<|z|/2}\frac{|z|}{|z-w|}\dd w\le C|z|^2.
\]
The resulting one-variable radial integral has power
$2\ga_{i\ell}+2\ga_{j\ell}+3>-1$ at zero. The reflected
term reduces to the same estimate by reflection. For the
Dirichlet image term, $|1-z\bar w|\ge |z-w|$ on the disk,
and the image singularity is on the outer boundary, where
the densities at a fixed solution are bounded. These
estimates justify the exchange of variables and the
truncation in \eqref{eq:sing-cutoff-stress}.

Taking $K=G^g_0$, $b=1$, and $M=0$ yields
\eqref{eq:sing-stress}. If $Z$ is not tangent to
$\pa\Si$, integration by parts adds the boundary term
\[
\int_{\pa\Si}\sum_{i=1}^2 f_i\,Z\cdot\nu_g\dd s_g,
\]
where $\dd s_g$ is arclength. We must include this term
when applying the identity on the artificial boundaries
below.

Consider a half-disk with zero Dirichlet values on the arc
and homogeneous Neumann conditions on the diameter.
The singular powers are centered at the midpoint of the diameter.
Even reflection reduces the equation to a Dirichlet problem on the full unit disk
$D$, and doubles each mass.

For $\tau\in[0,1]$, define
\[
K_\tau(z,w)
=\frac{-\ln|z-w|+\tau\ln|1-z\bar w|}{2\pi}.
\]
Here $K_0$ is the logarithmic kernel, while $K_1$ is the
Dirichlet Green function. Consider the densities
\[
f_i=c_i b(z)|z|^{2(\mu_i-1)}
\exp\Big(-\frac{M|z|^2}{2}+(AK_\tau f)_i\Big),
\quad \mu_i>0,\quad M\ge0,
\]
for $i=1,2$, where $b$ is either $1$ or a smooth radial nonincreasing
cutoff.

We apply \eqref{eq:sing-cutoff-stress} with
$Z=-z$ and $\varphi=-\frac{|z|^2}{2}$. Then
\[
\operatorname{div}Z+Z\ln|z|^{2(\mu_i-1)}=-2\mu_i,
\quad
MZ\varphi=M|z|^2,
\quad
Zb=-rb'(r)\ge0.
\]
On $\pa D$, we have $Z\cdot\nu=-1$.
Thus the boundary contribution is
$-\int_{\pa D}(f_1+f_2)\dd s\le0$.

The kernel derivatives are
\[
(Z_z+Z_w)\frac{-\ln|z-w|}{2\pi}
=\frac1{2\pi},\quad 
(Z_z+Z_w)\frac{\tau\ln|1-z\bar w|}{2\pi}
=\frac\tau\pi\operatorname{Re}
\frac{z\bar w}{1-z\bar w}=\frac\tau\pi\sum_{n\ge1}
\operatorname{Re}((z\bar w)^n).
\]
Set
\[
m_i=\int_D f_i\dd z,\quad
v_{i,n}=\int_D z^n f_i(z)\dd z,
\]
for $i=1,2$ and $n\in\N$ in the definition of $v_{i,n}$.
Write
\[
m=(m_1,m_2)^{\mathsf T},
\quad
v_n=(v_{1,n},v_{2,n})^{\mathsf T}.
\]
Substituting the kernel derivatives into
\eqref{eq:sing-cutoff-stress}, and moving the cutoff and
boundary terms to the left, we obtain
\[
M\int_D|z|^2(f_1+f_2)\dd z
+\frac{m^{\mathsf T}Am}{4\pi}
+\frac\tau{2\pi}\sum_{n\ge1}v_n^*Av_n
\le2\sum_{i=1}^2\mu_i m_i.
\]
Here $v_n^*$ denotes the conjugate transpose of $v_n$.
Since $A$ is positive definite, the direct kernel term
is nonnegative. Dropping this term yields
\be \label{eq:sing-kernel-boundary-estimate}
M\int_D|z|^2(f_1+f_2)\dd z
+\frac\tau{2\pi}\sum_{n\ge1}v_n^*Av_n
\le2\sum_{i=1}^2\mu_i\int_D f_i\dd z.
\ee

To justify the series expansion, first replace each
$(z\bar w)^n$ by $q^n(z\bar w)^n$, with $q\in(0,1)$.
Then let $q\uparrow1$. At a fixed solution, the densities
are bounded near $\pa D$, and $|1-z\bar w|^{-1}$ is
integrable on $D\times D$. Indeed, for $z,w\in D$ and
$q\in[0,1]$ one has
$|1-z\bar w|\le2|1-qz\bar w|$ and
$|1-z\bar w|\ge|z-w|$. The image denominator stays
away from zero if either variable is in a smaller disk
about the origin. These bounds justify dominated convergence
for the regularized kernel.

At $\tau=1$, positive definiteness of $A$ implies
\[
v_n^*Av_n\ge |v_{1,n}|^2+|v_{2,n}|^2.
\]
Thus $\sum_{n\ge1}|v_{i,n}|^2$ is uniformly bounded for
$i=1,2$. To obtain the estimate for a weak limit of the densities,
first pass to the weak limit with the number of terms fixed.
Then let the number of terms tend to infinity.

For any finite positive measure $\si$ on $\overline D$
and $q\in(0,1)$, we have
\[
\si(\overline D)^2
+2\sum_{n\ge1}q^n
\Big|\int_{\overline D}z^n\dd\si(z)\Big|^2
=
\iint_{\overline D\times\overline D}
\frac{1-q^2|z\bar w|^2}{|1-qz\bar w|^2}
\dd\si(z)\dd\si(w).
\]
The kernel on the right is nonnegative. If $\si$ has
an atom of mass $\si(\{p\})>0$ at some $p\in\pa D$,
the right-hand side is at least
\[
\si(\{p\})^2\frac{1+q}{1-q}\to \infty
\quad\text{ as }\, q\uparrow1.
\]
The divergence contradicts the bound on the sum of squares.
Hence no boundary concentration occurs at $\tau=1$.
At each fixed $M$, the same estimate allows a smooth
positive multiplier with bounded logarithmic derivative
in the direction $-z$.

Next, for $\delta\in(0,1)$, estimate
\eqref{eq:sing-kernel-boundary-estimate} implies
\[
\sum_{i=1}^2\int_{D\setminus B_\delta}f_i\dd z
\le
\frac{2\max_{i\in\{1,2\}}\mu_i}{M\delta^2}\sum_{i=1}^2 m_i,
\quad M>0.
\]
The estimate is uniform for $\tau\in[0,1]$.
At fixed $\delta$ and with the total masses bounded, the right side
tends to zero as $M\to\infty$. Choose $M$ so that the mass in
$D\setminus B_\delta$ is smaller than the threshold in the local logarithmic
estimate of Section \ref{sec:2}. Thus concentration
can occur only inside the central disk. At $\tau=1$, the
sum of squares estimate from \eqref{eq:sing-kernel-boundary-estimate}
also rules out concentration on the boundary of the truncated disk,
even as $M$ decreases.

The Dirichlet Pohozaev identity constrains the total masses. Set
\[
D_R^+=\{z\in\R^2:|z|<R,\ z_2>0\},
\quad
\Ga_R=\{z\in\R^2:|z|=R,\ z_2>0\}.
\]
Consider
\[
-\Delta u=Af,\quad
f_i=c_i|z|^{2(\mu_i-1)}
e^{-\frac{M|z|^2}{2}+u_i},
\]
with $u_i=0$ on $\Ga_R$ and
$\pa_\nu u_i=0$ on the diameter. Testing the equation
with $A^{-1}(z\cdot\nabla u)$ and integrating by parts
yields
\[
-\frac R2\int_{\Ga_R}
(\pa_\nu u)^{\mathsf T}A^{-1}\pa_\nu u\dd s
=\sum_{i=1}^2\int_{D_R^+}f_i\,z\cdot\nabla u_i\dd z
=R\int_{\Ga_R}(f_1+f_2)\dd s-\sum_{i=1}^2\int_{D_R^+}
(2\mu_i-M|z|^2)f_i\dd z.
\]
The diameter contributes no boundary term. Even reflection
justifies the calculation at both ends of the diameter.

At the singular point, finite energy yields a
sequence $\var_k\downarrow0$ such that
\[
\var_k\int_{\pa B_{\var_k}\cap D_R^+}
|\nabla u|^2\dd s\to 0
\quad\text{ as }\, k\to\infty.
\]
Since $\mu_i>0$, the density term on the small arc satisfies
\[
\var_k\int_{\pa B_{\var_k}\cap D_R^+}f_i\dd s
=O(\var_k^{2\mu_i})\to0
\quad\text{as }k\to\infty.
\]
Thus all terms at the singular point vanish for this
sequence.

Let
\[
m_i=\int_{D_R^+}f_i\dd z,\quad
m=(m_1,m_2)^{\mathsf T}.
\]
Integration of the equation with the boundary conditions yields
\[
-\int_{\Ga_R}\pa_\nu u\dd s=Am,
\quad |\Ga_R|=\pi R.
\]
By the Cauchy--Schwarz inequality,
\[
\frac{m^{\mathsf T}Am}{2\pi}
\le\frac R2\int_{\Ga_R}
(\pa_\nu u)^{\mathsf T}A^{-1}\pa_\nu u\dd s<2\sum_{i=1}^2\mu_i m_i.
\]
The last inequality is strict because $M\ge0$ and
the boundary integral of $f_1+f_2$ is positive
for any nonzero solution.

Writing
\[
m=2\pi(s,t)^{\mathsf T},
\quad
(\mu_1,\mu_2)=(a,b),
\]
we obtain
\be \label{eq:sing-half-virial}
E(s,t)=s^2+t^2-st-as-bt<0.
\ee
The same calculation applies when only one component
is nonzero, and implies the corresponding inequality
on either coordinate axis.

\section{Localization on the surface}\label{sec:sing-localization}

\subsection{Local problems in disjoint charts}

Assume first that $\pa\Si\ne\varnothing$. Choose collar
coordinates $(x,y)$ near the boundary, where $y$ increases
toward the interior. Use isothermal charts near the singular
and critical points. Let $\psi$ be a Morse function on
$\pa\Si$ with a local maximum at each boundary singular
point. Extend $-y+\psi(x)$ from a smaller collar to a
Morse function $\varphi$ on $\Si$. Near each interior
singular point, choose
\[
\varphi=\text{constant}+\frac{|z|^2}{2}.
\]
Perturb away from these neighborhoods to obtain a Morse
function with outward gradient on $\pa\Si$.

If $\pa\Si=\varnothing$, simply choose a Morse function
with the prescribed interior minima.

Fix $M>0$ and define
\[
V_{i,t}=V_i e^{tM\varphi},\quad t\in[0,1].
\]
By the compactness result in Section \ref{sec:2},
this homotopy has no blow-up when
\eqref{eq:sing-nonresonance} holds. Hence the degree
does not change from $t=0$ to $t=1$.

We choose the vector field in Lemma \ref{lem:jams-buffered-product}
from $\varphi$. In the interior, take $Z=\nabla_g\varphi$.
Near the boundary, where $\varphi=-y+\psi(x)$, take
\[
Z=\psi'(x)\pa_x-y\pa_y,
\quad Z\varphi=|\psi'(x)|^2+y.
\]
A nonnegative partition of unity combines these local
fields and preserves $Z\varphi\ge0$. The resulting field
is tangent to $\pa\Si$ and vanishes at every prescribed
singular point. Away from fixed neighborhoods of the
critical points, compactness implies
\[
Z\varphi\ge\kappa>0.
\]
Thus $Z$ satisfies \eqref{eq:product-field}.

We first fix $M$ large and then let the constants $c_i$ tend
to zero. Lemma \ref{lem:jams-buffered-product} bounds the mass
away from the critical points throughout the kernel deformation.

In a smaller boundary chart, write the Green kernel as
\[
G^g_0(z,w)
=-\frac1{2\pi}\big(\ln|z-w|+\ln|z-\bar w|\big)
+R(z,w).
\]
To estimate $R$, multiply both logarithms by an even
cutoff that equals one on the smaller chart. The derivatives
of the cutoff are supported away from both singularities.
Hence the resulting equation and boundary errors have
bounded derivatives in $z$ and $w$. The average of the
cutoff parametrix and its first derivative in the pole
variable are also bounded, since the logarithm and its
gradient are locally integrable. Elliptic estimates then
bound $R$, $\nabla_zR$ and $\nabla_wR$ uniformly.
The same estimates apply to higher derivatives in $z$.

Reflection does not increase the Lipschitz norm of a
tangent vector field. Thus the reflected logarithm satisfies
the same estimate for $(Z_z+Z_w)G^g_0$ as the direct
logarithm. In an interior chart, only the direct logarithm
is needed.

We use two cutoffs in each chart. The cutoff $\chi_j$
selects the local mass through $\int_\Si\chi_jf_i\dd v_g$,
while $\zeta_j$ localizes the kernel and the density.
Choose $\zeta_j=1$ near $\operatorname{supp}\chi_j$.
Then the logarithmic kernel is unchanged near every point
where the localized mass can concentrate. Before ruling out
concentration on $\operatorname{supp}\nabla\zeta_j$, we
first estimate the density there. In boundary charts, both
cutoffs are chosen to be even across the diameter.

The following lemma justifies the product of the local degrees.

\begin{lem}\label{lem:jams-buffered-product}
Take pairwise disjoint disk or half-disk charts $\Om_j$ with
$U_j\Subset\Om_j$, $j=1,\ldots,J$, and all prescribed singular points
in $\bigcup_{j=1}^J U_j$. Choose smooth cutoffs with pairwise disjoint
supports of the $\zeta_j$ and
\[
\chi_j(z),\zeta_j(z)\in[0,1],\quad
\chi_j=1\ \text{ on }\, U_j,\quad
\zeta_j=1\ \text{near }\operatorname{supp}\chi_j.
\]
Both cutoffs are even across the diameter in boundary charts. Let $Z$ be a
smooth field tangent to $\pa\Si$, vanishing at the prescribed singular
points, with
\be \label{eq:product-field}
Z\varphi\ge0\quad\text{ on }\, \Si,\quad
Z\varphi\ge\kappa>0
\quad\text{ on }\, \Si\setminus\bigcup_{j=1}^JU_j.
\ee
Assume uniform bounds on the total masses and a positive lower bound on
the distances between distinct $\operatorname{supp}\zeta_j$ and between
$\operatorname{supp}\chi_j$ and $\operatorname{supp}\nabla\zeta_j$. Assume
uniform ellipticity and uniform $C^2$ estimates for the metric, charts
and cutoffs. The orders lie in a compact subset of $(-1,\infty)$. The
positive parts of $V_i$ have uniform positive lower and upper bounds and
uniform $C^1$ estimates. Assume uniform $C^1$ estimates for $Z$ and the
regular kernel parts, and uniform $C^2$ estimates for $\varphi$. All bounds
and $\kappa$ are independent of $M$, $\tau$ and $c_i$.
Take finitely many open rectangles for the total and chart masses, with
faces away from the candidate mass sums in each region. For large $M$
and then small $c_1,c_2>0$, the kernel homotopy below is admissible.
At $\tau=1$, the degree is the sum of products of local degrees over
compatible choices of chart masses. The formula holds uniformly for
compact families with these bounds and uniform positive distances from the
rectangle faces to the candidate mass sums.
\end{lem}

\begin{proof}
The proof will be divided into three steps.
Let $Q_0\subset\R^2$ be the prescribed rectangle for
the total masses, and let $Q_j\subset\R^2$ be the rectangle
for the two masses in the $j$th chart, in their physical units.
For $z,w\in\Om_j$, in the coordinates of that chart set
\[
 L_j(z,w)=
\left\{\begin{aligned}
 &-\dfrac{\ln|z-w|}{2\pi}&&\text{in an interior chart},\\
 &-\dfrac{\ln|z-w|+\ln|z-\bar w|}{2\pi}
     &&\text{in a boundary chart}.
 \end{aligned}\right.
\]

\textbf{(i) Admissibility of the kernel homotopy.}

For $\tau\in[0,1]$, define
\[
\begin{aligned}
K_\tau(z,w)
&=(1-\tau)G^g_0(z,w)
+\tau\sum_{j=1}^J\zeta_j(z)\zeta_j(w)L_j(z,w),\\
\zeta_\tau(z)
&=1-\tau+\tau\sum_{j=1}^J\zeta_j(z),\\
f_i
&=c_i\zeta_\tau V_i
e^{M\varphi+(AK_\tau f)_i},\quad i=1,2.
\end{aligned}
\]
Each term with $L_j$ is extended by zero when either variable
is beyond $\Om_j$. For $z\in\Si$ and $i=1,2$, the operator is
\[
(AK_\tau f)_i(z)=\sum_{k=1}^2a_{ik}
\int_\Si K_\tau(z,w)f_k(w)\dd v_g(w).
\]
Define the map by
\[
\mathcal F_{\tau,i}(f)
=f_i-c_i\zeta_\tau V_i
e^{M\varphi+(AK_\tau f)_i},\quad i=1,2.
\]
Choose $1<p<p_0$ so that both $V_i$ belong to $L^{p_0}(\Si)$.
For compact families the same $p_0$ works by the lower limit on the orders.
The Green operators and the localized logarithmic
operators are compact from $L^p$ into $C^0$.
Hence $\mathcal F_\tau$ is a continuous compact
perturbation of the identity on $L^p(\Si)^2$.

We first add the constraint
\be \label{eq:product-closed-mass}
\int_\Si\Big(1-\sum_{j=1}^J\chi_j\Big)f_i\dd v_g
\le\delta,\quad
\delta\in\Big(0,\frac{\pi}{4}\Big),\quad i=1,2.
\ee
At any zero, $f_i\ge0$. Moreover,
$\sum_{j=1}^J\chi_j\le1$ by disjointness of the supports of $\zeta_j$.

We begin with the regions where the cutoffs vary.
Since $\zeta_j=1$ near $\operatorname{supp}\chi_j$,
all $\chi_k$ vanish near
$\operatorname{supp}\nabla\zeta_j$.
Choose nested neighborhoods $U'\Subset U$ of this set.
Then
\[
m_i:=\int_U f_i\dd v_g\le\delta,\quad i=1,2.
\]
The kernels $K_\tau$ are uniformly bounded below. Thus the
off-diagonal term in $(AK_\tau f)_i$ is bounded above
by a constant depending only on the total mass bound $B$.

The diagonal logarithmic term satisfies
\[
(AK_\tau f)_i(z)
\le C_B+\frac2\pi\int_U
\ln_+\frac{C_0}{|z-w|}f_i(w)\dd v_g(w),
\quad z\in U',\quad i=1,2,
\]
where $C_0$ is larger than the chart diameters.
The largest logarithmic constant is attained in boundary charts, $2/\pi$.

For $m_i>0$, Jensen's inequality yields
\[
e^{q(AK_\tau f)_i(z)}
\le\frac{C}{m_i}\int_U
\Big(\frac{C_0}{|z-w|}\Big)^{2qm_i/\pi}
f_i(w)\dd v_g(w).
\]
Choose
\[
q\in\Big(2,\frac{\pi}{2\delta}\Big).
\]
Since $m_i\le\delta$, the power of $|z-w|^{-1}$
is less than two. Integrating in $z$ proves
a uniform estimate. The case $m_i=0$ is immediate.

The same argument applies near
$\{\sum_{j=1}^J\chi_j=0\}$. Indeed, we may choose $U$ inside
$\{\sum_{j=1}^J\chi_j<1/2\}$, where $m_i\le2\delta$.
Consequently, for any fixed $M$,
\be \label{eq:product-cutoff-estimate}
\big\|c_iV_i e^{M\varphi+(AK_\tau f)_i}
\big\|_{L^q(\operatorname{supp}\nabla\zeta_j)}
\le C_Mc_i,\quad i=1,2,\quad j=1,\ldots,J.
\ee
The same estimate holds near
$\{\sum_{j=1}^J\chi_j=0\}$.

We next apply \eqref{eq:sing-cutoff-stress} with
$K=K_\tau$ and $b=\zeta_\tau$.
The term involving $Z\zeta_\tau$ is $O_M(c_1+c_2)$
by \eqref{eq:product-cutoff-estimate}.

For the kernel term, we use
\begin{align*}
&\,(Z_z+Z_w)(\zeta_j(z)\zeta_j(w)L_j(z,w))\\
=&\,\zeta_j(z)\zeta_j(w)(Z_z+Z_w)L_j(z,w)
+(Z\zeta_j)(z)\zeta_j(w)L_j(z,w)
+\zeta_j(z)(Z\zeta_j)(w)L_j(z,w).
\end{align*}
The last two terms contain a density on
$\operatorname{supp}\nabla\zeta_j$.
For $q'=q/(q-1)$, Minkowski's inequality on $\Om_j$ yields
\[
\|L_j(\zeta_jf_i)\|_{L^{q'}(\Om_j;\dd v_g)}\le CB,\quad
i=1,2,\quad j=1,\ldots,J,
\]
where
$L_j(\zeta_jf_i)(z)=\int_{\Om_j}L_j(z,w)\zeta_j(w)f_i(w)\dd v_g(w)$.
Thus H\"older's inequality and
\eqref{eq:product-cutoff-estimate} bound these terms by
\[
C_MB(c_1+c_2).
\]

The remaining simultaneous derivatives are uniformly
bounded. In fact,
\[
\Big|(Z_z+Z_w)\ln|z-w|\Big|
=\Big|\frac{(Z(z)-Z(w))\cdot(z-w)}
{|z-w|^2}\Big|
\le\operatorname{Lip}(Z).
\]
The reflected logarithm satisfies the same estimate
using the same reflection of $Z$. The regular kernel parts
have uniformly bounded first derivatives.

Finally, $Z\ln V_i$ is uniformly bounded. Near a
prescribed singular point $p_\ell$, this follows from
$Z(p_\ell)=0$ and the $C^1$ estimate for $Z$.
The integral identity therefore yields
\be \label{eq:product-uniform-confinement}
M\int_\Si(Z\varphi)(f_1+f_2)\dd v_g
\le C+o(1).
\ee
Here $C$ depends only on the uniform bounds in the
lemma, and is independent of $M$, $\tau$ and the
constants $c_i$. At fixed $M$ and with the cutoffs fixed, the error
tends to zero as $(c_1,c_2)\to(0,0)$, uniformly in $\tau\in[0,1]$.

We first verify the local estimates used for compactness of the
cutoff equations. Fix $M$ and let the $c_i$ be bounded. Pass to weak
limits of both positive measures in the compact surface with boundary.
At a point where both limiting measures have zero point mass, take
nested balls in a chart so that the mass of each density in the larger
ball is as small as needed for all large $n$. Use a continuity radius
for both limiting measures. On the smaller ball, the part of the kernel
integral from the complement of the larger ball is bounded above, and
the term containing the other density is bounded above by the uniform
lower estimate for $K_\tau$. Apply Jensen's inequality as in
\eqref{eq:product-cutoff-estimate} to bound $e^{(AK_\tau f)_i}$
locally in $L^q$, where $1/p=1/p_0+1/q$. H\"older's inequality
then bounds $f_i$ locally in $L^p$. The logarithmic kernel and
this local $L^p$ estimate bound the potentials in absolute value on a
still smaller ball, since the logarithmic singularities have uniform
$L^{p/(p-1)}$ estimates in the integration variable. The argument also
works at boundary points with the reflected kernel.

Only finitely many atoms can exceed any fixed positive mass threshold.
At an atom below the threshold for the preceding estimate, the same
argument applies with a small continuity radius and excludes any point
mass. Thus the limiting measures have at most finitely many atoms.
For fixed $c_1,c_2>0$, an unbounded sequence of zeros must have an atom
in at least one component, since finitely many local estimates would
otherwise bound both $L^p$ norms.

If the point lies near $\{\sum_{j=1}^J\chi_j=0\}$, the
$L^q$ estimate above excludes concentration.
Any remaining concentration point lies where some $\zeta_j=1$.
On a smaller isothermal chart with $g=e^\psi|dz|^2$,
$-\Delta(AK_\tau f)_i$ equals $\sum_{k=1}^2 a_{ik}e^\psi f_k$
plus the bounded mean term from $(1-\tau)G^g_0$.
The delta term evaluates the kernel cutoff on the
diagonal, where the cutoff is one. In a boundary chart
the reflected logarithm has zero weak normal
derivative. After dividing out the prescribed powers,
$e^\psi V_i e^{M\varphi}$ is bounded above and below by
positive constants and is uniformly Lipschitz at fixed $M$.
Adding $\ln c_i$ and using the oscillation estimate on disk boundaries away from concentration verifies the
hypotheses of Proposition \ref{prop:local-mass}.

For any nonzero local mass pair $(x,y)$,
\[
x(2x-y-a)+y(2y-x-b)=ax+by>0.
\]
Thus at least one component satisfies
\[
2x-y>a\quad\text{or}\quad 2y-x>b.
\]
The logarithmic integrability argument of
Section \ref{sec:2} then rules out concentration,
because the corresponding constant is fixed and positive.
For fixed positive constants, the zeros stay in a bounded set
uniformly in $\tau$.

Let $m_*>0$ be a uniform lower bound for the sum of
the two coordinates of every nonzero physical local
mass pair. Indeed, at every nonzero pair on the ellipse,
\[
\min\{a,b\}(x+y)\le x^2+y^2-xy\le(x+y)^2 .
\]
The orders stay in a compact subset of $(-1,\infty)$,
and the physical mass units are $4\pi$ and $2\pi$.

Choose $M$ so large that
\[
M\kappa m_*>C+1,\quad C/(M\kappa)<\delta,
\]
where $C$ may be increased for the estimate at $\tau=0$ below.
Fix $M$ and take any sequence $(c_{1,n},c_{2,n})\to(0,0)$ as
$n\to\infty$. Let $f_{i,n}$ be the corresponding densities at zeros
with $\tau_n\in[0,1]$. The local potential estimates bound the potentials
uniformly on compact sets away from concentration points. Hence the
densities tend to zero in local $L^1$ there. Each limiting measure is
a finite sum of point masses.

If a limiting point mass lay in the complement of
$\bigcup_{j=1}^JU_j$, then $Z\varphi\ge\kappa$ there.
By \eqref{eq:product-uniform-confinement},
\[
M\kappa m_*
\le
\liminf_{n\to\infty}
M\int_\Si(Z\varphi)(f_{1,n}+f_{2,n})\dd v_g
\le C,
\]
a contradiction.

Hence every limiting point mass lies in some $U_j$ with
$\chi_j=1$, so
\[
\int_\Si\Big(1-\sum_{j=1}^J\chi_j\Big)f_i\dd v_g
\to 0
\quad\text{ as }\, (c_1,c_2)\to(0,0)\text{ at fixed }M.
\]
The convergence is uniform in $\tau\in[0,1]$. Thus no zero lies on the
boundary of \eqref{eq:product-closed-mass} for sufficiently small
constants $c_i$.

The total masses and the local masses
$\int_\Si\chi_jf_i\dd v_g$ converge to sums of
the corresponding local mass values. By the assumption
on the mass rectangles, no zero lies on a mass face.

At $\tau=0$, use \eqref{eq:sing-cutoff-stress} with
$K=G^g_0$ and $b=1$. This proves the estimate without
assuming \eqref{eq:product-closed-mass}. Since
$1-\sum_{j=1}^J\chi_j$ vanishes on $\bigcup_{j=1}^JU_j$ and is at most
$1$, the left side of \eqref{eq:product-closed-mass} is at
most $C/(M\kappa)<\delta$. The added condition removes no zero
of the original map. For each fixed choice of positive
$c_i$, choose a ball containing all zeros for $\tau\in[0,1]$.
For each fixed choice of positive $c_1,c_2$, let $\mathcal D$
be this open ball in $L^p(\Si)^2$ with the strict version of
\eqref{eq:product-closed-mass} and the restrictions
\[
\Big(\int_\Si f_i\dd v_g\Big)_{i=1}^2\in Q_0,\quad
\Big(\int_\Si\chi_j f_i\dd v_g\Big)_{i=1}^2\in Q_j,
\quad j=1,\ldots,J.
\]
The homotopy is admissible on $\mathcal D$.

\textbf{(ii) Degree at $\tau=1$.}

At $\tau=1$,
\[
	K_1(z,w)=\sum_{j=1}^J\zeta_j(z)\zeta_j(w)L_j(z,w).
\]
Since the supports of the $\zeta_j$ are disjoint,
the equation in the $j$th chart depends only on
the density in that chart. In the complement of the
charts, the map is the identity.

For clarity, let $\mathscr S_j$ denote the finite set
of possible limiting mass pairs in the $j$th chart,
under the fixed total mass bound. For
$\nu_j\in\mathscr S_j$, denote by $d_j(\nu_j)$
the degree of the $j$th local equation on a small
domain containing the zeros with local mass near
$\nu_j$.

Each $\mathscr S_j$ is finite. Proposition \ref{prop:local-mass}
has finite lists at the prescribed points and at ordinary
interior and boundary points. Since each nonzero local pair
has coordinate sum at least $m_*$, a bound on the total mass
bounds the number of pairs in each sum.

Choose disjoint small neighborhoods of the elements
of each $\mathscr S_j$. The boundary assumptions
allow us to choose them so that every tuple
\[
(\nu_1,\ldots,\nu_J)\in
\mathscr S_1\times\cdots\times\mathscr S_J
\]
is either compatible with all the mass rectangles
or excluded by at least one of them.

The confinement estimate also yields
\[
\int_{\Om_j}f_i\dd v_g
-\int_\Si\chi_jf_i\dd v_g=o(1)
\]
as $(c_1,c_2)\to(0,0)$ at fixed $M$ and for the chosen charts.
Thus the cutoff masses and the full chart masses select the same
choice of neighborhoods.

In each chart, use the strict inequalities
\[
\Big|\int_{\Om_j}(1-\chi_j)f_i\dd v_g\Big|
<\varepsilon,\quad i=1,2,
\]
in addition to the full chart mass neighborhoods. Choose
$\varepsilon\in(0,\delta/(2J))$ smaller than the distance
to the mass faces. At a zero the densities are nonnegative.
Under the closed constraints, \eqref{eq:product-cutoff-estimate}
applies on each chart. In the stress calculation one only
integrates where $\zeta_j$
is supported, so the proof of
\eqref{eq:product-uniform-confinement} applies there with
the same constant, increased if necessary for the
finitely many charts. Choose $M$ sufficiently large and fix it.
As $(c_1,c_2)\to(0,0)$, all limiting mass in the chart lies in $U_j$.
Thus the chart mass missed by the cutoff is $o(1)$ in this limit,
and there are no zeros on the added faces for small $c_i$.
For global zeros at $\tau=1$, the global cutoff error also tends to zero
as $(c_1,c_2)\to(0,0)$ at fixed $M$. Take $c_i$ small enough
that this error is less than $\varepsilon$. Each local
cutoff error is then less than $\varepsilon$ by
nonnegativity, so every global zero lies in the local domains.

For each compatible tuple, take the product of the local
domains and a small ball about zero in the space on the
complement of the charts.
For each compatible tuple, choose $\varepsilon$ smaller than
the distance to the local mass faces. On the product,
the total mass is the sum of the full chart masses and the
complementary mass. Each cutoff mass differs from its full
chart mass by less than $\varepsilon$. The absolute global
cutoff error is at most $J\varepsilon$ plus the absolute
complementary mass. Choose the complementary ball small enough
that this sum is below $\delta$. Shrink the chart
mass neighborhoods and this ball further so the local
and total mass restrictions hold on the product. Conversely,
the limiting mass sums and the uniform cutoff estimates
exclude global zeros with incompatible tuples for small $c_i$. Enlarge the norm radius
to contain the finitely many bounded products
before excision. On the complementary space the
map is the identity and has degree one.

By the product property of Leray--Schauder degree,
the degree on each product domain is
\[
\prod_{j=1}^J d_j(\nu_j).
\]
Additivity then yields
\[
\deg(\mathcal F_1,\mathcal D)
=
\sum_{\substack{
\nu_j\in\mathscr S_j\cap Q_j,\ j=1,\ldots,J\\
\nu_1+\cdots+\nu_J\in Q_0
}}
\prod_{j=1}^Jd_j(\nu_j).
\]
The sum includes only compatible choices of local masses.

A change to local coordinates multiplies the densities
by the positive area density. Applying this invertible change
to both the variables and the values of the map preserves the degree.
In the even full-disk problem, a chart on the diameter
contributes its even subspace. A pair of reflected charts
contributes one independent density, since reflection
determines the density on the other chart. The full-disk
mass of a pair is twice the mass on one chart. Apply the
product rule to these independent spaces.

\textbf{(iii) Uniformity for compact families.}

The mass and geometric bounds, positive lower bounds on the
distances in the lemma, and regular kernel estimates are uniform.
The singular orders lie in a compact subset of $(-1,\infty)$. In particular, there is a uniform
positive lower bound for the nonzero local masses.
For example, the ellipse equation implies
\[
(x+y)^2\ge x^2+y^2-xy
=ax+by
\ge\min\{a,b\}(x+y).
\]
Hence
\[
x+y\ge\min\{a,b\}
\]
for any nonzero local pair. The same lower bound,
after multiplication by the physical mass unit,
holds uniformly throughout the family.

Section \ref{sec:2} bounds the cardinality uniformly
of the local mass sets. Under the uniform total mass bound,
each family member has a uniformly bounded number of candidate
sums. By assumption, the rectangle faces stay a fixed positive
distance from the candidate sums throughout the family.

We can therefore choose the same $\delta$, $q$,
and $M$ for the whole family. With this $M$ fixed,
\eqref{eq:product-cutoff-estimate} and the stress identity yield
the same sufficiently small upper bound for
$c_1,c_2$. Once both positive $c_i$ are fixed, compactness provides
one radius $R$ for the entire family.

Thus the homotopy remains admissible throughout
the compact family, and the product formula in
part (ii) holds uniformly.
\end{proof}

	\subsection{The degree on a disk}

The product formula reduces the interior calculation to a disk.

For the Dirichlet disk, choose $Z=-z$ near the outer
boundary. In the image term of the Green kernel, write
\[
Z=-z+(Z+z).
\]
The field $-z$ contributes the nonnegative series in
\eqref{eq:sing-kernel-boundary-estimate}. Since $Z+z=0$
near the boundary, the remaining terms are supported away
from the boundary, where the derivatives of the image
kernel are bounded. The boundary term is nonpositive.
Thus \eqref{eq:product-uniform-confinement} also holds
for the Dirichlet disk. We can choose the vector fields,
weights and cutoffs to be invariant under reflection.
Hence the same estimate holds on the even subspace.

For $a,b>0$, let $d^{\mathrm{rad}}_{a,b}(s,t)$ denote the
Leray--Schauder degree of the radial disk problem with mass
parameters $(4\pi s,4\pi t)$. For $(s,t)$ off the six
limiting segments with successive vertices
\[
(0,0),\quad (a,0),\quad (a,a+b),\quad
(a+b,a+b),\quad (a+b,b),\quad (0,b),
\]
the degree is
\be \label{eq:sing-radial-degree}
d^{\mathrm{rad}}_{a,b}(s,t)=
\left\{\begin{aligned}
&1&&\text{ if }\, (s,t)\in(0,a)\times(0,b),\\
&-1&&\text{ if }\,(s,t)\in(a,a+b)\times(b,a+b),\\
&0&&\text{ otherwise}.
\end{aligned}\right.
\ee
The corresponding generating polynomial for the degree
differences is
\be \label{eq:interior-local-polynomial}
P_{a,b}(X,Y)
=1-X^a-Y^b+X^aY^{a+b}
+X^{a+b}Y^b-X^{a+b}Y^{a+b}.
\ee

\begin{proof}[Proof of \eqref{eq:sing-radial-degree}]
The proof will be divided into five steps.

\textbf{Step 1.} \textit{Reduction to radial integral equations.}

Let $G_D$ be the Dirichlet Green operator on the unit disk
$D$. Set $(\mu_1,\mu_2)=(a,b)$ and
$(\rho_1,\rho_2)=(4\pi s,4\pi t)$. Introduce
$\alpha_i\in\R$ for $i=1,2$ and consider
\[
u-AG_D\big(
|z|^{2(\mu_i-1)}e^{u_i+\alpha_i}
\big)_{i=1,2}=0,\quad 
\alpha_i+\ln\int_D|z|^{2(\mu_i-1)}e^{u_i}\dd z
-\ln\rho_i=0,  i=1,2.
\]
Here $u$ is a continuous radial pair with zero boundary
values. The second equations have derivative one in
$\alpha_i$. Solving them yields
\[
e^{\alpha_i}
=\frac{\rho_i}
{\int_D|z|^{2(\mu_i-1)}e^{u_i}\dd z}.
\]
Thus eliminating $\alpha_i$ yields the normalized
equation and preserves the degree sign.

Set
\[
z_i(r)=u_i(r)-u_i(0),\quad
\xi_i=\alpha_i+u_i(0).
\]
The inverse change is
\[
u_i(r)=z_i(r)-z_i(1),\quad
\alpha_i=\xi_i+z_i(1).
\]
Use the same change on the values of the map. For each $i$,
add the value of the first expression at $r=1$ to the second
expression. This invertible triangular change preserves the degree.

The first equations become
\[
z_i(r)+\sum_{j=1}^2 a_{ij}e^{\xi_j}
\int_0^r\tau^{2\mu_j-1}
\ln\frac r\tau\,e^{z_j(\tau)}\dd\tau=0,
\quad i=1,2,\quad r\in[0,1].
\]
The second expressions in the map are
\[
\ln\Big(
\frac{2\pi e^{\xi_i}}{\rho_i}
\int_0^1\tau^{2\mu_i-1}e^{z_i(\tau)}\dd\tau
\Big),\quad i=1,2.
\]
Since
\[
\int_0^r\tau^{2\mu-1}\ln\frac r\tau\dd\tau
=\frac{r^{2\mu}}{4\mu^2},
\quad \mu>0,
\]
the right-hand sides of the integral equations, written
as a map for $z$, are contractions in the sup norm on
bounded balls of profiles on a sufficiently small
interval starting at $r=0$. The exponential is Lipschitz
on each bounded range. The kernel estimate bounds the
Lipschitz constant of the map by a number less than one on a short
interval. Two continuous solutions are bounded and therefore coincide
there. Uniqueness then continues up to $r=1$ by the
ordinary differential equations on intervals away from $r=0$.

\textbf{Step 2.} \textit{Explicit solutions and a Volterra homotopy.}

For
\[
x=\frac{e^{\xi_1}}{4a^2},
\quad
y=\frac{e^{\xi_2}}{4b^2},
\]
define
\[
L_1(r)=1+xr^{2a}
+\frac{a^2}{(a+b)^2}xy r^{2(a+b)},\quad 
L_2(r)=1+yr^{2b}
+\frac{b^2}{(a+b)^2}xy r^{2(a+b)}.
\]
Direct differentiation yields
\[
\Delta\ln L_1
=4a^2x r^{2a-2}\frac{L_2}{L_1^2},\quad 
\Delta\ln L_2
=4b^2y r^{2b-2}\frac{L_1}{L_2^2}.
\]
Hence the solutions of the first equations in Step 1 are
\[
z_1^\xi=\ln L_2-2\ln L_1,\quad
z_2^\xi=\ln L_1-2\ln L_2.
\]
Indeed, $L_i(0)=1$ and
\[
e^{\xi_1+z_1^\xi}
=\frac{4a^2xL_2}{L_1^2},
\quad
e^{\xi_2+z_2^\xi}
=\frac{4b^2yL_1}{L_2^2}.
\]
The explicit profiles solve
the radial equations for any $\xi\in\R^2$.

Set $v=z-z^\xi$. The change
$(v,\xi)\mapsto(v+z^\xi,\xi)$ is triangular and
homotopic to the identity through invertible changes.
Deform the first equations through
\be \label{eq:sing-volterra-homotopy}
v_i(r)+\theta\sum_{j=1}^2 a_{ij}e^{\xi_j}
\int_0^r\tau^{2\mu_j-1}
\ln\frac r\tau\,e^{z_j^\xi(\tau)}
\big(e^{v_j(\tau)}-1\big)\dd\tau=0,\quad 
r,\theta\in[0,1],\quad i=1,2.
\ee
Use the second equations from Step 1 with $z=z^\xi+v$.

For any $\theta$, $v=0$ solves the first equations.
The Volterra uniqueness argument from Step 1 shows
that no other solution exists. The integral operators
are compact on bounded sets: the kernel estimate in
Step 1 also applies when $\mu_i\in(0,1)$.

\textbf{Step 3.} \textit{The mass map and compactness of its preimages.}

Since the $i$th density is $\Delta\ln L_i$ and
$r\partial_r\ln L_i(r)\to0$ as $r\downarrow0$,
integration in polar coordinates yields
\[
\frac1{4\pi}\int_D
|z|^{2(\mu_i-1)}e^{\xi_i+z_i^\xi}\dd z
=\frac{L_i'(1)}{2L_i(1)}.
\]
Thus the mass map is
\be \label{eq:sing-massmap}
\Bigg(
\frac{ax+\dfrac{a^2}{a+b}xy}
{1+x+\dfrac{a^2}{(a+b)^2}xy},
\frac{by+\dfrac{b^2}{a+b}xy}
{1+y+\dfrac{b^2}{(a+b)^2}xy}
\Bigg).
\ee

We next show that every pair $(s,t)$ with positive coordinates off the
six limiting segments has bounded preimages in
$(\ln x,\ln y)$.

Indeed, an unbounded sequence has a subsequence for
which $x$ or $y$ tends to zero or infinity. Substitution
in \eqref{eq:sing-massmap} shows that every possible
limit lies on one of the six segments
\[
\begin{gathered}
[0,a]\times\{0\},\quad
\{a\}\times[0,a+b],\\
[a,a+b]\times\{a+b\},\quad
\{a+b\}\times[b,a+b],\\
[0,a+b]\times\{b\},\quad
\{0\}\times[0,b].
\end{gathered}
\]
For example, if $x\to\infty$ and $y\to0$, division by $x$
in the first coordinate yields the limit $a$. The second
coordinate is
\[
(a+b)\frac{b^2xy}{(a+b)^2+b^2xy}+o(1),
\]
where the error tends to zero as $x\to\infty$ and $y\downarrow0$, with $a,b$ fixed.
All limits of the second coordinate lie in $[0,a+b]$. The other cases follow
by the same calculation with the two coordinates exchanged
when needed.

Therefore, a fixed pair $(s,t)$ off these segments
has a compact preimage in $\xi$ coordinates.

\textbf{Step 4.} \textit{Reduction to Brouwer degree.}

Choose a bounded open set in the $\xi$-plane containing
all preimages of $(s,t)$, with no preimage on its boundary.
For the $v$ variable, take a ball about zero in
\[
\{v\in C([0,1])^2:v(0)=0\}.
\]
By Step 2, every zero of \eqref{eq:sing-volterra-homotopy}
has $v=0$. The remaining equations set the mass map
in \eqref{eq:sing-massmap} equal to $(s,t)$.
Hence no zero lies on the boundary of this product domain,
uniformly in $\theta$.

At $\theta=0$, the first part of the map is $v$.
In the second equations, replace $z^\xi+v$ by $z^\xi+\lam v$
as $\lam\in[0,1]$ decreases from $1$ to $0$.
At any zero, the first equation implies $v=0$, so
this additional homotopy has no boundary zeros.

The resulting map separates into the identity in $v$
and the two logarithmic mass equations. The identity
has degree one. The componentwise logarithm preserves
orientation, and the change
\[
(\xi_1,\xi_2)\mapsto(x,y)
\]
has Jacobian $xy>0$. Together with the triangular
changes in Steps 1 and 2, this proves that the radial
Leray--Schauder degree equals the Brouwer degree of
\eqref{eq:sing-massmap} at $(s,t)$.

\textbf{Step 5.} \textit{Degree from the image of the boundary.}

In the $(\ln x,\ln y)$-plane, take the counterclockwise
hexagon with vertices
\[
N(-1,-1),\quad N(1,-2),\quad N(2,-1),\quad
N(1,1),\quad N(-1,2),\quad N(-2,1).
\]
For large $N$, this hexagon contains all preimages
of $(s,t)$ by Step 3.

As $N\to\infty$, the image of each side has distance tending to
zero uniformly from the corresponding segment. In order, the six segments join
\[
(0,0),\quad(a,0),\quad(a,a+b),\quad
(a+b,a+b),\quad(a+b,b),\quad(0,b).
\]
We describe the first three sides. On the first side,
$y$ and $xy$ tend uniformly to zero. Hence the second
mass tends to zero, while the limiting first mass fills $[0,a]$.
On the second side, $x\to\infty$ and $y\to0$ uniformly, while
$xy\in[e^{-N},e^N]$. The first mass tends to $a$, and the limiting
second mass fills $[0,a+b]$. On the third side, both $x$ and
$xy$ tend uniformly to infinity. The second mass tends to $a+b$,
while the limiting first mass fills $[a,a+b]$. The other three sides
follow by interchanging $x,a$ with $y,b$.

Fix $(s,t)$ off the six segments. Choose a positive radius
smaller than the distance from $(s,t)$ to their union.
For large $N$ the image of each side lies in the corresponding
neighborhood of a segment with that radius. The images of the vertices
converge to the stated vertices as $N\to\infty$. These neighborhoods
are convex. On each side, use the straight-line homotopy to
the linearly parametrized segment. Adjacent sides have the same
homotopy values at their shared vertex, and the homotopy avoids $(s,t)$.
The curve goes counterclockwise around
$(0,a)\times(0,b)$ and clockwise around $(a,a+b)\times(b,a+b)$.
The resulting degree is
\[
\left\{\begin{aligned}
&1&&\text{ if }\,(s,t)\in(0,a)\times(0,b),\\
&-1&&\text{ if }\, (s,t)\in(a,a+b)\times(b,a+b),\\
&0&&\text{ elsewhere, away from the six segments}.
\end{aligned}\right.
\]
The Brouwer degree of the mass map yields
\eqref{eq:sing-radial-degree}.

On either coordinate axis, the nonzero mass map reduces
to
\[
s=\frac{\mu_i x}{1+x}.
\]
The mass increases and takes all values in $(0,\mu_i)$.
Its degree is therefore one for $s\in(0,\mu_i)$ and zero
for $s>\mu_i$. Combining the two scalar contributions
with the mixed degree differences in
\eqref{eq:sing-radial-degree} yields
$P_{a,b}$ in \eqref{eq:interior-local-polynomial}.
\end{proof}

\subsection{The product formula}\label{sec:sing-general-reduction}

The disk polynomial is the local series at an interior minimum.

Choose nonincreasing radial cutoffs $\chi_j$ and $\zeta_j$ in each
round chart. After removing the prescribed power and
$e^{M\varphi}$ from the weight, write the remaining
smooth positive part of the weight, including the metric area density,
as $H_i$. Deform $H_i$ to $H_i(0)$ through
\[
H_{i,t}(z)=H_i(z)^{1-t}H_i(0)^t,
\quad t\in[0,1].
\]
The functions $H_{i,t}$ are uniformly positive with uniform $C^1$ estimates. Since $Z$ and $\varphi$
remain unchanged, condition \eqref{eq:product-field}
still holds. Lemma \ref{lem:jams-buffered-product}
is therefore admissible. Replace $c_i$ by $c_iH_i(0)$.

Near an interior singular minimum, the quadratic form
of $\varphi$ produces the radial weight
\[
|z|^{2(\mu_i-1)}e^{M|z|^2/2}.
\]
Near an ordinary interior maximum or minimum, we deform
$\varphi$ to
\[
\varphi(0)\mp\frac{|z|^2}{2},
\]
with the minus sign at a maximum and the plus sign
at a minimum. The critical point stays inside the
chosen neighborhood. The local equation is then invariant
under rotations.

After passing to local density coordinates, use excision
to take a sufficiently large ball in the Euclidean $L^p$
norm. All zeros are bounded in this norm since it is
equivalent to the original norm. The ball, cutoffs and
mass constraints are invariant under rotations, and the
local map commutes with rotations.
The fixed-subspace theorem \cite[Theorem 3.2]{M1993}
therefore reduces the degree to the radial subspace.

For the radial maps, first interpolate the weight cutoff and both kernel
cutoffs to $1$ in the logarithmic equation. Then use the Dirichlet
kernel and deform the Gaussian multiplier to $1$. For radial
densities on a round disk the two uncut potentials differ by a
constant times the total mass, so interpolation between them changes
the positive constants by ratios bounded above and away from zero
on bounded mass rectangles.
During the cutoff interpolation the same annular estimate applies to
the weighted densities in the kernel, since the cutoffs have values in
$[0,1]$. To see the estimate, use
the identity
\[
\frac1{2\pi}\int_0^{2\pi}
\ln|re^{\mathrm i\theta}-s|\dd\theta
=\ln\max\{r,s\},
\quad r,s>0.
\]
Since $\ln\max\{r,s\}$ is uniformly bounded for
$r\in[r_0,1]$ and $s\in[0,1]$ with $r_0>0$, a uniform
bound on the total mass bounds the radial potential on
this annulus. Thus no concentration occurs away from the center
as $(c_1,c_2)\to(0,0)$, including near the outer boundary. The annulus is
fixed and the deformation parameters range over their fixed intervals.

Near the center the cutoffs are identically one. On any fixed annulus
away from the center the mass tends to zero as
$(c_1,c_2)\to(0,0)$ by the same estimate. Thus the cutoff mass constraint is strict
throughout the deformation and can be removed at the uncut end.
At the center, the local mass theorem excludes zeros on the mass faces.
With the uncut Dirichlet kernel and the power weights,
Lemma \ref{lem:sing-differences} identifies the degree on each fixed-constant
mass rectangle with the mixed difference of the radial normalized degrees.
On the axes, use its one-coordinate comparison. Thus
\eqref{eq:sing-radial-degree} yields the local series $P_{a,b}$ in units of $4\pi$. At an ordinary
interior minimum or maximum, take $a=b=1$ and obtain
$P_{1,1}$.

At an interior saddle, the local series is
$P_{1,1}^{-1}$. To see this, deform its Hessian to a
fixed matrix of signature $(1,1)$ through nondegenerate
matrices of the same signature. We can then remove the
higher-order terms on a sufficiently small chart.
The least singular value of the Hessian has a positive
lower bound on this compact path. The gradient of the higher-order
terms is $o(|z|)$ as $z\to0$, uniformly under the deformation, so the gradient remains
nonzero on the surrounding annulus. Hence
Lemma \ref{lem:jams-buffered-product} shows that the
local series does not change.

To compare the degrees as critical points appear, consider
\[
\varphi_t=
\frac{y^2}{2}+\frac{1-t}{2}x^2
+t\Big(\frac{x^4}{4}-\frac{\var^2x^2}{2}\Big),
\quad t\in[0,1].
\]
All critical points lie on $y=0$ and satisfy
$x\in[-\var,\var]$. Choose one inner neighborhood containing
the whole segment. In its complement,
$|\nabla\varphi_t|$ has a uniform positive lower bound.
Use the proof of Lemma \ref{lem:jams-buffered-product} on the
original chart with its kernel $\zeta_0(z)\zeta_0(w)L_0(z,w)$,
weight cutoff $\zeta_0$, and original cutoff mass constraint.
The densities vanish near the outer boundary of the chart,
so the boundary term is zero. The same estimates apply when the number
of critical points changes inside the neighborhood.

At $t=1$, choose three disjoint charts for the two minima
and the saddle by translating restrictions of the larger flat
chart, so $L_j=L_0$ on each smaller chart. They lie where both original cutoffs
$\chi_0,\zeta_0$ of the larger chart equal one. A second
localization must start from that chart's kernel and weight
cutoff. With $L_0$ its logarithmic kernel, interpolate by
\[
\begin{aligned}
K_\tau(z,w)
&=(1-\tau)\zeta_0(z)\zeta_0(w)L_0(z,w)
  +\tau\sum_{j=1}^3\zeta_j(z)\zeta_j(w)L_j(z,w),\\
\zeta_\tau
&=(1-\tau)\zeta_0+\tau\sum_{j=1}^3\zeta_j ,
\quad \tau\in[0,1].
\end{aligned}
\]
Use the old mass restriction and the new restriction
\eqref{eq:product-closed-mass} for the three charts. The new
$\chi_j$ have disjoint supports where $\chi_0=1$, so the new
restriction implies the old one at zeros. At $\tau=0$,
\eqref{eq:product-cutoff-estimate} for the original cutoffs controls
the terms with $\nabla\zeta_0$.
With $Z=\nabla\varphi_1$, the stress identity bounds the
mass away from the three inner neighborhoods by
$(C+o(1))/(M\kappa)$. The error tends to zero as
$(c_1,c_2)\to(0,0)$ at fixed $M$. Thus the new restriction removes no
zero for large $M$ and then small $c_i$.

For the interpolation, the supports of the derivatives of
the old cutoff $\zeta_0$ and of each new cutoff
$\zeta_j$ lie where the new $\chi_j$ vanish. With the new
restriction, \eqref{eq:product-cutoff-estimate} bounds the terms
on these supports. Near each new inner chart both logarithmic
kernels have the full singularity. The proof of
Lemma \ref{lem:jams-buffered-product} now applies with this
interpolation. The stress estimate implies a strict inequality
in the new cutoff condition. The locations of the limiting masses
exclude zeros on the mass faces. At the end of the
interpolation the map is a product on the three charts.
The two minima contribute $P_{1,1}^2$, while the series
before the deformation is $P_{1,1}$.
Homotopy invariance and the product formula therefore
yield $P_{1,1}^{-1}$ at the saddle. Expand the inverse
at the origin, where $P_{1,1}(0,0)=1$.

For the boundary, first join a local minimum in
isothermal coordinates to $\frac{x^2}{2}-y$. Shrink the
chart so that the linear interpolation has negative
normal derivative $\pa_y\varphi_t$ and positive
tangential second derivative $\pa_{xx}\varphi_t$ on the
diameter. At the center of the diameter
$\pa_x\varphi_t(0,0)=0$. Then
\[
 ((\pa_x\varphi_t)\pa_x-y\pa_y )\varphi_t
\ge (\pa_x\varphi_t)^2+c y
\]
for some $c>0$. This also joins the minimum of the
cubic model below to its quadratic model after translation.

Consider the deformation
\[
\varphi_t=-y+(1-t)x
+t\Big(\frac{x^3}{3}-\var^2x\Big),
\quad
Z_t=(\pa_x\varphi_t)\pa_x-y\pa_y.
\]
Then
\[
\pa_x\varphi_t=(1-t)+t(x^2-\var^2),
\quad
Z_t\varphi_t=(\pa_x\varphi_t)^2+y\ge0.
\]
At $t=1$, the maximum and minimum on the boundary lie at
$x=-\var$ and $x=\var$, resp. Throughout the
deformation, all boundary critical points lie in
$x\in[-\var,\var]$.

Choose one inner neighborhood containing this whole
segment. In its complement, $Z_t\varphi_t$ has a uniform
positive lower bound. As for the interior deformation, use the proof of
Lemma \ref{lem:jams-buffered-product} on the original chart
with its cutoffs and mass constraint. The density vanishes near the
outer arc and the field is tangent to the diameter. Hence the boundary
term is zero. At $t=1$, split the chart by the
same interpolation of old and new cutoffs for the two smaller charts.
Translate their coordinates parallel to the diameter so the
reflected logarithm is unchanged, and use $Z_1$. The transition estimates
are unchanged, since the field is tangent to the diameter
and reflection preserves its Lipschitz estimate.

At $t=0$, the field satisfies $Z_0\varphi_0=1+y>0$
throughout the chart. The stress estimate excludes a
nonzero limiting mass as $(c_1,c_2)\to(0,0)$ at fixed large $M$.
Deforming the small constants to zero yields degree one on the domain near
zero mass and zero on domains away from zero.
The local series is therefore $1$. By the product formula, the series for the
ordinary boundary maximum and minimum multiply to $1$.

For a boundary maximum, first join the weight in its
isothermal chart to $\exp(M(-x^2/2-y))$ by interpolating
the exponents. The negative $\pa_y\varphi(0,0)$ and
$\pa_{xx}\varphi(0,0)$ imply
$-z\cdot\nabla\varphi(z)\ge c(x^2+y)$ in a smaller
half-chart. This follows by writing
$\pa_x\varphi(x,y)=\pa_x\varphi(x,0)+O(y)$ as $y\downarrow0$,
uniformly in $x$ in the smaller chart and in the interpolation parameter.
Now consider
\[
\varphi_t=-\frac{x^2}{2}-(1-t)y-\frac{ty^2}{2},
\quad
Z=-x\pa_x-y\pa_y.
\]
On $y\in[0,1]$, we have
\[
Z\varphi_t=x^2+(1-t)y+ty^2
\ge x^2+y^2.
\]
Thus all possible concentration points remain in one
fixed inner neighborhood, uniformly in $t$. The full
boundary mass set applies throughout this deformation
and the preceding deformation of the positive parts of the weights.

At $t=1$, the weight is a prescribed power times an even
Gaussian. Reflect across the diameter and use the unit disk
coordinates of \eqref{eq:sing-kernel-boundary-estimate}. The
local kernel still has a cutoff in each variable.
To remove the cutoffs, fix a large $M$. Choose $0<r<r'<1$
so that $\operatorname{supp}\chi_j\subset B_r$ and $\zeta_j=1$
on $B_{r'}$. Use the
condition $\int_{D\setminus B_r}f_i\dd z<\delta$ and replace
$\zeta_j$ in the weight and in both kernel variables by
$(1-\tau)\zeta_j+\tau$, for $\tau\in[0,1]$.
The starting domain can be excised to this condition by
\eqref{eq:product-uniform-confinement} with $Z=-z$.

On the support of $\nabla\zeta_j$, the estimate
\eqref{eq:product-cutoff-estimate} applies under the closed
condition $\int_{D\setminus B_r}f_i\dd z\le\delta$.
For $Z=-z$, differentiating the direct logarithm in the
two kernel variables produces a nonnegative quadratic form
in the masses integrated against $(1-\tau)\zeta_j+\tau$.
The derivatives of the kernel cutoffs contribute
$o(1)$ as $(c_1,c_2)\to(0,0)$ at fixed $M$, $r$ and $\delta$,
uniformly in $\tau\in[0,1]$. This follows from H\"older's inequality
as in the proof of the product lemma.
The derivative of the cutoff in the weight is nonnegative.
Thus
\[
 M\int_D |z|^2(f_1+f_2)\dd z
 \le 2\sum_{i=1}^2\mu_i\int_D f_i\dd z+o(1).
\]
Take $M$ large enough for the mass in $D\setminus B_r$ to be less than $\delta$.
The local mass sets apply in $B_{r'}$, where the logarithm
is unchanged. At points with $|z|\ge r'$ the small-mass estimate
on neighborhoods in $D\setminus\overline B_r$ excludes concentration. Thus no zeros lie on the sides of the
mass rectangle for sufficiently small positive $c_i$.

With the kernel cutoffs removed, insert the Dirichlet image
term using \eqref{eq:sing-kernel-boundary-estimate}, still with
large $M$. The estimate for mass in $D\setminus B_r$ holds during
insertion. Once the kernel is Dirichlet, use the full mass
rectangle. Then decrease $M$ to zero with the Dirichlet kernel
and the chosen positive $c_i$ fixed. To exclude zeros on the mass faces
for small $c_i$, consider sequences $(c_{1,n},c_{2,n})\to(0,0)$
with $M_n$ in the fixed interval of the deformation. The squared
integrals in \eqref{eq:sing-kernel-boundary-estimate} exclude
concentration on the outer boundary. The local mass sets
exclude concentration on the sides of the mass rectangle.
At $M=0$ the local map is the fixed-constant map for the mixed
half-disk problem. By Lemma \ref{lem:sing-differences}, its degree
on a mass rectangle is the mixed difference of the four normalized
degrees at the corners. On an axis use the one-coordinate difference.

Let $d^{\mathrm{hd}}_{a,b}(s,t)$ denote the
Leray--Schauder degree of the half-disk problem with
weights
\[
|z|^{2(a-1)},\quad |z|^{2(b-1)},
\]
zero Dirichlet values on the arc and homogeneous Neumann
conditions on the diameter, at parameters
$(2\pi s,2\pi t)$. Here $s,t>0$ are nonresonant.

Set
\[
C_i=\mathbb N_0+
\{x_i:(x_1,x_2)\in\mathcal L(a,b)\},
\quad i=1,2.
\]
Define
\be \label{def:B_ab}
B_{a,b}(X,Y)
=\sum_{\lam\in C_1}\sum_{\mu\in C_2}
b_{\lam,\mu}X^\lam Y^\mu.
\ee

For $\lam\in C_1\cap(0,\infty)$ and $\mu\in C_2\cap(0,\infty)$,
choose $\lam^\pm\in(0,\infty)\setminus C_1$ and
$\mu^\pm\in(0,\infty)\setminus C_2$ so that
\[
\lam\in(\lam^-,\lam^+),\quad
\mu\in(\mu^-,\mu^+),
\]
and
\[
C_1\cap[\lam^-,\lam^+]=\{\lam\},
\quad
C_2\cap[\mu^-,\mu^+]=\{\mu\}.
\]
The mixed differences in \eqref{def:B_ab} are
\[
b_{\lam,\mu}
=d^{\mathrm{hd}}_{a,b}(\lam^+,\mu^+)
-d^{\mathrm{hd}}_{a,b}(\lam^-,\mu^+)-d^{\mathrm{hd}}_{a,b}(\lam^+,\mu^-)
+d^{\mathrm{hd}}_{a,b}(\lam^-,\mu^-).
\]

The one-coordinate argument of Section \ref{sec:mass-differences}
computes the differences on the axes. In the first-axis comparison
let $\rho_2^+=4\pi\,0^+$ be the positive upper limit for the
second mass on the reflected disk, with $0^+$ chosen small
enough for the Jensen estimate. Fix $c_1,c_2>0$, with $c_2$
sufficiently small, and replace $c_2$ by $\tau c_2$,
$\tau\in[0,1]$. The second density has $L^r(D)$ norm at
most $C\tau c_2$ for some $r>1$. Its mass remains below
$\rho_2^+$, and its Green potential tends to zero in
$C^0(\overline D)$ as $\tau\downarrow0$. The first equation
at $\tau=0$ is scalar. Its local Pohozaev identity
excludes concentration at fixed positive $c_1$, including
during this deformation. For small $c_1$, the scalar mass set
also excludes the two limits of the first mass interval. Thus
\[
 b_{\lam,0}
 =d^{\mathrm{hd}}_{a,b}(\lam^+,0^+)
 -d^{\mathrm{hd}}_{a,b}(\lam^-,0^+).
\]
Exchanging the two components yields
\[
b_{0,\mu}
=d^{\mathrm{hd}}_{a,b}(0^+,\mu^+)
-d^{\mathrm{hd}}_{a,b}(0^+,\mu^-).
\]
In the two axis formulas, $0^+$ is a sufficiently small
positive normalized mass below the first positive element of
$C_2$ and $C_1$, resp.
At zero masses the degree is one, so
\[
b_{0,0}=1.
\]

The global formula depends on the sum of the indices of
the interior critical points. By the Poincar\'e--Hopf
theorem,
\[
\sum_{p\in\operatorname{Crit}(\varphi)\cap\intS}
\operatorname{ind}_p(\nabla\varphi)=\chi(\Si).
\]
For a surface with boundary, we use that $\nabla\varphi$
points outward on $\pa\Si$.

Each prescribed interior singular minimum has index $+1$.
Hence the sum of the indices of the remaining interior
critical points is
\[
\chi(\Si)-\#(\cQ\cap\intS).
\]
Since interior masses are measured in units of $4\pi$,
their local series are evaluated at $(X^2,Y^2)$.

On each boundary component, the numbers of maxima and
minima are equal. The series for one regular maximum and
one regular minimum multiply to $1$. At each prescribed
boundary singular point, a regular maximum is replaced
by a singular one. This changes the product by the
ratio $B_{a,b}/B_{1,1}$.

Combining all local series, we obtain
\[
P_{1,1}(X^2,Y^2)^{
\chi(\Si)-\#(\cQ\cap\intS)}
\prod_{\substack{1\le\ell\le\iota\\p_\ell\in\intS}}
P_{a_\ell,b_\ell}(X^2,Y^2)
\prod_{\substack{1\le\ell\le\iota\\p_\ell\in\pa\Si}}
\frac{B_{a_\ell,b_\ell}(X,Y)}
{B_{1,1}(X,Y)}.
\]
Substitute \eqref{eq:boundary-regular-intro}, proved in
Section \ref{sec:half-degree}, to obtain \eqref{eq:sing-global}.

Finally sum the mixed differences from
Lemma \ref{lem:sing-differences}, the one-coordinate
differences on the axes and the value $1$ at the origin.
The intermediate terms in the sum over $2\pi s<\rho_1$ and
$2\pi t<\rho_2$ cancel, yielding \eqref{eq:degree-cumulative}.

\section{Degree on a half-disk}\label{sec:half-degree}

\subsection{The regular half-disk}\label{sec:reference-half}

For $a=b=1$, \eqref{eq:sing-half-virial} implies
\[
x^2+y^2-xy\le x+y.
\]
In particular,
\[
x,y\in\Big[0,1+\frac2{\sqrt3}\Big]\subset[0,3).
\]
By the local mass quantization result, the possible
degree jumps can occur only at nonnegative integer values.
We therefore consider the open rectangles between
consecutive integers.

Except for $(0,1)^2$ and $(1,2)^2$, every such
rectangle contains a point that violates the mass
inequality. No solution exists at that point. Since
the degree is constant between consecutive possible
concentration values, the degree is zero throughout
each of these rectangles.

In $(0,1)^2$, no concentration occurs. We can therefore
deform both mass parameters continuously to zero.
At zero mass, the degree is $1$, so the degree remains
$1$ throughout $(0,1)^2$.

On either coordinate axis, the scalar degree is $1$
for masses in $[0,1)$ and $0$ for masses in $(1,\infty)$. Let $q$ denote the degree
in $(1,2)^2$. Combining these values, we obtain
\[
B_{1,1}(X,Y)=(1-X)(1-Y)(1+qXY).
\]

Reflect the half-disk across its diameter. The resulting
problem is a Dirichlet problem on the unit disk $D$,
restricted to functions that are even under
$z\mapsto\bar z$. The reflection doubles both masses,
so the mass unit on $D$ is $4\pi$.
The following scalar calculation is used when one
component concentrates and the other stays bounded.

\begin{lem}\label{lem:even-disk-scalar}
Let $\mu>1$ and let $G_D$ be the Dirichlet Green operator on the unit disk.
On even functions, the problem
\be \label{eq:ref-shadow-scalar}
u=2G_D f,\quad
f=m\,\frac{|z|^{2(\mu-1)}e^u}
{\int_D |w|^{2(\mu-1)}e^{u(w)}\dd w}
\ee
has Leray--Schauder degree $1$ for $m\in(0,4\pi)$ and $-1$ for
$m\in(4\pi,4\pi\min(2,\mu))$. For $\mu=2$, replace $|z|^2$ by
\be \label{eq:ref-shadow-moving}
e^{-4\pi G_D(z,p)}
=\Big|\frac{z-p}{1-pz}\Big|^2,\quad p\in(-1,1).
\ee
At fixed $m\in(4\pi,8\pi)$ the solutions are uniformly bounded in
$C^0(\overline D)$ as $p$ varies in a compact subinterval of $(-1,1)$.
\end{lem}

\begin{proof}
The proof will be divided into two steps.

\textbf{Step 1.} \textit{Degree of \eqref{eq:ref-shadow-scalar}.}
An ordinary blow-up point has mass $4\pi$, while
the singular point at the origin has mass $4\pi\mu$,
by the scalar Pohozaev identity. The scalar version of
\eqref{eq:sing-kernel-boundary-estimate} rules out
concentration on $\pa D$. Indeed, the derivative of
the logarithmic weight in the direction $-z$ is bounded.
Deforming the mass to zero proves that the degree is $1$
on $(0,4\pi)$.

Choose
\[
m_-\in(0,4\pi),\quad
m_+\in(4\pi,4\pi\min(2,\mu)).
\]
By the one-coordinate comparison in
Lemma \ref{lem:sing-differences}, the degree jump
across $4\pi$ is the degree of
\[
f=c|z|^{2(\mu-1)}e^{2G_Df},
\quad
\int_D f\dd z\in(m_-,m_+),
\]
for sufficiently small $c>0$.

As $c\to0$, the scalar mass quantization result shows
that exactly one ordinary point can carry the mass
$4\pi$. Since the solution is even, this point must
lie on the real diameter. Let $R_D(z)$ denote the
regular part of the Dirichlet Green function on the
diagonal. In the scalar translation identity,
test with a constant horizontal vector field near the
concentration point to obtain
\[
\frac{\mathrm d}{\mathrm dx}
\Big(2(\mu-1)\ln |x|+4\pi R_D(x)\Big)=0,
\quad x\in(-1,1)\setminus\{0\}.
\]
The direct logarithmic term cancels under translation. Since
$R_D(z)=\frac{1}{2\pi}\ln(1-|z|^2)$, we obtain
\[
\begin{aligned}
\frac{\mathrm d}{\mathrm dx}
\Big(2(\mu-1)\ln|x|+4\pi R_D(x)\Big)
&=\frac{2(\mu-1)}{x}
-\frac{4x}{1-x^2}.
\end{aligned}
\]
This derivative vanishes at exactly two points:
\[
x=\pm\sqrt{\frac{\mu-1}{\mu+1}}.
\]
At both points, the second derivative is
$-2(\mu+1)^2<0$. Thus both points are strict local
maxima of the function.

By excision, we can restrict the degree calculation
to two disjoint neighborhoods of these maxima under
the same mass constraint. Use smooth cutoffs $\chi_j$
equal to one near the respective maxima and with disjoint supports. For the domain at $p_j$, impose
\[
\int_D\chi_j f\dd z>\frac{m_+}{2},
\quad
\int_D\chi_k f\dd z<\frac{m_+}{2},
\quad j,k\in\{1,2\},\quad k\ne j.
\]
The domains are disjoint. Every zero belongs to one of
them for small $c$, since its limit has mass $4\pi$ at
one of the two points and $m_+/2<4\pi$. On the domain
for $p$, the cutoff error tends to zero as $c\downarrow0$. We may therefore
impose \eqref{eq:product-closed-mass} with this single
$\chi_j$ and a tolerance below the Jensen threshold.
During the deformations we use the closed cutoff restriction
and the original total mass interval. Let $p=p_j$.
Choose nested even cutoffs $\zeta_j$ and $\eta$ in a disk about $p$
disjoint from the origin and $\pa D$, with $\zeta_j=1$ near
$\operatorname{supp}\chi_j$ and $\eta=1$ near
$\operatorname{supp}\zeta_j$. Choose $M$ large for the later removal
of the cutoffs, with the charts fixed. Take the disk small enough that
the original translation function on the real diameter is strictly
increasing to $p$ and strictly decreasing after $p$.
Write $R_D(z,w)$ for the regular part of $G_D$ on the disk.
Deform the kernel and the weight with the same $\tau\in[0,1]$.
The kernel is
\[
G_D(z,w)-\tau\eta(z)\eta(w)R_D(z,w).
\]
If $R_\tau$ is its regular part on the diagonal, choose the weight
$W_\tau$ near $\operatorname{supp}\zeta_j$ by
\[
\ln W_\tau(z)+4\pi R_\tau(z)
=
(1-\tau)\Big(2(\mu-1)\ln|z|+4\pi R_D(z)\Big)
-\frac{\tau M|z-p|^2}{2}.
\]
Extend the change of the logarithm of the weight smoothly
and evenly with support in the larger disk. The derivative on
the real diameter has the original strict signs on either
side of $p$ for all $\tau\in[0,1]$. Thus $p$ is the only
possible concentration point near $\operatorname{supp}\chi_j$.
The added smooth kernel has uniformly bounded simultaneous
derivatives, so the Dirichlet boundary estimate persists.

At $\tau=1$ the kernel is the direct logarithm on a neighborhood
of $\operatorname{supp}\zeta_j$ in both variables, and the weight
there is Gaussian. With the weight and kernel at these values,
interpolate the weight cutoff and both kernel cutoffs from $1$
to $\zeta_j$. The same closed mass restriction controls the
transition by \eqref{eq:product-cutoff-estimate} since
$\zeta_j=1$ near $\operatorname{supp}\chi_j$. The direct
logarithm is still unchanged there. The translation identity and the strict
signs above leave $p$ as the only possible concentration point;
the origin is excluded by $4\pi\mu>m_+$. Thus the mass away
from the inner neighborhood tends to zero as $c\downarrow0$
for the fixed charts and $M$, uniformly in the deformation parameters.
Both tests defining the excision domain and the cutoff
restriction are strict for small $c$. Quantization excludes
the two ends of $(m_-,m_+)$. At fixed $c>0$, the Jensen estimate
excludes concentration where the cutoffs vary. Concentration in
the inner chart would imply $c\to0$ by Lemma \ref{lem:full-concentration}.
Hence zeros remain bounded
throughout both deformations. The cutoff deformation is therefore admissible,
with the identity map on the complement of the chart.

The local map is the scalar map with fixed constant $c$ on
even functions in a disk centered at $p$, with Gaussian weight
$e^{-\frac{M|z-p|^2}{2}}$ and mass in $(m_-,m_+)$.
The disk estimates in Section \ref{sec:sing-general-reduction}
allow us to remove the cutoffs and use the Dirichlet kernel.
We then compare with the normalized Gaussian problem.

For the Gaussian scalar problem, the degree is $1$
for $m\in[0,4\pi)$ by deformation to zero mass, and
$0$ for $m\in(4\pi,\infty)$ by the scalar Pohozaev inequality.
Indeed, the vector field $-z$ points toward the center,
and the Gaussian weight decreases away from the center.
By the one-coordinate comparison, the local degree jump is
\[
0-1=-1.
\]
There are two concentration points, so the total
change in degree is $-2$. Since the degree below
$4\pi$ is $1$, the degree of
\eqref{eq:ref-shadow-scalar} is
\[
1-2=-1.
\]

\textbf{Step 2.} \textit{Uniform estimates for a moving zero.}

Under $w=(z-p)/(1-pz)$, the Dirichlet problem with weight
\eqref{eq:ref-shadow-moving} has weight
\[
|w|^2\frac{(1-p^2)^2}{|1+pw|^4}.
\]
The change preserves the mass and even symmetry. The positive
part of the weight is bounded away from zero and uniformly
bounded in $C^1(\overline D)$ for $p$ in a compact interval of
$(-1,1)$. The scalar boundary estimate used in Step 1 applies
uniformly. The only scalar concentration masses below $8\pi$
are integer multiples of $4\pi$, so the fixed mass
$m\in(4\pi,8\pi)$ excludes blow-up and yields the stated estimate.
\end{proof}

We next prove an estimate needed for both half-disk
degree calculations.

\begin{lem}\label{lem:first-component-estimate}
Let $a,b,c_1,c_2>0$, $M\ge0$, and $\theta\in[0,1]$. On the unit disk
$D$, let $v_i=G_Df_i$ with
\[
f_1=c_1|z|^{2(a-1)}
e^{-M|z|^2/2+2v_1-\theta v_2},\quad
f_2=c_2|z|^{2(b-1)}e^{2v_2-v_1}.
\]
Then
\[
M\int_D |z|^2f_1\dd z
+\frac{3}{4\pi}\sum_{n\ge1}
\Big|\int_D z^nf_1\dd z\Big|^2
\le
2a\int_D f_1\dd z
+2\theta b\int_D f_2\dd z.
\]
For any sequence of these solutions with fixed $a,b$ and bounded
total masses, each weak limit of $f_{1,n}\dd z$ on $\overline D$ as
$n\to\infty$ has zero mass at each boundary point.
\end{lem}
	
	\begin{proof}
    We use the vector field $Z=-z$ in the two integral
    identities obtained from $\ln f_1$ and $\ln f_2$.
    Multiply the second identity by $\theta$ and add
    the two identities. The matrix for the image part of the
    kernel in \eqref{eq:sing-kernel-boundary-estimate} is then
    \[
    \begin{pmatrix}
    2&-\theta\\
    -\theta&2\theta
    \end{pmatrix}.
    \]
    For $s,t\in\mathbb C$, its quadratic form satisfies
    \[
    2|s|^2-2\theta\operatorname{Re}(s\bar t)
    +2\theta|t|^2=
    \Big(2-\frac{\theta}{2}\Big)|s|^2
    +2\theta\Big|t-\frac{s}{2}\Big|^2
    \ge\frac32|s|^2.
    \]
    Thus the image term is at least
    $\frac{3}{4\pi}\sum_{n\ge1}\big|\int_D z^nf_1\dd z\big|^2$.

    The direct logarithmic term is nonnegative, while
    the boundary term is
    \[
    -\int_{\pa D}(f_1+\theta f_2)\dd s\le0.
    \]
    The divergence and the singular powers contribute
    \[
    -2a\int_D f_1\dd z
    -2\theta b\int_D f_2\dd z.
    \]
    The Gaussian weight contributes
    $M\int_D|z|^2f_1\dd z$.
    Combine these estimates as in
    \eqref{eq:sing-kernel-boundary-estimate} to obtain
    the stated inequality.

    Finally, the Poisson kernel argument following
    \eqref{eq:sing-kernel-boundary-estimate} shows that
    every weak limit of $f_{1,n}\dd z$ as $n\to\infty$
    assigns zero mass to each point of $\pa D$.
\end{proof}
	
	The scalar degree computed above also appears when one
component of the Toda system concentrates while the
other remains bounded.

We now compute the degree $q$ on the even subspace of
the Dirichlet disk problem for
$\rho_1,\rho_2\in(4\pi,8\pi)$.

\begin{proof}[Proof of \eqref{eq:boundary-regular-intro}]
    The proof will be divided into five steps.

    \textbf{Step 1.} \textit{A uniform bound for the second component.}

    Fix $\rho_2\in(4\pi,8\pi)$ and let the first mass
    cross $4\pi$. Choose an interval
    $I=[m_-,m_+]\subset(0,8\pi)$ such that
    $4\pi\in(m_-,m_+)$.

    We first deform the first weight from $1$ to
    \[
    h_1(z)=e^{-\frac{M|z|^2}{2}},
    \]
    through $e^{-\frac{tM|z|^2}{2}}$,
    $t\in[0,1]$. The second weight remains equal to $1$.
    At $m_-$ and $m_+$, regular mass quantization and
    \eqref{eq:sing-kernel-boundary-estimate} exclude concentration
    throughout the deformation. The degrees at these masses
    are therefore unchanged.

    Since both masses lie in $(0,8\pi)$, the only possible
    nonzero local mass pairs on the full disk are
    $(4\pi,0)$ and $(0,4\pi)$.
    Thus concentration of the second component must have
    local mass pair $(0,4\pi)$.
    The integrability argument in Section \ref{sec:2}
    then implies $\rho_2=4\pi$, which contradicts
    $\rho_2\in(4\pi,8\pi)$.

    Therefore, there is a constant $R_0>0$ such that
    \[
    \|v_2\|_{L^\infty(D)}\le R_0,
    \quad v_2=G_Df_2,
    \]
    for all solutions in this family.
    Indeed, the local small-mass estimate for the second
    scalar potential applies because $G_Df_1\ge0$ in
    its weight and the normalization integral has a
    uniform positive lower bound.

    The first normalization integral can become unbounded
    only when the first mass approaches $4\pi$.
    Hence it remains bounded at $m_-$ and $m_+$.
    Lemma \ref{lem:sing-differences} therefore reduces
    the degree jump across $4\pi$ to the degree of
    \[
    f_1=c h_1e^{2v_1-v_2},\quad 
    f_2=\frac{\rho_2e^{2v_2-v_1}}
    {\int_D e^{2v_2(w)-v_1(w)}\dd w},
    \quad v_i=G_Df_i,\quad i=1,2,
    \]
    on the set
    \[
    \int_D f_1\dd z\in(m_-,m_+),
    \]
    for sufficiently small $c>0$.

    Every solution in this mass interval also solves
    the normalized problem at its own first mass.
    The bound above therefore allows us to restrict the
    degree calculation to
    \[
    \|v_2\|_{L^\infty(D)}<R,
    \]
    with $R>R_0$ sufficiently large.

    \textbf{Step 2.} \textit{An estimate independent of $R$.}

    We consider the homotopy
    \[
    f_1=ch_1e^{2v_1-\theta v_2},\quad 
    f_2=\frac{\rho_2e^{2v_2-v_1}}
    {\int_D e^{2v_2(w)-v_1(w)}\dd w},
    \quad \theta\in[0,1].
    \]

    We will choose $R$ first and then take $c>0$
    sufficiently small. We need to show that no solution
    lies on the boundary of the domain
    \[
    \int_D f_1\dd z\in(m_-,m_+),
    \quad
    \|v_2\|_{L^\infty(D)}<R.
    \]

    By Lemma \ref{lem:first-component-estimate}, with
    $a=b=1$,
    \[
    M\int_D|z|^2f_1\dd z
    \le 2\int_D(f_1+f_2)\dd z.
    \]
    The same lemma also rules out concentration of
    $f_1\dd z$ on $\pa D$.
    Both estimates are uniform in $\theta$ and do not
    depend on $R$.

    \textbf{Step 3.} \textit{The limiting scalar equation and the choice of $R$.}

    We first fix
    \[
    M>8\Big(1+\frac{\rho_2}{m_-}\Big).
    \]
    For a fixed finite $R$, consider solutions satisfying
    $\|v_2\|_\infty\le R$ as $c\to0$, with
    $\theta\in[0,1]$.

    By Jensen's inequality,
    \begin{align*}
    \int_D e^{2v_2(z)-v_1(z)}\dd z
    &\ge |D|\exp\Big(
    \frac1{|D|}\int_D(2v_2-v_1)\dd z\Big)\\
    &\ge |D|\exp\Big(
    -\frac1{|D|}\int_Dv_1\dd z\Big)
    \ge c_0>0.
    \end{align*}
    Here we used $v_2\ge0$ and
    $\int_Dv_1\dd z\le C_Dm_+$.
    The constant $c_0$ is independent of $R$.

    Since $v_1\ge0$, the second density is bounded
    in $L^\infty(D)$ by a constant depending on $R$.
    By elliptic regularity, $v_2$ is uniformly bounded in
    $C^{1,\alpha}(\overline D)$ for some $\alpha\in(0,1)$.

    The first equation is now a scalar equation with
    weight $h_1e^{-\theta v_2}$. For fixed $M$ and $R$,
    this weight has uniform positive lower and upper
    bounds and a uniform $C^1$ estimate.

    As $c\downarrow0$ at fixed $R$, $M$, $\rho_2$ and $m_\pm$,
    the first mass must concentrate at a single ordinary point $p$,
    with mass $4\pi$. The parameter $\theta$ may vary in $[0,1]$.
    Indeed, $4\pi$ is the only possible concentration
    value in $(m_-,m_+)$. The even symmetry places $p$
    on the real diameter.

    Applying the estimate for $M\int_D|z|^2 f_1\dd z$
    in Step 2 to the limit yields
    \[
    |p|^2\le
    \frac{2}{M}\Big(1+\frac{\rho_2}{m_-}\Big)
    <\frac14.
    \]
    Thus
    \[
    p\in\Big[-\frac12,\frac12\Big].
    \]
    This interval is independent of $R$.

    Away from $p$, we have
    \[
    v_1\to 4\pi G_D(\cdot,p)
    \quad\text{ as }\, c\downarrow0
    \]
    on the subsequence defining $p$.
    The limiting second equation is therefore the scalar
    problem with mass $\rho_2$, weight
    $e^{-4\pi G_D(\cdot,p)}$, and unknown $2v_2$.
    More precisely, the limiting potential $v$ satisfies
    \[
    v=G_D\Big(
    \rho_2\frac{e^{2v-4\pi G_D(\cdot,p)}}
    {\int_D e^{2v(w)-4\pi G_D(w,p)}\dd w}
    \Big).
    \]

    For fixed $R$, the bound on the second densities
    justifies passage to the limit by dominated convergence.
    The moving-zero estimate in Lemma \ref{lem:even-disk-scalar}
    applies uniformly for $p\in[-\frac12,\frac12]$. Hence
    each limiting potential $v$ satisfies
    \[
    \|v\|_\infty\le C_*,
    \]
    where $C_*>0$ is independent of $R$ and $\theta$.

    We can now choose
    \[
    R>\max\{R_0,C_*\}+1.
    \]

    Suppose that there are solutions with
    $c_n\to0$, $\theta_n\in[0,1]$, and
    $\|v_{2,n}\|_\infty=R$.
    By the estimates for this fixed $R$, a subsequence satisfies
    \[
    v_{2,n}\to  v
    \quad\text{ uniformly on }\overline D\text{ as }\,n\to\infty.
    \]
    The limit solves one of the scalar equations above.
    Therefore,
    \[
    R=\|v\|_\infty\le C_*<R,
    \]
    which is impossible.
    Thus, for sufficiently small $c>0$, no solution
    lies on the boundary $\|v_2\|_\infty=R$,
    uniformly in $\theta\in[0,1]$.

    Scalar mass quantization also implies
    \[
    \int_Df_1\dd z\to 4\pi\quad\text{ as }\, c\downarrow0
    \]
    at fixed $R,M$, uniformly in $\theta\in[0,1]$.
    Hence no solution lies on either mass boundary
    $\int_Df_1\dd z=m_\pm$ when $c$ is sufficiently
    small.

    Finally, fix such a $c>0$. Since $v_2$ is uniformly
    bounded, the scalar weight $h_1e^{-\theta v_2}$
    stays bounded above and below by positive constants.
    The scalar local mass identity then shows that any
    concentration point would produce a density that
    is not locally integrable. This contradicts the
    bounded total mass. The homotopy is therefore
    admissible on the chosen domain.

    \textbf{Step 4.} \textit{Product of the scalar degrees.}

    At $\theta=0$, the first equation is independent of
    the second component. The translation identity places
    its concentration point at a critical point of
    $\ln h_1(x)+4\pi R_D(x)$ on the real diameter. For
    $x\in(-1,1)$,
    \[
    \frac{\mathrm d}{\mathrm dx}
    \big(\ln h_1(x)+4\pi R_D(x)\big)
    =-Mx-\frac{4x}{1-x^2},
    \]
    which vanishes only at $x=0$. Thus $p=0$.

    We next deform the weight in the second equation
    by replacing $-v_1$ with
    \[
    -(1-s)v_1-4\pi sG_D(\cdot,0),
    \quad s\in[0,1].
    \]
    As $c\downarrow0$ at fixed $R$ and $M$, the interpolated weight
    tends to $|z|^2$ almost everywhere at zeros of the first equation,
    uniformly in $s\in[0,1]$.
    Since the two subtracted potentials are nonnegative,
    the weights have a uniform upper bound.
    By Jensen's inequality on an inner annulus, the
    normalization integrals are uniformly bounded away from zero.

    Thus the limiting equation for the second component
    is again \eqref{eq:ref-shadow-scalar}, now with
    $\mu=2$. Lemma \ref{lem:even-disk-scalar} excludes
    solutions on $\|v_2\|_\infty=R$ throughout the deformation
    for the chosen $R$ and small $c$.

    The first mass interval remains unchanged.
    At the end of the deformation, the system separates
    into two scalar problems: the first is the Gaussian
    scalar problem on the mass interval
    $(m_-,m_+)$, and the second is the normalized scalar
    problem centered at the origin.

    The Gaussian comparison in Step 1 of
    Lemma \ref{lem:even-disk-scalar} yields degree $-1$ for the
    first problem. The same lemma yields degree $-1$ for the
    second. Thus
    \[
    \text{degree above }4\pi
    -\text{degree below }4\pi
    =(-1)(-1)=1.
    \]

    \textbf{Step 5.} \textit{The degree below the first threshold.}

    Fix
    \[
    y=\frac{\rho_2}{4\pi}\in(1,2).
    \]
    For
    \[
    E(x,y)=x^2+y^2-xy-x-y,
    \]
    we have
    \[
    E(0,y)=y(y-1)>0.
    \]
    Hence the lower rectangle
    $(0,1)\times(1,2)$ contains points with sufficiently
    small $x>0$ for which $E(x,y)>0$.
    The mass inequality \eqref{eq:sing-half-virial}
    rules out solutions at these points, so the degree
    is zero there.

    Since no concentration occurs inside the rectangle,
    the degree is constant throughout
    $(0,1)\times(1,2)$. Thus the degree below $4\pi$
    is zero. Step 4 shows that the degree increases by
    one when the first mass crosses $4\pi$.
    Consequently, $q=0+1=1$, which proves
    \eqref{eq:boundary-regular-intro}.
\end{proof}
	
	\subsection{Scalar and mixed degree jumps}

The regular half-disk degree determines the contributions
from ordinary boundary points in the singular problem.

Write $z=x+\mathrm i y$ on the reflected unit disk $D$.
Consider the function
\be \label{eq:half-quartic}
    \varphi(x,y)=\frac{x^2}{4}+\frac{y^2}{8}
    -\frac{(x^2+y^2)^2}{4}.
\ee
The critical points are the minimum at $0$, the real maxima
$\pm1/\sqrt2$, and the saddle points $\pm\mathrm i/2$, which
are exchanged by reflection. The next lemma applies to the
scalar and two-component calculations.

\begin{lem}\label{lem:quartic-concentration}
On the reflected disk, multiply the power weights by $e^{M\varphi}$,
with $\varphi$ from \eqref{eq:half-quartic}, and assume bounded total
masses. Use the Dirichlet kernel or its cutoff deformations from
Lemma \ref{lem:jams-buffered-product}. For the latter, retain the full
logarithmic kernel near $0$ and the closed constraints
\eqref{eq:product-closed-mass}. Fix disjoint neighborhoods of the five
critical points. For sufficiently large fixed $M$, all concentration
points as $(c_1,c_2)\to(0,0)$ lie in the chosen neighborhoods.
Then let $M\to\infty$. If the points approaching $0$ have total mass
$4\pi(x,y)$, then
\[
x^2+y^2-xy\ge ax+by .
\]
The same statements hold for the scalar problem, with only one
constant tending to zero.
\end{lem}

\begin{proof}
The proof will be divided into two steps.

\textbf{Step 1.} \textit{Location of concentration points.}
Take $Z=\nabla\varphi$ on a disk containing the critical
points, and use $Z=-z$ near $\pa D$. Join the fields with
a smooth radial cutoff in $|z|>1/\sqrt2$, where
\[
-z\cdot\nabla\varphi=|z|^4-\frac{x^2}{2}-\frac{y^2}{4}>0.
\]
Thus $Z\varphi$ is positive away from the five points. The
field and the cutoffs preserve reflection symmetry.

For the Dirichlet image term, split $Z=-z+(Z+z)$ as in
Section \ref{sec:sing-localization}. The field $-z$ yields
the nonnegative series in \eqref{eq:sing-kernel-boundary-estimate},
and $Z+z$ vanishes near $\pa D$, where the image kernel
could be singular. The boundary term is nonpositive.
Thus \eqref{eq:product-uniform-confinement} holds with a
constant independent of $M$. For the cutoff deformations,
\eqref{eq:product-cutoff-estimate} applies by the closed small-mass constraints.
The cutoff terms thus tend to zero as $(c_1,c_2)\to(0,0)$
at fixed $M$.
On the complement of the chosen neighborhoods, $Z\varphi$ has
a positive lower bound. For sufficiently large
$M$, the resulting mass estimate is smaller than the minimum
nonzero local mass. Hence all concentration points lie in the
chosen neighborhoods.

\textbf{Step 2.} \textit{A group at the origin.}
For each large $M$, choose $r_M>0$ so that $B_{r_M}$
contains the whole limiting group at the origin and the annulus
$B_{2r_M}\setminus B_{r_M}$ has no limiting atom.
Choose $r_M\to0$ as $M\to\infty$; all other groups stay a fixed
distance from the origin by Step 1. Use $Z(z)=\eta(z/r_M)z$
with a smooth radial cutoff $\eta$ equal to one on $B_1$ and
zero on the complement of $B_2$. Its Lipschitz norm is bounded
uniformly in $M$. With $M$ and $r_M$ fixed, first let
$(c_1,c_2)\to(0,0)$. The terms from the transition annulus tend to zero
because its limiting mass is zero and the simultaneous
logarithmic derivative is bounded by the Lipschitz estimate. In the inner
disk the divergence and singular power terms contribute $2a$
and $2b$ in the two components. After symmetrization, the direct
logarithmic kernel derivative is $-1/(2\pi)$, including the
interactions within the group. The sum of these contributions
for mass $4\pi(x,y)$ is
\[
-8\pi(x^2+y^2-xy-ax-by).
\]
The contribution from $e^{M\varphi}$ is nonnegative since
$z\cdot\nabla\varphi\ge0$ near zero. After the limit in the constants,
the smooth kernel terms and interactions with the other groups tend to
zero as $M\to\infty$ and $r_M\to0$. The sum of the terms in the
integral identity is zero, which proves the inequality.
\end{proof}

For a scalar mass $s\in[0,a)$, quantization excludes a singular
mass at the origin. Any group of ordinary points approaching
zero would have mass $4\pi k$ with $k\in(0,a)\cap\N$.
Lemma \ref{lem:quartic-concentration} would imply $k(k-a)\ge0$.
Thus only the maxima and saddles contribute.

By Lemma \ref{lem:jams-buffered-product}, the local
series at these points multiply to
\[
\frac{(1-X)^2}{1-X^2}
\]
for $s\in[0,a)$. Each maximum contributes $1-X$, while
the two reflected saddle points contribute
$(1-X^2)^{-1}$ because their mass unit is doubled.
The corresponding cumulative series is
\[
\frac{1}{1+X}.
\]
Hence the degree at every noninteger $s\in(0,a)$ is
$(-1)^{\lfloor s\rfloor}$. For $s\in(a,\infty)$, the degree is
zero by \eqref{eq:sing-half-virial}.

Taking the differences of these degree values, we obtain
\be \label{eq:half-scalar-axis}
B_{a,b}(X,0)
=1+2\sum_{j=1}^{\lfloor a\rfloor}(-1)^jX^j
-(-1)^{\lfloor a\rfloor}X^a.
\ee
When $a$ is an integer, the terms with exponent $a$
are combined. The formula for $B_{a,b}(0,Y)$ follows by
exchanging $(a,X)$ with $(b,Y)$.

We next determine three initial values for the mixed
terms. Throughout the rest of this subsection, assume
that $1,a,b$ are linearly independent over $\mathbb Q$.

The weights and cutoffs in the reflected models are smooth and even
after removing the prescribed powers. At a possible concentration
point the cutoffs are identically one on a neighborhood. In a smaller
disk the image kernel and any regular corrections are smooth with
uniform first derivatives. Multiply the positive part of each weight
by the exponential of the regular potential. Divide the resulting
weight by its value at the center and multiply the positive constant
by that same value. The weights now satisfy the normalization
and the uniform $C^1$ estimates in \cite[(1-6)]{LWYZ2018}.
On a fixed disk boundary away from all concentration points, the local
potential estimates bound the oscillations in \cite[(1-7)]{LWYZ2018}.

We can therefore apply
\cite[(1-6), (1-7), and Theorem 1.5]{LWYZ2018}
to the reflected problems with fixed singular orders.
It follows that the possible concentration values
belong to
\[
\mathbb N_0+\{0,a,a+b\}
\]
for the first component, and to
\[
\mathbb N_0+\{0,b,a+b\}
\]
for the second component.
	
    We first compute the degree jump as the first mass
crosses $a$.
\begin{prop}\label{prop:half-pure-wall}
    Suppose $1,a,b$ are linearly independent over $\mathbb Q$
    and $t>0$ lies off the second projected candidate set. Then
    \[
    \lim_{\var\downarrow0}
   [
    d^{\mathrm{hd}}_{a,b}(a+\var,t)
    -d^{\mathrm{hd}}_{a,b}(a-\var,t)
   ]
    =
    \left\{\begin{aligned}
    &(-1)^{1+\lfloor a\rfloor+\lfloor t\rfloor}
    &&\text{ if }\,t\in(0,a+b),\\
    &0&&\text{ if }\,t\in(a+b,\infty).
    \end{aligned}\right.
    \]
    Exchange the two components for the jump across $t=b$.
\end{prop}
	
	\begin{proof}
    Choose the interval $(a^-,a^+)$ containing $a$ so that
    $a$ is the only possible first concentration value in
    $[a^-,a^+]$.

    Consider a blow-up sequence with $(4\pi)^{-1}\int_D f_{1,n}\dd z\to a$
    as $n\to\infty$ and with the second mass $4\pi t$ fixed.
    Lemma \ref{lem:full-concentration} forces one component to
    concentrate all its mass. Since $t$ avoids the second
    concentration values, the first component concentrates
    its entire mass $4\pi a$ on $D$.

    At ordinary points, the first component can have
    local mass only in integer multiples of $4\pi$.
    At the singular point, the possible first mass
    belongs to $\{0,a,a+b\}$, in units of $4\pi$.
    Since $1,a,b$ are linearly independent over
    $\mathbb Q$, the entire first mass lies at the origin.
    If the second component concentrates there, the local
    pair is $(a,a+b)$, so $2(a+b)-a>b$. At any other point
    only the second component can have mass. In either case
    Lemma \ref{lem:full-concentration} implies that $t$ belongs to the
    second projected candidate set, a contradiction. The second potential
    is therefore bounded.

    As in Section \ref{sec:reference-half}, the first
    normalization integral stays bounded at $a^-$ and
    $a^+$. The estimates there also bound $v_2=G_Df_2$
    uniformly in the normalized problem.

    We now apply the one-coordinate comparison in
    Lemma \ref{lem:sing-differences}. The degree jump
    is reduced to the degree of
    \[
    f_1=c|z|^{2(a-1)}e^{2v_1-\theta v_2},\quad 
    f_2=4\pi t\,
    \frac{|z|^{2(b-1)}e^{2v_2-v_1}}
    {\int_D|w|^{2(b-1)}e^{2v_2(w)-v_1(w)}\dd w},
    \quad v_i=G_Df_i,\quad i=1,2,
    \]
    where $\theta\in[0,1]$ and $c>0$ is small.
    We work on the domain
    \[
    \frac1{4\pi}\int_D f_1\dd z\in(a^-,a^+),
    \quad \|v_2\|_\infty<R.
    \]
    By Lemma \ref{lem:first-component-estimate} with
    $M=0$, concentration of the first density on
    $\pa D$ is excluded, uniformly in $\theta$.

    For fixed $R$, we next obtain estimates for the
    second component. Since $v_1\ge0$, the lower bound
    for the second normalization integral on an inner
    annulus implies
    \[
    f_2(z)\le C_R|z|^{2(b-1)}.
    \]
    As $b>0$, the right-hand side belongs to $L^p(D)$
    for some $p>1$. By elliptic regularity, the potentials
    $v_2$ are precompact in $C^0(\overline D)$.

    We also need a gradient estimate near the origin:
    \[
    |z|\,|\nabla v_2(z)|=o(1)
    \quad\text{ as }\, z\to0,
    \]
    uniformly for fixed $R$. Take $r=|z|\in(0,1/4)$.
    For these $z$, $|\nabla_zG_D(z,w)|\le C(1+|z-w|^{-1})$.
    On $B_{2r}$, scale $w=r\xi$. The singularities at
    $\xi=0$ and $\xi=z/r$ are distinct and integrable because
    $b>0$. On $D\setminus B_{2r}$, use $|z-w|\ge|w|/2$.
    With the preceding estimate for $f_2$, this yields
    \[
    r|\nabla v_2(z)|
    \le C_R\Big(r+r^{2b}
      +r\int_{2r}^1 s^{2b-2}\dd s\Big)=o(1)
    \quad\text{ as }\, r\downarrow0.
    \]
    The gradient is uniformly bounded on compact subsets of
    $D\setminus\{0\}$ for fixed $R$.

    Consequently, the term $-\theta v_2$ does not
    change the local mass identity at the origin for
    the first component. Indeed, its contribution to
    the dilation identity tends to zero as the radius decreases to zero,
    uniformly for the fixed $R$. The singular
    scalar mass of the first component is therefore
    $4\pi a$.

    We now let $c\downarrow0$ at fixed $R$ and $t$, with $\theta\in[0,1]$
    allowed to vary. All the first mass must
    concentrate. Without concentration at the origin,
    the total mass would be an integer multiple of
    $4\pi$, which cannot belong to
    $4\pi(a^-,a^+)$. Once the singular mass $4\pi a$
    occurs at the origin, the chosen interval leaves
    no room for any additional ordinary concentration.
    Hence
    \[
    f_1\dd z\rightharpoonup4\pi a\delta_0
    \quad\text{ as }\, c\downarrow0.
    \]
    The limiting second equation is a scalar equation
    with mass $4\pi t$ and weight
    \[
    |z|^{2(b-1)}e^{-4\pi aG_D(z,0)}
    =|z|^{2(a+b-1)}.
    \]

    Scalar mass quantization and the scalar form of
    \eqref{eq:sing-kernel-boundary-estimate} yield a uniform
    $C^0$ bound for the limiting second potential.
    The bound is uniform because $t$ avoids the integer
    and singular concentration values. Choose $R$ larger
    than this bound and the bound for the original
    normalized problem. We then fix $c>0$ sufficiently
    small.

    Suppose that a sequence of solutions satisfies
    $\|v_2\|_\infty=R$ as $c\to0$. By the estimates
    above, a subsequence converges to a solution of
    the limiting scalar equation. Its $C^0$ bound is
    strictly smaller than $R$, which contradicts
    $\|v_2\|_\infty=R$. Thus no solution lies on the
    boundary $\|v_2\|_\infty=R$ for sufficiently small
    $c$. The convergence of the first mass to $4\pi a$
    also excludes the two boundaries $a^-$ and $a^+$.

    For fixed $c>0$, the scalar local mass identities
    show that concentration of the first component would
    produce a density that is not locally integrable.
    This contradicts the finite total mass. Therefore,
    the homotopy is compact.

    We next separate the two equations. At $\theta=0$,
    replace $-v_1$ in the second exponent by
    \[
    -(1-\tau)v_1-4\pi a\tau G_D(\cdot,0),
    \quad \tau\in[0,1].
    \]
    Both subtracted potentials are nonnegative.
    At solutions of the first equation, they have the
    same limit away from the origin as $c\downarrow0$ at fixed $R$.
    The interpolated potential has the same limit uniformly in
    $\tau\in[0,1]$. The estimates for $v_2$ and the limiting scalar
    equation with weight $|z|^{2(a+b-1)}$ therefore
    exclude solutions on the boundary of the chosen
    domain throughout this deformation.

    At $\tau=1$, the two equations are independent.
    By \eqref{eq:half-scalar-axis}, the degree of the
    first equation is
    $-(-1)^{\lfloor a\rfloor}$.
    The degree of the second equation is
    \[
  \left\{\begin{aligned}
       &(-1)^{\lfloor t\rfloor},
       &&\text{ if }\,t\in(0,a+b),\\
    &0&&\text{ if }\,t\in(a+b,\infty).
  \end{aligned}\right.
    \]
    Multiplying the two scalar degrees proves the
    stated formula.
\end{proof}

The jumps across the two single-component concentration
values will be used to compute the jump across $s=a+b$.
\begin{prop}\label{prop:half-mixed-wall}
    Suppose $1,a,b$ are linearly independent over $\mathbb Q$
    and $t>0$ lies off the second projected candidate set. Then
    \be \label{eq:half-mixed-jump}
    \lim_{\var\downarrow0}
    [
    d^{\mathrm{hd}}_{a,b}(a+b+\var,t)
    -d^{\mathrm{hd}}_{a,b}(a+b-\var,t)
   ]=
    \left\{\begin{aligned}
    &(-1)^{\lfloor b\rfloor+\lfloor a+b\rfloor
    +\lfloor t-b\rfloor}
    &&\text{ if }\,t\in(b,a+b),\\
    &0&&\text{ if }\,t\in(0,b)\cup(a+b,\infty).
    \end{aligned}\right.
    \ee
    Exchange the two components for the jump across $t=a+b$.
    The coefficient at $(a+b,a+b)$ is
    \[
    b_{a+b,a+b}
    =-(-1)^{\lfloor a\rfloor+\lfloor b\rfloor
    +\lfloor a+b\rfloor}.
    \]
\end{prop}
	
\begin{proof}
    By \cite[Theorem 1.5]{LWYZ2018}, the possible
    concentration values are the projected sets described
    above. We first consider $t\in(0,b)\cup(a+b,\infty)$.
    In either case,
    \[
    E(a+b,t)=(t-b)(t-a-b)>0.
    \]
    Hence both neighboring rectangles contain points
    that violate \eqref{eq:sing-half-virial}.
    No solution exists at such points, so the degree
    is zero in both rectangles.

    We next compute the contributions for
    $t\in(b,a+b)$. At $(a+b,b)$, Proposition
    \ref{prop:half-pure-wall} shows that the jump across
    $t=b$ is
    $-(-1)^{\lfloor b\rfloor+\lfloor a+b\rfloor}$
    to the left of $s=a+b$, and is zero to its right.
    Thus the mixed difference is
    \[
    b_{a+b,b}
    =(-1)^{\lfloor b\rfloor+\lfloor a+b\rfloor}.
    \]
    We now compute the contributions at the other
    possible concentration values on the same line.

    Apply the two-coordinate comparison with small
    constants $c_i$. Let $(c_1,c_2)\to(0,0)$ with the weights fixed
    and the normalized first mass tending to $a+b$. In this limit
    the first component concentrates all its mass. The first coordinate of
    the singular mass can only be $0$, $a$, or $a+b$.
    All ordinary contributions are integers.
    The first two possibilities leave the noninteger
    remainders $a+b$ and $b$, resp.
    Thus the singular point must carry the whole
    first mass.

    For a normalized second total mass in $[0,a+b)$, the only
    possible singular pair with first coordinate $a+b$ is $(a+b,b)$.
    All other concentration points belong to the
    second component and have integer masses.
    Consequently, the only possible second coordinates
    below $a+b$ are
    \[
    b+n,\quad n\in[0,a)\cap\mathbb N_0.
    \]
    Any mass rectangle on this line that contains none
    of these pairs has degree zero, by the concentration
    argument in Section \ref{sec:2}.

    Fix $n\in[0,a)\cap\mathbb N_0$.
    Multiply both weights by $e^{M\varphi}$, where
    $\varphi$ is defined in \eqref{eq:half-quartic}.
    For fixed $M$, let $c_1,c_2\to0$, with the masses
    restricted to a small rectangle around $(a+b,b+n)$.
    If ordinary second-component points approach the origin as
    $M\to\infty$, the origin group has normalized mass
    $(a+b,b+k)$ for some $k\in[1,n]\cap\N$. But
    \[
    E(a+b,b+k)=k(k-a)<0,
    \]
    contrary to Lemma \ref{lem:quartic-concentration}. The same
    lemma locates the other points at the real maxima or the
    reflected saddles in the ordered limit.

    We can therefore separate the corresponding
    neighborhoods and kernels. The degree is then
    the product of the contribution from the singular
    point $(a+b,b)$ and the contributions from the
    ordinary concentration points of the second
    component.

    We next compute the contribution from the
    singular point. Choose a mass rectangle that
    contains $(a+b,b)$ but no other candidate sum
    in the relevant range. Since $1,a,b$ are linearly
    independent over $\mathbb Q$, no other Weyl pair,
    followed by a nonnegative integer shift, can
    equal $(a+b,b)$.

    Use the same local chart and deform $\varphi$
    into $-|z|^2/2$, with $M$ fixed. Retain the closed
    constraint on
    \[
    \int_{\Omega_j}(1-\chi_j)f_i\dd z\le\delta,\quad i=1,2,
    \]
    from the product argument. Here $\Omega_j\subset D$ is
    the flat chart containing the origin.

    The logarithmic Jensen estimate bounds the exponential
    terms in $L^p$ near $\{\chi_j=0\}$ for some $p>1$.
    Near the origin, $\chi_j=1$, so the full
    logarithmic part of the kernel remains unchanged.
    The same is true wherever $\chi_j>0$.
    Thus, as $(c_1,c_2)\to(0,0)$ at fixed $M$, every limiting mass
    distribution consists only of the allowed point masses.

    The choice of the mass rectangle and the linear
    independence of $1,a,b$ leave only the mass pair
    $(a+b,b)$ at the origin throughout the deformation.
    Hence the cutoff error tends to zero in this limit,
    uniformly over the deformation. No zero reaches a cutoff boundary
    or a mass boundary. For fixed positive constants, the
    integrability estimates also rule out concentration.
    With the Gaussian weight, first remove the kernel and weight
    cutoffs under the closed small-mass constraint by the
    dilation estimate used in Section \ref{sec:sing-general-reduction}.
    Then insert the Dirichlet image term using
    \eqref{eq:sing-kernel-boundary-estimate}. The fixed mass rectangle
    remains admissible during the interpolation of the Gaussian
    multiplier to $1$, by the boundary estimate and the local mass
    classification. The degree equals the mixed difference $b_{a+b,b}$
    by Lemma \ref{lem:sing-differences}.

    The linear independence assumption is needed here
    only for the smooth reflected problem.
    The contribution at $(a,a+b)$ follows by exchanging
    the two components.

    At every other concentration point, the first
    coordinate is zero. The corresponding degree
    calculation reduces to the scalar problem for
    the second component. Use the axis comparison of
    Section \ref{sec:sing-general-reduction} to deform the first
    constant to zero within a small first-mass interval.

    Each real maximum contributes $1-Y$, while
    the two reflected saddle points contribute
    $(1-Y^2)^{-1}$ because their mass unit is doubled.
    Therefore, for
    $n\in[0,a)\cap\mathbb N_0$,
    \[
    b_{a+b,b+n}
    =
    (-1)^{\lfloor b\rfloor+\lfloor a+b\rfloor}
    \left\{\begin{aligned}
    &1&&\text{ if }\,n=0,\\
    &2(-1)^n&&\text{ if }\,n\ge1.
    \end{aligned}\right.
    \]

    For $t\in(b,a+b)$, the sum up to $n=\lfloor t-b\rfloor$ is
    \[
    \sum_{n=0}^{\lfloor t-b\rfloor}b_{a+b,b+n}
    =
    (-1)^{\lfloor b\rfloor+\lfloor a+b\rfloor}
    \Big(1+2\sum_{n=1}^{\lfloor t-b\rfloor}(-1)^n \Big)
    =
    (-1)^{\lfloor b\rfloor+\lfloor a+b\rfloor
    +\lfloor t-b\rfloor}.
    \]
    We have proved \eqref{eq:half-mixed-jump}.

    Finally, consider the point $(a+b,a+b)$.
    The two neighboring side rectangles and the upper
    rectangle contain points with $E(x,y)>0$.
    Their degrees are therefore zero.
    The mixed difference is consequently the degree
    in the lower-left rectangle. The jump across
    $s=a+b$, with $t$ just below $a+b$, is the
    negative of this degree.

    For $t\in(b,a+b)$ sufficiently close to $a+b$, the
    index in \eqref{eq:half-mixed-jump} satisfies
    \[
    \lfloor t-b\rfloor=\lfloor a\rfloor.
    \]
    Hence
    \[
    b_{a+b,a+b}
    =-(-1)^{\lfloor a\rfloor+\lfloor b\rfloor
    +\lfloor a+b\rfloor}.
    \]
\end{proof}

\subsection{General singular orders}

The scalar degree formulas and the two mixed jump
formulas determine the six initial coefficients in
\eqref{eq:half-recursion-seeds}.
	\begin{prop}\label{prop:half-recursion}
    For $a,b>0$ with $1,a,b$ linearly independent over $\mathbb Q$,
    set $E(x,y)=x^2+y^2-xy-ax-by$ and
    $\si_c=(-1)^{\lfloor c\rfloor}$. Start with
    \be \label{eq:half-recursion-seeds}
    \begin{gathered}
    b_{0,0}=1,\quad b_{a,0}=-\si_a,\quad
    b_{0,b}=-\si_b,\\
    b_{a,a+b}=\si_a\si_{a+b},\quad
    b_{a+b,b}=\si_b\si_{a+b},\quad
    b_{a+b,a+b}=-\si_a\si_b\si_{a+b}.
    \end{gathered}
    \ee
    Let
    \be \label{eq:half-recursion-ordinary}
    F=\frac{(1-X)(1-Y)}{(1+X)(1+Y)}
    \frac{1+XY}{1-XY}
    =\sum_{(i,j)\in\N_0^2}F_{ij}X^iY^j.
    \ee
    Its coefficients are
    \[
    F_{ij}=\left\{\begin{aligned}
    &1&&\text{ if }\,i=j=0,\\
    &2(-1)^{i+j}&&\text{ if }\,\min(i,j)=0<i+j,\\
    &(-1)^{i+j}
    (8\min(i,j)-2\mathbf1_{\{i=j\}})
    &&\text{ if }\,i,j\ge1.
    \end{aligned}\right.
    \]
    For each pair $v=(v_1,v_2)$ in \eqref{eq:half-recursion-seeds},
    start a separate family with $g_{0,0}=b_{v_1,v_2}$.
    For $k,l\in\mathbb N_0$ with $k+l>0$, set
    \[
    C=\sum_{\substack{
    (i,j)\in([0,k]\times[0,l])\cap\mathbb N_0^2\\
    i+j>0}}
    F_{ij}g_{k-i,l-j}.
    \]
    In increasing order of $k+l$, define
    \be \label{eq:half-recursion}
    (g_{k,l},b_{v_1+k,v_2+l})
    =\left\{\begin{aligned}
    &(0,C)&&\text{ if }\,E(v+(k,l))<0,\\
    &(-C,0)&&\text{ if }\,E(v+(k,l))>0.
    \end{aligned}\right.
    \ee
    Only the six translates $v+\mathbb N_0^2$ can contribute.
    The support of $B_{a,b}$ lies in $\{E\le0\}\cap[0,\infty)^2$,
    hence in the rectangle
    \[
    x\in\Big[0,\frac{2a+b+2\sqrt{a^2+ab+b^2}}{3}\Big],\quad 
    y\in\Big[0,\frac{a+2b+2\sqrt{a^2+ab+b^2}}{3}\Big].
    \]
    Only finitely many shifted pairs lie in this rectangle.
    For arbitrary $a,b>0$, apply the recursion to $a+\var,b+\var^2$
    for small $\var>0$ with $1,a+\var,b+\var^2$ linearly independent
    over $\mathbb Q$. As $\var\downarrow0$, add coefficients
    whose exponents have the same limit.
\end{prop}
	
	\begin{proof}
    We first assume that $1,a,b$ are linearly independent
    over $\mathbb Q$. Fix $M>0$ and multiply both power
    weights by $e^{M\varphi}$. This deformation does not
    change the degree at nonresonant parameters.
    We then apply the comparison in
    Section \ref{sec:mass-differences} and let $(c_1,c_2)\to(0,0)$
    with $M$ fixed.

    By Lemma \ref{lem:full-concentration}, both components
    concentrate all their mass in this limit.
    The mass pair at the singular point is either zero
    or one of the five nonzero Weyl pairs in
    \cite[Theorem 1.5]{LWYZ2018}. At ordinary points,
    both mass coordinates are integers in the reflected
    $4\pi$ units. Hence every total mass pair belongs to
    one of the six translates $v+\mathbb N_0^2$.
    The same conclusion on the coordinate axes follows
    from the one-coordinate comparison.

    Lemma \ref{lem:quartic-concentration} locates concentration
    in the five chosen neighborhoods for large $M$. The local
    problem around the origin uses the original quartic weight
    and may have singular and ordinary point masses.

    Fix a finite range of masses. Apply
    Lemma \ref{lem:jams-buffered-product}, choosing
    the nested neighborhoods and comparison kernels
    before choosing $M$. In the local map near the origin,
    retain the constraint on the mass in the complement
    of the inner neighborhood. The cutoff contribution tends to zero
    as $(c_1,c_2)\to(0,0)$ with $M$ fixed.

    Write the formal series of local degree differences at
    the origin as
    \[
    \mathcal G=\sum_{(x,y)}g(x,y)X^xY^y,
    \]
    with the sum over its distinct nonnegative exponent pairs.
    The two real maxima contribute $B_{1,1}^2$, while
    the two reflected saddles contribute $P_{2,2}^{-1}$.
    By \eqref{eq:boundary-regular-intro} and
    \eqref{eq:half-recursion-ordinary},
    \[
    B_{1,1}^2P_{2,2}^{-1}=F.
    \]
    By the product property of the degree,
    \be \label{eq:half-product}
    B_{a,b}=F\mathcal G.
    \ee
    Since $F(0,0)=1$, this identity determines the
    coefficients of $\mathcal G$ uniquely on every
    finite range. The resulting coefficients are the same on
    overlapping ranges. Also, $F^{-1}$ has only
    integer exponents, so $\mathcal G$ is supported
    on the same six translates.

    The local degree differences do not depend on the
    choice of sufficiently large $M$. Indeed, join any
    two such values of $M$ by a compact interval.
    The estimates for the locations of concentration
    points and the exclusion of zeros on the boundary
    hold uniformly on this interval. Thus one
    sufficiently small choice of the constants is
    admissible throughout the deformation.
    The same argument connects any two sufficiently
    small choices of $c_i$. Hence the local degree
    differences define a single series $\mathcal G$.

    If $g(x,y)\ne0$ with $x,y>0$, the local degree forces
    solutions in a rectangle isolating $(x,y)$ for every
    large $M$ and sufficiently small positive constants.
    On an axis use the one-coordinate degree and set the
    other density equal to zero. Fix the isolating rectangle.
    First let the positive constants tend to zero at fixed $M$.
    Then let $M\to\infty$ in the origin chart.
    Lemma \ref{lem:quartic-concentration} implies $E(x,y)\ge0$. Thus $g(x,y)=0$ when $E(x,y)<0$.

    If $E(x,y)>0$, choose a sufficiently small rectangle
    isolating $(x,y)$ on which $E>0$. The four corner degrees
    vanish by \eqref{eq:sing-half-virial}. On an axis, both
    degrees in the one-coordinate difference vanish by the scalar
    form of the same inequality. Hence
    \[
    b_{x,y}=0\quad\text{if }E(x,y)>0.
    \]

    The six translates are disjoint because
    $1,a,b$ are linearly independent over $\mathbb Q$.
    For an initial pair $v=(v_1,v_2)$, we have $E(v)=0$,
    and
    \[
    E(v+(k,l))
    =(2v_1-v_2-a)k+(2v_2-v_1-b)l
    +k^2+l^2-kl.
    \]
    If $k+l>0$, the integer $k^2+l^2-kl$ is positive.
    By the linear independence of $1,a,b$,
    \[
    E(v+(k,l))\ne0.
    \]
    Thus only the six initial pairs lie on the curve
    $E=0$.

    At an initial pair, \eqref{eq:half-product} reduces to
    \[
    g(v_1,v_2)=b_{v_1,v_2},
    \]
    since no positive integer shift connects two
    initial pairs. The scalar formula
    \eqref{eq:half-scalar-axis} and
    Proposition \ref{prop:half-mixed-wall} determine
    the six values in \eqref{eq:half-recursion-seeds}.

    Fix an initial pair $v$ and write
    $g_{k,l}=g(v_1+k,v_2+l)$ for $(k,l)\in\N_0^2$.
    Comparing the coefficients of $X^{v_1+k}Y^{v_2+l}$
    in \eqref{eq:half-product}, we obtain
    \[
    b_{v_1+k,v_2+l}=g_{k,l}+C,
    \]
    where $C$ contains only terms from smaller shifts
    of the same initial pair. The two vanishing results
    above imply \eqref{eq:half-recursion}.

    The coefficients $F_{ij}$ follow by multiplying
    \[
    \frac{1-X}{1+X}
    =1+2\sum_{n\ge1}(-1)^nX^n,
    \quad
    \frac{1-Y}{1+Y}
    =1+2\sum_{n\ge1}(-1)^nY^n,
    \]
    and
    \[
    \frac{1+XY}{1-XY}
    =1+2\sum_{n\ge1}(XY)^n.
    \]

    The recursion at $v+(k,l)$ uses only coefficients
    $g_{i,j}$ with
    \[
    (i,j)\in([0,k]\times[0,l])\cap\mathbb N_0^2.
    \]
    Since $b_{x,y}=0$ when $E(x,y)>0$, the support of
    $B_{a,b}$ lies in
    \[
    \{E\le0\}\cap[0,\infty)^2.
    \]
    The minimum of $E(x,y)$ over $y\in\mathbb R$ satisfies
    \[
    4\min_{y\in\mathbb R}E(x,y)
    =3x^2-(4a+2b)x-b^2.
    \]
    Minimizing with respect to $x$ yields the corresponding
    quadratic in $y$. The two positive roots are the
    coordinate bounds in the statement.
    Hence only finitely many pairs in the six translates
    lie in this rectangle, and the recursion terminates.

    Finally, consider arbitrary $a,b>0$. Perturb the
    orders as in the statement. For every positive
    integer shift, $E(v+(k,l))$ is a nonzero polynomial
    in $\var$ of degree at most two. Its first nonzero
    term determines its sign for sufficiently small
    $\var>0$. On any fixed finite mass range, the signs
    in \eqref{eq:half-recursion} and the floor values
    in \eqref{eq:half-recursion-seeds} are therefore
    constant for sufficiently small perturbations.

    The exceptional values of $\var$ form a countable
    set. Indeed, each nontrivial integer relation among
    $1,a+\var,b+\var^2$ is a nonzero polynomial equation.

    Fix $(s,t)$ such that neither coordinate belongs
    to its corresponding set of possible concentration
    values for the limiting orders. By
    \eqref{eq:mass-set-closure}, on every bounded mass
    range, both coordinates remain a positive distance
    from the corresponding concentration values for
    all sufficiently small perturbations.

    Proposition \ref{prop:local-mass} applies uniformly
    when the orders vary in a compact subset of
    $(0,\infty)$. With $(s,t)$ fixed, suppose that solutions become
    unbounded for orders $(a+\var_n,b+\var_n^2)$ with
    $\var_n\downarrow0$ as $n\to\infty$. At each concentration point, the
    limiting local mass pair belongs to the
    corresponding concentration set. At every
    nonzero local mass pair, the Pohozaev identity
    implies
    \[
    (A(x,y)^{\mathsf T})_i>a_i
    \]
    for at least one component $i$. Here
    $(a_1,a_2)=(a,b)$ at the singular point and
    $(a_1,a_2)=(1,1)$ at an ordinary point.
    By the logarithmic integrability estimate, all limiting mass of
    this component lies at concentration points. The sum of the
    local masses must belong to the corresponding projected
    concentration set. This
    contradicts the choice of $(s,t)$. Thus compactness
    is uniform under the perturbation.

    The weights
    $|z|^{2(a+\var-1)}$ and
    $|z|^{2(b+\var^2-1)}$ also vary continuously in
    the same $L^p$ space for some $p>1$, since the
    perturbed orders remain in a compact subset of
    $(0,\infty)$. Hence the normalized fixed-point maps
    form a continuous compact homotopy. The degree at
    $(s,t)$ is constant for all sufficiently small
    admissible perturbations. The same argument applies
    on the scalar axes.

    On every bounded rectangle of exponents, only
    finitely many terms contribute. If the pair avoids the
    limiting concentration sets, the cumulative degree
    stays constant under small perturbations of the orders.
    The mixed difference at four fixed mass pairs off the limiting
    concentration sets determines $b_{x,y}$. If several exponents of the
    perturbed series converge to the same pair as $\var\downarrow0$,
    their coefficients must be added. This proves the stated perturbation
    rule.
\end{proof}
	
	\section{Proofs of the main results}\label{sec:sing-special}
	
We now prove the main results stated in
Section \ref{sec:main-results}.
	
\begin{proof}[Proof of Theorem \ref{thm:1}]
    For $\beta=0$, the product formula in
    Section \ref{sec:sing-general-reduction}, together with
    \eqref{eq:interior-local-polynomial},
    \eqref{eq:boundary-regular-intro} and
    Proposition \ref{prop:half-recursion}, yields
    \eqref{eq:sing-global}. Summing the coefficients as in
    \eqref{eq:degree-cumulative} proves the degree formula
    at $\beta=0$. The result for general $\beta$ then follows
    from Proposition \ref{prop:beta-continuation}.
\end{proof}
	
	\begin{proof}[Proof of Corollary \ref{cor:degree-local-nonresonance}]
    Local nonresonance yields a uniform $H^1$ estimate for
    solutions in a small parameter rectangle about $\rho$.
    Choose $p>1$ with $V_{i,\beta}\in L^p(\Si)$ and fix
    $r\in(1,p)$. The Moser--Trudinger estimate reads
    $\|e^{u_i}\|_{L^{\frac{pr}{p-r}}(\Si)}\le C$ for $i=1,2$.
    Jensen's inequality bounds the normalization integrals
    away from zero. By H\"older's inequality and elliptic regularity,
    \[
    \Big\|\frac{V_{i,\beta}e^{u_i}}
    {\int_\Si V_{i,\beta}e^{u_i}\dd v_g}\Big\|_{L^r(\Si)}
    +\|u_i\|_{W^{2,r}(\Si)}\le C,\quad i=1,2.
    \]
    Since $W^{2,r}(\Si)$ embeds compactly into $C^0(\Si)$,
    the fixed-point maps defined by $G^g_\beta$ form an
    admissible homotopy as the mass parameters vary in this
    rectangle. Thus the degree is constant in the rectangle.

    Since each $\mathcal R_i$ is locally finite, we can
    choose $\rho^-=(\rho_1^-,\rho_2^-)$ sufficiently close
    to $\rho$ such that
    \[
    \rho_i^-\in(0,\rho_i)\setminus\mathcal R_i,\quad i=1,2.
    \]
    Choose $\rho^-$ so that $\mathcal R_i\cap(\rho_i^-,\rho_i)=\varnothing$
    for $i=1,2$. The degree at $\rho^-$ follows from Theorem \ref{thm:1}.
    If $c_{s,t}\ne0$, then $2\pi s\in\mathcal R_1$ and
    $2\pi t\in\mathcal R_2$. Indeed, the singular interior
    polynomials use the pairs in \eqref{eq:initial-mass-pairs}
    in units of $4\pi$. By \eqref{def:B_ab}, the boundary
    series use projected local masses plus nonnegative integers
    in units of $2\pi$. All other powers in \eqref{eq:sing-global}
    contribute integer multiples of the ordinary mass unit,
    $2\pi$ with boundary and $4\pi$ on a closed surface.
    The strict cutoffs in \eqref{eq:degree-cumulative}
    consequently select the same terms at $\rho^-$ and $\rho$. By homotopy invariance, the same
    formula holds at $\rho$.

    Finally, if $\rho\notin\mathcal R_*$, Proposition
    \ref{prop:beta-continuation} proves
    $d_\beta(\rho_1,\rho_2)=d_0(\rho_1,\rho_2)$.
\end{proof}
	
\begin{proof}[Proof of Corollary \ref{cor:no-boundary-singularities}]
    Since there are no boundary singularities, the boundary
    product in \eqref{eq:sing-global} is equal to $1$.
    Setting $x=X^2$ and $y=Y^2$, we rewrite the series
    in terms of the interior mass unit $4\pi$.
    The degree formula \eqref{eq:degree-cumulative}
    then becomes \eqref{eq:interior-explicit-degree}.
\end{proof}
	
	
	\begin{proof}[Proof of Corollary \ref{cor:boundary-only-explicit}]
    Since there are no interior singularities, the interior
    product in \eqref{eq:sing-global} is equal to $1$.
    In \eqref{eq:sing-global}, write $1-X^2=(1-X)(1+X)$,
    and use the same identity for $Y$ and $XY$. Collecting
    powers yields \eqref{eq:boundary-only-series}.

    We next compute $B_{a,b}$ when the singular orders are
    nonpositive, so that $a,b\in(0,1]$. We claim that
    \be \label{eq:half-negative}
    B_{a,b}=\left\{\begin{aligned}
    &P_{a,b}&&\text{ if }\, a+b\le1,\\
    &P_{a,b}+2[(X^a-X^{a+b})(Y^b-Y^{a+b})
    -(X^a-X)(Y^b-Y)]&&\text{ if }\, a+b>1.
    \end{aligned}\right.
    \ee

    We first consider $a,b\in(0,1)$ and assume that
    $1,a,b$ are linearly independent over $\mathbb Q$.
    By Proposition \ref{prop:half-recursion}, a nonzero
    coefficient $b_{x,y}$ can occur only when
    $E(x,y)\le0$, where
    \[
    E(x,y)=x^2+y^2-xy-ax-by.
    \]
    We first show that every exponent satisfies
    \[
    x,y\in[0,a+b+1).
    \]
    Indeed,
    \[
    4\min_{y\in\mathbb R}E(a+b+1,y)
    =4(b+1)-(a-1)^2>0.
    \]
    The minimum increases as $x$ increases beyond
    $a+b+1$. Hence $E(x,y)>0$ whenever
    $x\ge a+b+1$. This proves the bound for $x$.
    The bound for $y$ follows by exchanging the two components.

    We now use the possible exponents in the six
    translates appearing in Proposition \ref{prop:half-recursion}.
    If $x=a+1$, the possible values of $y$ are
    $0,1,2,a+b$. A direct calculation shows
    \[
    E(a+1,0)=a+1>0,
    \]
    and
    \[
    E(a+1,1)=E(a+1,a+b)=1-b>0,
    \quad E(a+1,2)=3-a-2b>0.
    \]
    Thus no nonzero coefficient occurs at $x=a+1$.
    Similarly, if $x=2$, the possible values of $y$ are
    $0,1,2,b,b+1$. In this case,
    \[
    E(2,0)=4-2a>0,
    \]
    and
    \[
    E(2,1)=E(2,b+1)=3-2a-b>0,\quad 
    E(2,2)=4-2(a+b)>0,\quad
    E(2,b)=2(2-a-b)>0.
    \]
    Hence no nonzero coefficient occurs at $x=2$.
    The same argument with the two components exchanged
    excludes $y=b+1$ and $y=2$.

    It follows that, apart from integer exponents on the
    coordinate axes, only the six initial pairs in
    \eqref{eq:half-recursion-seeds} and the three additional
    pairs
    \[
    (1,1),\quad (a,1),\quad (1,b)
    \]
    need to be considered. The remaining coefficients
    on the coordinate axes are determined by
    \eqref{eq:half-scalar-axis}.

    At each of the three additional pairs, we have
    \[
    E(1,1)=E(a,1)=E(1,b)=1-a-b.
    \]
    If $a+b<1$, all three coefficients vanish by
    \eqref{eq:half-recursion}. If $a+b>1$, the same
    formula yields
    \[
    F_{11}=6,\quad g_{1,0}=g_{0,1}=2,
    \]
    and therefore
    \[
    b_{1,1}=6-4-4=-2,\quad
    b_{a,1}=b_{1,b}=(-1)(-2)=2.
    \]
    Together with the six initial coefficients in
    \eqref{eq:half-recursion-seeds}, these values prove
    \eqref{eq:half-negative}.

    For any remaining pair in $(0,1]^2$, choose $(a_n,b_n)\in(0,1)^2$
    satisfying the linear independence assumption and
    $(a_n,b_n)\to(a,b)$ as $n\to\infty$. Fix the mass parameters away
    from the limiting concentration values. By the order homotopy
    in the proof of Proposition \ref{prop:half-recursion}, the cumulative
    degree is constant for all large $n$. We add the coefficients of
    terms whose exponents converge to the same pair as $n\to\infty$.
    When $a+b=1$, the correction term in
    \eqref{eq:half-negative} is zero, so the two formulas
    coincide. Finally, \eqref{eq:boundary-series-expanded}
    follows by expanding \eqref{eq:half-negative}.
\end{proof}
	
	
	\begin{proof}[Proof of Corollary \ref{cor:regular-degree}]
    When $\cQ=\varnothing$, the series in
    Corollary \ref{cor:no-boundary-singularities} becomes
    \[
    [(1-x)(1-y)(1-xy)]^{\chi(\Si)}
    =\sum_{r,s\ge0}c_{r,s}x^ry^s.
    \]
    By \eqref{eq:interior-explicit-degree}, the degree in
    the rectangle corresponding to $(m,k)$ is
    \[
    d_{m,k}=\sum_{r=0}^m\sum_{s=0}^k c_{r,s}.
    \]
    Therefore,
    \[
    \sum_{m,k\ge0}d_{m,k}x^my^k
    =\frac{1}{(1-x)(1-y)}
      \sum_{r,s\ge0}c_{r,s}x^ry^s= (1-x)^{\chi(\Si)-1}
       (1-y)^{\chi(\Si)-1}
       (1-xy)^{\chi(\Si)}.
    \]
    This proves \eqref{eq:regular-degree-generating}.

    By the generalized binomial theorem,
    \[
    (1-x)^{\chi(\Si)-1}
    =\sum_{r\ge0}
    \binom{r-\chi(\Si)}{r}x^r,
    \]
    and
    \[
    (1-xy)^{\chi(\Si)}
    =\sum_{j\ge0}(-1)^j
    \binom{\chi(\Si)}{j}x^jy^j.
    \]
    Comparing the coefficients of $x^my^k$ yields
    \eqref{eq:regular-finite-binomial}. Its cases $m=0$
    and $m=1$ are stated in \eqref{eq:regular-first-strips}.
\end{proof}
	
	
\begin{proof}[Proof of Corollary \ref{cor:topological-existence}]
    We consider the four cases separately.

    First, suppose that $\chi(\Si)<0$. For every
    $j\in\N_0$, we have
    \[
    (-1)^j\binom{\chi(\Si)}{j}
    =\binom{j-1-\chi(\Si)}{j}>0.
    \]
    The other two binomial coefficients in
    \eqref{eq:regular-finite-binomial} are also positive.
    Hence $d_{m,k}>0$ for all $m,k\ge0$.

    Next, suppose that $\chi(\Si)=0$. In this case,
    \eqref{eq:regular-degree-generating} becomes
    \[
    \sum_{m,k\ge0}d_{m,k}x^my^k
    =\frac{1}{(1-x)(1-y)}.
    \]
    Thus $d_{m,k}=1$ for all $m,k\ge0$.

    If $\Si$ is a disk, then $\chi(\Si)=1$, and
    \eqref{eq:regular-degree-generating} reduces to
    $1-xy$, so its coefficients are
    \[
    d_{0,0}=1,\quad d_{1,1}=-1,\quad
    d_{m,k}=0\quad\text{for all other }(m,k).
    \]

    Finally, if $\Si$ is a sphere, then $\chi(\Si)=2$.
    In this case,
    \[
    (1-x)(1-y)(1-xy)^2=1-x-y-xy+2x^2y+2xy^2-x^2y^2-x^3y^2-x^2y^3+x^3y^3.
    \]
    The coefficients are the values in \eqref{eq:spherical-degree-table}
    by \eqref{eq:regular-degree-generating}.

    In all cases, a nonzero degree implies the existence
    of a solution by the standard property of the
    Leray--Schauder degree.
\end{proof}
	
	
\begin{proof}[Proof of Corollary \ref{cor:scalar-recovery}]
    When $\rho_2=0$, the second equation in
    \eqref{maineq1} and one half of the first equation imply
    \[
    (-\Delta_g+\beta)
    \Big(u_2+\frac{u_1}{2}\Big)=0.
    \]
    By the spectral assumption and the zero-average
    condition, we obtain
    $u_2=-\frac{u_1}{2}$. Equation \eqref{eq:scalar-reduction}
    follows by substituting this relation into the first equation.
    Conversely, any solution of the scalar equation
    solves \eqref{maineq1} with $u_2=-\frac{u_1}{2}$, and
    \eqref{eq:weights-and-orders} then determines a solution
    of \eqref{maineq0}.

    The triangular change in Step 6 of
    Proposition \ref{prop:beta-continuation} writes the degree map
    as the product of the scalar map and an identity map. Thus
    \[
    d_\beta(\rho_1,0)
    =d_{\mathrm{scalar},\beta}(2\rho_1).
    \]

    We now compute the scalar degree in the two cases.

    On a closed surface with $\beta=0$, the formula of
    Chen and Lin \cite{CL2003,CL2015} has the generating
    series
    \[
    (1-x)^{\chi(\Si)-\iota}
    \prod_{\ell=1}^{\iota}(1-x^{a_\ell}).
    \]
    Since the scalar equation has parameter $2\rho_1$,
    the condition $8\pi s<2\rho_1$ is equivalent to
    $4\pi s<\rho_1$. Thus the Chen--Lin formula becomes
    \eqref{eq:scalar-degree-comparison}.
    Moreover, $\mathcal L(a_\ell,b_\ell)$ contains
    $(0,0)$ and $(a_\ell,0)$. Hence $\mathcal R_1$
    contains all scalar concentration values, and
    $\rho_1\notin\mathcal R_1$ excludes scalar blow-up.

    For the regular Neumann problem, the formula in
    \cite[Theorem 1.1]{AHW2026}, with scalar parameter
    $2\rho_1$, proves \eqref{eq:scalar-neumann-degree}
    at $\beta=0$. The exclusion
    $2\rho_1\notin4\pi\N$ is equivalent to
    $\rho_1\notin2\pi\N$.

    Finally, Proposition \ref{prop:beta-continuation}
    extends both scalar degree formulas to every $\beta$
    satisfying \eqref{eq:sing-beta-spectrum}.
    The degree is understood to be defined using
    $G^g_\beta$. A nonzero degree then implies the
    existence of a solution.
\end{proof}

\begin{proof}[Proof of Corollary \ref{cor:original-degree}]
    Let $\mathcal X$ be the space of continuous mean-zero
    pairs used in Proposition \ref{prop:beta-continuation}.
    Denote by $S_\beta$ the fixed pair of Green terms in
    \eqref{eq:weights-and-orders}. Since
    $u=v+S_\beta$, the original variable $v$ belongs to
    the affine space $\mathcal X-S_\beta$.

    Apply $G^g_\beta$ to \eqref{maineq0} to obtain the
    fixed-point equation
    \[
    v=A G^g_\beta
    \Big(
    \frac{\rho_i h_i e^{v_i}}
    {\int_\Si h_i e^{v_i}\dd v_g}
   \Big)_{i=1}^2-S_\beta.
    \]
    Under $u=v+S_\beta$, the identity $h_i e^{v_i}=V_{i,\beta}e^{u_i}$
    conjugates this map to the one for \eqref{maineq1} on the
    translated ball in $\mathcal X$. Leray--Schauder degree
    is invariant under this translation.

    The stated degree formula follows from Theorem \ref{thm:1}
    and Corollary \ref{cor:degree-local-nonresonance}.
\end{proof}

	\medskip
	\noindent\textbf{Acknowledgements.} 
	Z. Hu is partially supported by the National Natural Science Foundation of China (Grant 12601383) and
	the China Postdoctoral Science Foundation (Grant 2026M793392). 
	H. Wang is partially supported by the China Postdoctoral Science Foundation 	(Grant No. 2026M793418). L. Zhang is partially supported by Simons Foundation Grant SFI-MPS-TSM-00013752.

	\medskip

	\noindent\textbf{Data availability statement.} 	 Data sharing does not apply to this article as no datasets were generated or analysed during the current study.

	\medskip
	
	\noindent\textbf{Declarations.}  \textbf{Conflict of interest.}   On behalf of all authors, the corresponding author states that there is no conflict of interest.
	
	\medskip
	
	\noindent\textbf{AI assistance statement.}  OpenAI models assisted
	with language editing, preliminary mathematical consistency checks,
	and preparation of proposed revisions. The authors are responsible
	for verifying and approving the final manuscript.

\end{document}